\documentclass[11pt,reqno]{amsart}
\usepackage[T2A]{fontenc}
\usepackage[cp1251]{inputenc}

\usepackage{geometry} 
\usepackage{amsmath, amsthm, amssymb}

\usepackage{hyperref}
\usepackage{bbm}

\usepackage{epigraph}
\usepackage{mathtools}
\usepackage{longtable}
\usepackage{pifont}
\usepackage{scalerel}

\usepackage{array}
\usepackage{lipsum}
\usepackage{scrextend}
\hypersetup{colorlinks=true,linkcolor= Mahogany, linktocpage, citecolor = OliveGreen}
\usepackage{graphicx} 
\usepackage{mathrsfs} 
\usepackage{color}
\usepackage{verbatim}
\usepackage[dvipsnames]{xcolor}
\usepackage{leftidx}

\usepackage[scr=esstix, scrscaled=1.1]{mathalfa}

\usepackage[noadjust]{cite}
\renewcommand{\citepunct}{;\penalty\citemidpenalty\ }

\usepackage[new]{old-arrows}
\DeclareRobustCommand\longtwoheadrightarrow
     {\relbar\joinrel\twoheadrightarrow}

\usepackage{csquotes}

\usepackage{enumitem}
\setlist[enumerate,1]{label=(\arabic*),ref=\arabic*$^\circ$}

\usepackage{tikz-cd}
\usetikzlibrary{arrows}
\usepackage{graphicx}

\usepackage{geometry}
\renewcommand{\theequation}
{\arabic{section}.\arabic{equation}}

\usepackage[all]{xy}
\usepackage{hyperref}

\usepackage{enumitem}

\newcounter{eq}
\newcounter{intr}
\newcounter{intreq}

\newcounter{app}

\newtheorem{intrthm}[intr]{Theorem}

\newtheorem{appprop}[app]{Proposition}

\newtheorem{prop}[eq]{Proposition}
\newtheorem{thm}[eq]{Theorem}
\newtheorem{cor}[eq]{Corollary}
\newtheorem{lemma}[eq]{Lemma}
\theoremstyle{definition}
\newtheorem{df}[eq]{Definition}
{
\theoremstyle{remark}
\newtheorem{example}[eq]{Example}
\newtheorem{rem}[eq]{Remark}

\newtheorem*{rem*}{Remark}
}

\numberwithin{eq}{subsection}
\numberwithin{equation}{subsection}

\DeclareMathOperator{\SheafHom}{\mathcal{H\kern -3pt o\kern -2pt m\kern -1pt}}

\DeclareMathSymbol{\tire}{\mathord}{AMSa}{"39}

\DeclareMathAlphabet{\mathbbold}{U}{bbold}{m}{n}

\newcommand{\GrV}{\mathrm{Gr}_{V}}
\newcommand{\KrV}{\mathrm{Kr}_{V}}

\newcommand{\Gr}{\mathrm{Gr}}
\newcommand{\Kr}{\mathrm{Kr}}
\newcommand{\Sc}{\mathrm{Sc}}
\newcommand{\UB}{\mathcal{U}_B}

\newcommand{\Aut}{\mathcal{A}{\it ut}}
\newcommand{\Hom}{\mathcal{H}{\it om}}
\newcommand{\Autalg}{\mathcal{A}{\it ut}^{\mathrm{alg}}}
\newcommand{\AutS}{\mathrm{Aut}^{\mathrm{alg}}}

\newcommand{\Tr}{\mathscr{T}}
\newcommand{\Qu}{\mathscr{Q}}
\newcommand{\Krc}{\mathscr{K}\! r}
\newcommand{\Scc}{\mathscr{S}\! c}

\newcommand{\RAlg}{R\tire\mathrm{Alg}}
\newcommand{\SAlg}{S\tire\mathrm{Alg}}

\newcommand{\Spec}{\operatorname{Spec}}
\newcommand{\Proj}{\operatorname{Proj}}
\DeclareMathOperator{\im}{\mathrm{im}}
\newcommand{\id}{\mathrm{id}}
\newcommand{\ind}{\mathrm{ind}}

\newcommand{\Q}{\mathbb Q}

\newcommand{\Z}{\mathbb Z}
\newcommand{\V}{\mathbb{V}}
\newcommand{\W}{\mathbb{W}}
\newcommand{\K}{\mathbb{K}}
\newcommand{\KK}{\widehat{\mathcal{K}}}
\newcommand{\F}{\mathcal{F}}
\newcommand{\Ohat}{\widehat{\mathcal{O}}}

\newcommand{\Fhat}{\widehat{\mathcal{F}}}

\makeatletter
\patchcmd{\@setaddresses}
  {\indent}{\noindent}{}{}
\patchcmd{\@setaddresses}
  {\indent}{\noindent}{}{}
\patchcmd{\@setaddresses}
  {\indent}{\noindent}{}{}
\patchcmd{\@setaddresses}
  {\indent}{\noindent}{}{}
\makeatother

\address{\parbox{\linewidth}{Dmitry Badulin \newline
Steklov Mathematical Institute of Russian Academy of Sciences,  8 Gubkina St., Moscow 119333, Russia
}}
\email{badulin@mi-ras.ru}

\address{\parbox{\linewidth}{Vladislav Levashev \newline 
National Research University Higher School of Economics, Laboratory of Mirror Symmetry, 6 Usacheva str., Moscow 119048, Russia
}}
\email{levashev.va@phystech.edu}

\let\oldtocsection=\tocsection

\let\oldtocsubsection=\tocsubsection

\let\oldtocsubsubsection=\tocsubsubsection

\renewcommand{\tocsection}[2]{\hspace{0em}\oldtocsection{#1}{#2}}
\renewcommand{\tocsubsection}[2]{\hspace{1em}\oldtocsubsection{#1}{#2}}
\renewcommand{\tocsubsubsection}[2]{\hspace{2em}\oldtocsubsubsection{#1}{#2}}

\title{Algebraic Krichever correspondence}
\author{
Dmitry Badulin and Vladislav Levashev
}

\thanks{
The work of D. Badulin was performed at the Steklov International Mathematical Center and supported by the Ministry of Science and Higher Education of the Russian Federation (agreement no. 075-15-2025-303). \\
\indent
The work of V. Levashev has been funded within the framework of the HSE University Basic Research Program (HSE-BR-2025-060).}

\begin{document}

\maketitle

\begin{abstract}
    We establish the general algebraic Krichever correspondence over an arbitrary base ring in the form of equivalences of fpqc stacks. This correspondence relates certain geometric data to certain points of the Sato Grassmannian functor. We also define the latter through the notion of a discrete lattice in a Tate $R$-module, where $R$ is an arbitrary commutative ring. We prove that the Sato Grassmannian is represented by a separated algebraic space and, for an elementary Tate $R$-module, by a separated scheme. Combining the Krichever correspondence with these representability results, we prove that the moduli functors of triplets and quintets are represented by separated schemes. Finally, using the Krichever correspondence, we construct actions of certain ind-schemes on the moduli schemes of triplets and quintets.

\end{abstract}

\tableofcontents

\section*{Introduction} 
The Krichever correspondence originates from the work of I.M. Krichever \cite{Kr77}, who established an analytic correspondence between commutative rings of ordinary differential operators and certain algebro-geometric spectral data, and constructed a class of analytic solutions to the KP and KdV equations.
In turn, M. Sato and Y. Sato in \cite{SS83} investigated formal solutions to the KP and KdV hierarchies. For this purpose, they introduced an {\it infinite-dimensional Grassmannian} and established a correspondence between formal solutions to these hierarchies with additional properties and orbits of certain actions on this Grassmannian.
A purely analytic version of such Grassmannian was introduced in \cite{SW85} (see also \citeleft\citen{PS86}\citepunct\citen{AD91}\citeright).

Recall that the Sato Grassmannian parametrizes $\Bbbk$-vector subspaces $L\subset \Bbbk((t))$ of finite Fredholm index relative to $\Bbbk[[t]]$ (see \citeleft\citen{SS83}\citepunct\citen{BS88}\citepunct\citen{Mu90}\citepunct \citen{Os03}\citeright). This means that the complex
\[
	L\oplus \Bbbk[[t]]\longrightarrow \Bbbk((t))
\]
has finite-dimensional cohomology. It turns out that $L$ has discrete subspace topology and $\Bbbk((t))/L$ is a linearly compact $\Bbbk$-vector space.
Conversely, any such $L$ is of finite Fredholm index relative to $\Bbbk[[t]]$. This construction relates to the structure of a {\it Tate space} on $\Bbbk((t))$. The Sato Grassmannian is closely related to algebraic geometry and the theory of moduli spaces through the formalism of triplets and quintets \citeleft\citen{ADKP88}\citepunct\citen{BS88}\citepunct\citen{AD91}\citepunct\citen{Po17}\citepunct \citen{Os24}\citeright.

 In \cite{Dr06}, V.G. Drinfeld introduced {\it Tate $R$-modules} for an arbitrary commutative ring $R$ as a suitable notion of a family of Tate vector spaces. More precisely, a Tate $R$-module is a direct summand of a topological module of the form $P\oplus Q^*$, where $P$  and $Q$ are discrete projective $R$-modules and $Q^*$ is the dual of $Q$, which is called an {\it elementary Tate $R$-module}. There is also a more general categorical approach to Tate objects, developed in the setting of exact categories \cite{BGW16} and stable $\infty$-categories \cite{He17}. However, in the present paper, we focus on the original topological definition.
 
 In this paper, we investigate the notion of a {\it discrete lattice} in a Tate $R$-module, resembling that of a subspace of finite Fredholm index in $\Bbbk((t))$. More precisely, a submodule $L\subset V$ is a discrete lattice if it is admissible and $L$ and $(V/L)^*$ are discrete projective $R$-modules, see Subsection \ref{sectLatticesTate}. This definition is analogous to that of {\it colattice} from \citeleft\citen{OZ11}, Definition 3.3\citepunct\citen{BGW16}, Definition 6.1\citeright. We also introduce the {\it Sato Grassmannian} of an arbitrary Tate $R$-module $V$ as a functor
 \[
    \GrV \colon \RAlg \longrightarrow \mathrm{Set},
\]
which assigns to an $R$-algebra $S$ the set of discrete lattices in $S\hat{\otimes}_{R} V$. In a particular case $V = \Bbbk((t))$ for a field $\Bbbk$, a scheme structure of $\Gr_{\Bbbk((t))}$ was described in \citeleft\citen{BS88}\citepunct\citen{AMP98}\citeright. We prove the following theorem.
\begin{intrthm}[{Theorems \ref{thmGrElementRepr} and \ref{thmGrAlgSpace}}]\label{intrthmReprGras}
    Let $V$ be a Tate $R$-module. Then $\GrV$ is represented by a separated algebraic space over $R$ and, when $V$ is elementary, by a separated $R$-scheme.
\end{intrthm}

There is a natural exact structure on the category $\mathrm{Tate}(R)$ of Tate $R$-modules. We prove that, in fact, this exact structure is split, see Theorem \ref{splitting_final} (cf. \cite[Lemma 5.3]{OZ16}). In particular, it follows that the notion of {\it d-lattice} \cite[\S2.13]{BBE02} as a direct summand to a compact lattice and the notion of a discrete lattice coincide, as expected.

Further, we consider the setting when $V$ and $W$ are Tate $R$-modules, with $V$ a topological $R$-algebra and $W$ a $V$-module. In the presence of these structures, there are subfunctors
\[
	\Kr_V\subset \Gr_V, \quad \Sc_{V, W}\subset \Kr_V \times \Gr_W.
\]
To be precise, $\KrV(S)$ parametrizes all subalgebras of $V_S$, which are discrete lattices,  and $\Sc_{V, W}(S)$ parametrizes all pairs $(A, L)$, where $A\subset V_S$ is a subalgebra and $L\subset W_S$ is an $A$-module such that both $A$ and $L$ are discrete lattices. We prove in Proposition \ref{propKrScClosedGr} that these inclusions are representable by closed embeddings, so the corresponding representability results for $\Kr_V$ and $\Sc_{V, W}$ follow from Theorem \ref{intrthmReprGras}.

The general idea of Krichever correspondence is to relate certain geometric data to points of Sato Grassmannians. A natural candidate for the latter is provided by the functor $\Sc_{V,W}$. Typically, the geometric data consists of a curve $C$ over $\Spec R$, a smooth point $p$, a sheaf $\mathcal{F}$, and certain formal trivializations. 
In particular, Zariski locally on $\operatorname{Spec} R$ we can identify sections of $\mathcal{O}_C$ and $\mathcal{F}$ over the punctured formal neighborhood of $p$ with Laurent series. 
This motivates the notions of {\it twisted Laurent series} $\V$ and a {\it $\V$-module} $\W$. Namely, $\V$ is given by a topological $R$-algebra $V$, which is a Tate $R$-module, and an increasing filtration $\{B_n\}_{n\in \Z}$ such that Zariski locally on $\Spec R$ we have $V\cong R((t))$ and $B_n\cong t^{-n}R[[t]]$. The definition of $\W$ is given similarly, see Subsection \ref{sectTwistLaur} for details. In particular, transition automorphisms preserve $t^nR[[t]]$ for $n\in \Z$, see Remark \ref{remTwLaurSerGlue} for details.
In fact, the set of isomorphism classes of twisted Laurent series over $R$ is in bijection with the set $\mathrm{Pic}(R)$, see Proposition \ref{propTwLaurSerPicR} in Appendix. We also show that replacing ``Zariski locally'' with ``fpqc locally'' yields no greater generality, see Proposition \ref{propFpqcTwLaurSerZar} in Appendix.

In turn, \citeleft\citen{Mu90}\citepunct \citen{Qu97}\citeright\ suggest to use a categorical approach to Krichever correspondence. On the side of discrete lattices, we introduce categories $\Krc$ and $\Scc$ as a categorification of functors $\Kr_V$ and $\Sc_{V, W}$.  Objects in these categories are twisted Laurent series and modules over them with certain discrete lattices in them. Morphisms are defined in a natural way, see Definition \ref{dfMorphKrSc}. 

On the geometric side, we introduce categories $\Tr$ and $\Qu$ of triplets and quintets as follows. Objects of these categories are tuples $\big(S, \V, (C, p, \phi)\big)$ and $\big(S, \V, \W, (C, p, \phi, \mathcal{F}, \psi)\big)$, respectively. Here, $S$ is an $R$-algebra, $\V$ is twisted Laurent series over $S$, $\W$ is a $\V$-module, $C$ is a proper family of curves over $\Spec S$, $p\in C(S)$ is a smooth point, $\mathcal{F}$ is a fiberwise torsion-free sheaf on $C$ which is flat over $\Spec S$, and $\phi$, $\psi$ are certain isomorphisms of sections of $\mathcal{O}_C$ and $\mathcal{F}$ over the punctured formal neighborhood of $p$ with $\V$ and $\W$, respectively, see Subsection \ref{sectTriplQuint} for details. In a sense, $\phi$ and $\psi$ amounts to a choice of coordinates. 

A natural approach is to define morphisms in $\Tr$ and $\Qu$ to be {\it purely geometrical}. This can be done as follows. Define categories $\mathrm{Curv}_*$ and $\mathrm{Curv}_*^{\mathrm{tf}}$ of pointed curves and pointed curves with a fiberwise torsion-free sheaf in which objects are tuples $(S, C, p)$ and $(S, C, p, \mathcal{F})$, respectively, where $S$, $C$, $p$, and $\mathcal{F}$ are as above, and morphisms are defined in a natural way, cf. Definition \ref{dfMorphTripQuin}. Note that for any such object there are canonical formal trivializations, see Remark \ref{remPureGeomCondition}. Then morphisms in $\Tr$ and $\Qu$ are defined in such a way that the natural forgetful functors 
\[
    \Tr\longrightarrow \mathrm{Curv}_*, \quad \Qu \longrightarrow  \mathrm{Curv}_*^{\mathrm{tf}}
\]
are equivalences of categories, see Definition \ref{dfMorphTripQuin} and Remark \ref{remPureGeomCondition}. In particular, everywhere in Section \ref{sectKrichCorr}, we can consider $\mathrm{Curv}_*$ instead of $\Tr$ and $\mathrm{Curv}_*^{\mathrm{tf}}$ instead of $\Qu$, cf. Remark \ref{remEquivCatPurGeom}. The reason why we consider $\Tr$ and $\Qu$ is that they are crucial for studying moduli problems, where we start taking formal trivializations into account.

There are natural {\it Krichever functors}
\[
    \Phi\colon \Tr\longrightarrow \Krc, \quad \Psi\colon \Qu\longrightarrow \Scc.
\]
The general algebraic Krichever correspondence, which we establish, asserts that these functors induce equivalences of categories.

\begin{intrthm}[{Krichever correspondence, Theorem \ref{thmKrichCorr}}]\label{intrthmKrichCorr}
Krichever functors
\[
    \Phi\colon \Tr\longrightarrow \Krc, \quad \Psi\colon \Qu\longrightarrow \Scc
\]
are equivalences of fpqc stacks over $\operatorname{Aff}/R$.
\end{intrthm}

In \cite{Os24}, quintets were used to prove the local analog of the Deligne-Riemann-Roch isomorphism. In particular, a stack in groupoids $\mathcal{M}_{\mathrm{pr}}$ of proper quintets and the corresponding functor $\mathcal{Q}_{\mathrm{pr}}$ of isomorphism classes were constructed, together with an action of an ind-scheme related with a formal punctured disc on both. The present paper arose from D.V. Osipov's question about the representability of $\mathcal{Q}_{\mathrm{pr}}$ by a scheme and its relation with the Sato Grassmannian via the Krichever correspondence. The analytic counterpart of this question was established in \cite{ADKP88}.

To answer the above question, we fix twisted Laurent series $\V$ over $R$ and a $\V$-module $\W$. Then we define substacks $\Tr_{\V}$ and $\Qu_{\V, \W}$, where formal trivializations are taken into account in the definition of morphisms. We also define the corresponding substacks $\Krc_\V$ and $\Scc_{\V, \W}$ via the Krichever correspondence of Theorem \ref{intrthmKrichCorr}. Taking isomorphism classes, we obtain functors
\[
    \mathcal{T}_\V = \pi_0\big((\Tr_\V)^\simeq\big), \quad \mathcal{Q}_{\V, \W} =  \pi_0\big((\Qu_{\V, \W})^\simeq\big).
\]
Here, $(-)^\simeq$ means the maximal fibered subcategory in groupoids and $\pi_0(-)$ means the functor of isomorphism classes.
We also show that there are natural isomorphisms
\[
    \Kr_V \cong \pi_0\big((\Krc_\V)^\simeq\big), \quad \Sc_{V, W}\cong \pi_0\big((\Scc_{\V, \W})^\simeq\big),
\]
see Subsections \ref{sectGeomModuli} and \ref{sectModuliDiscrLat} for details. It follows from Theorem \ref{intrthmKrichCorr} that $\mathcal{T}_{\V}\cong \Kr_V$ and $\mathcal{Q}_{\V, \W}\cong \Sc_{V, W}$, whence the representability result follows from Theorem \ref{intrthmReprGras}.

\begin{intrthm}[{Theorem \ref{thmTQReprFineModuliSpace}}]\label{intrReprFunctTQ}
 $\mathcal{T}_\V$ and $\mathcal{Q}_{\V, \W}$ are separated $R$-schemes. 
\end{intrthm}

We also impose geometric conditions on triplets and quintets obtaining substacks $\Tr_{\V}^*$ and $\Qu_{\V, \W}^*$ and the corresponding subfunctors $\mathcal{T}_{\V}^*$ and $\mathcal{Q}_{\V, \W}^*$, where $* \in\{ \mathrm{sm}, \mathsf{p}_{\mathrm{a}}, \mathrm{lf}, \mathrm{st}, \mathrm{ss},\varnothing\}$, see Section \ref{sectModuliStacks} for details. In fact, $\mathcal{T}_{\V}^*$ and $\mathcal{Q}_{\V, \W}^*$ are open subschemes in schemes $\mathcal{T}_{\V}$ and $\mathcal{Q}_{\V, \W}$, respectively, see Theorem \ref{thmTQReprFineModuliSpace}. In particular, the functor $\mathcal{Q}_{R((t)), R((t))}^{\mathrm{lf}, 1}$ of isomorphism classes of quintets with an invertible sheaf $\mathcal{F}$ is representable by a scheme. By Remark \ref{remQlfQpr}, this answers D.V. Osipov's question above on the representability of the functor $\mathcal{Q}_{\mathrm{pr}}$ by a scheme. 

Using the Krichever correspondence, we also construct actions of ind-schemes on triplets and quintets, see Subsection \ref{sectActionIndTriplQuint}. Moreover, this action on $\mathcal{Q}_{R((t)), R((t))}^{\mathrm{lf}, 1}$ coincides with the action on $\mathcal{Q}_{\mathrm{pr}}$ described in \cite[Theorem 3]{Os24}, see Remark \ref{remCompActions}.

There are also higher-dimensional Krichever maps for algebraic varieties constructed in terms of higher-dimensional local fields and restricted adeles, see \citeleft\citen{Pa01}\citepunct\citen{Os01}\citeright. See also \citeleft\citen{KOZ09}\citepunct\citen{KOZ14}\citepunct\citen{KZ15}\citepunct\citen{Zh14}\citeright\ for further generalizations and applications.

A particular case of the Krichever correspondence, formulated as an isomorphism of certain functors, appears in \cite{MP99}. The general Sato Grassmannian over an arbitrary base appears in \cite{PM10}. Unfortunately, these papers contain numerous mistakes, so we do not refer to them in the body of the paper.

\subsection*{Acknowledgments} The authors are deeply grateful to their scientific advisor Denis V. Osipov for posing the question, his interest in this work, and fruitful discussions.

\section{Preliminaries}\label{sectPrelimin}
\subsection*{Notations and conventions} 
Throughout the paper, we assume that {\it all rings} are commutative with identity. All morphisms of rings are unital. 

For subsets $I, J$ of some set, we denote by $I - J$ the {\it set difference} of $I$ and $J$. However, for a closed subscheme $Z$ in a scheme $X$, we denote by $X\setminus Z$ the {\it open complement} to $Z$.

We denote by $\mathrm{Nil}(R)$ the {\it nilradical} of a ring $R$. For an element $x$ in a ring $R$, we denote by $M_x$ the localization of an $R$-module $M$ at the multiplicative set $\{1, x, x^2, \ldots\}$. We also denote $R_x$ as $R[x^{-1}]$. For a prime ideal $\mathfrak{p}\subset R$, we denote by $M_\mathfrak{p}$ the localization of $M$ at the multiplicative set $R- \mathfrak{p}$. For an $R$-algebra $S$, we denote by $M_S$ the $S$-module $M\otimes_R S$.

For a graded ring $R = \bigoplus_{n\geq 0}R_n$, a homogeneous element $x\in R$, and a graded module $M = \bigoplus_{n\in \Z}M_n$, we denote by $M_{(x)}$ the {\it zeroth component} of the graded module $M_x$. We also denote by $R_+$ the ideal $\bigoplus_{n > 0}R_n$ in $R$.

Any quasicoherent (e.g. invertible) sheaf $\mathcal{F}$ on a scheme $X$ is assumed to be a sheaf of $\mathcal{O}_X$-modules.  
For a point $x\in X$, we denote by $\kappa(x)$ the {\it residue field} of a point $x$.

For a set $T$ and a scheme $X$, we denote by $\underline{T}$ the sheafification of a constant presheaf on $X$ associated with $T$. In particular, $\underline{T}(X)$ denotes its global sections, i.e. locally constant maps $X\to T$. We also write  $\underline{T}(R)$ instead of $\underline{T}(\Spec R)$ for a ring $R$. By abuse of notation, for any section $r\in \underline{T}(X)$ and any morphism $Y\xrightarrow{f} X$, we denote by the same letter $r$ the section $f^*r\in \underline{T}(Y)$. 

For a ring $R$, we denote by 
\[
    \nu\colon R((t))^{\times}\longrightarrow \underline{\Z}(R)
\]
the homorphism which is defined by the rule
\[
    \nu(f)(\mathfrak{p}) = \nu_{\mathfrak{p}}(\bar{f}),
\]
where $f\in R((t))^{\times}$, $\mathfrak{p}\in \Spec R$, $\bar{f}$ is the image of $f$ in $\kappa(\mathfrak{p})((t))$, and $\nu_{\mathfrak{p}}$ is the standard valuation on $\kappa(\mathfrak{p})((t))^\times$, see \cite{CC13}.

For a proper integral curve $C$ over a field $\Bbbk$ with $\dim_\Bbbk H^0(C, \mathcal{O}_C) = 1$, we denote by 
\[
    \mathsf{p}_{\mathrm{a}}(C) = 1 - \chi(\mathcal{O}_C) = \dim_\Bbbk H^1(C, \mathcal{O}_C)
\]
the {\it arithmetic genus} of $C$.

By a {\it stack}, we mean a stack in categories. We use {\it stack in groupoids} to emphasize that the fibers are groupoids.

For the remainder of the paper, we fix a (discrete) ring $R$.

\subsection{Topological modules}
In this subsection, we fix the notation and recall some facts about topological modules.

In this paper, by a {\it topological $R$-module} we mean an $R$-module $V$ which has a base of neighborhoods of $0$ consisting of open $R$-submodules such that the maps $V\times V\to V, \: (x, y)\mapsto x + y$ and $R\times V\to V, \: (r, x)\mapsto rx$ are continuous. All maps between topological modules are continuous.

By a {\it topological $R$-algebra}, we mean a topological $R$-module $V$ with a continuous multiplication map $V\times V\to V, \: (x, y)\to x\cdot y$ compatible with the $R$-module structure. By our conventions, $V$ is commutative and has the identity element. Note that the topology of $V$ is generated by {\it open $R$-submodules}, not open ideals.
By a {\it $V$-module}, we mean a topological $R$-module $W$ with a continuous $R$-bilinear map $V\times W\to W$, $v\times w\mapsto v\cdot w$, satisfying the usual module axioms. Similarly, the topology of $W$ is generated by {\it open $R$-submodules}, not open $V$-submodules. A typical example is the ring of Laurent series $R((t))$ as a module over itself.

By a {\it complete} $R$-module, we will mean a topological $R$-module $V$ such that the natural map $V\to \varprojlim_{U}V/U$ is a topological isomorphism, where the limit is taken over all open submodules of $V$, and the topology of this limit is the weakest topology such that all projections to $V/U$ are continuous. In particular, a complete module is Hausdorff.
 
\begin{df}\label{dfTopDual}
   Let $V$ be a topological $R$-module. Define the {\it dual module} 
   $V^{*}$ to be the set of continuous $R$-linear maps from $V$ to $R$ with the compact-open topology, i.e. the base of neighborhoods of $0$ in $V^*$ consists of modules $K^\perp = \{\varphi\in V^*\mid \varphi(K) = 0\}$, where $K\subset V$ is a compact subset.
\end{df}

Note that $(-)^*$ is a contravariant endofunctor on the category of topological $R$-modules.
Moreover, for any topological $R$-module $V$ the dual module $V^*$ is Hausdorff. 
But note that $V^*$ is not always complete, even if $V$ is complete. For example, consider $V = \bigoplus_{\alpha < \omega_1}Re_\alpha$, where $\omega_1$ is the first uncountable ordinal, with the topology given by the base $U_\beta = \bigoplus_{\alpha\geq \beta} Re_\alpha$ of neighborhoods of $0$, where $\beta < \omega_1$. Then $V$ is complete, any compact set in $V$ is finite, but $V^*$ is not complete. This is an $R$-module analogue of the Leptin--Noble--Banaszczyk example, see \cite[Section 1]{HK25}. 

Observe that the compact-open topology on $V^*$ is stronger than the {\it weak topology}, i.e. the weakest topology such that $ev_{x}: V^{*} \to R, \: \varphi\mapsto \varphi(x)$ are continuous for all $x\in V$. But for a discrete $R$-module $V$ both topologies on $V^*$ coincide, since the only compact subsets of $V$ are the finite ones.

\begin{example}\label{ExamplePfree}
	Let $F = \bigoplus_{I} R$ be a discrete free $R$-module with a basis $\{e_i\}_{i\in I}$. Then $F^{*} = \prod_{I} R$ with the base of topology given by open submodules of the form $\{e_i\}^\perp_{i\in I_0} = \prod_{I_{0}} \{0\} \times \prod_{I-I_{0}} R$, where $I_{0}$ is a finite subset of $I$. In particular, if $I$ is finite, there is a (non-canonical) topological isomorphism $F\cong F^*$.
\end{example}

\begin{prop}\label{duality1}
Let $P$ be a discrete projective module over $R$. Then the natural map $P \to P^{**}$ is a topological isomorphism.
\end{prop}
\begin{proof}
Since $P$ is a direct summand of a free $R$-module, it suffices to assume that $P = \bigoplus_I R$. By Example \ref{ExamplePfree}, $P^* = \prod_I R$ has a base of neighborhoods consisting of submodules $\prod_{I_{0}} \{0\} \times \prod_{I-I_{0}} R$, where $I_0$ is finite. Hence any continuous homomorphism $P^*\to R$ factors through $\prod_{I_0}R$ for some finite $I_0$. Thus $P^{**} = \bigoplus_I R$ set-theoretically. One can also see that the set $K = \{e_i\}_{i\in I}\cup \{0\}$ is compact, where $e_i\in \prod_I R$ is $1$ in $i$-th place and $0$ elsewhere. Observe that $K^\perp = \{0\}$. Hence $P^{**}$ has the discrete topology.  
\end{proof}

\begin{rem}
Note that if one considers the weak topology on $V^*$, then the topology on $\big(\bigoplus_I R\big)^{**}$ is not discrete for infinite $I$. 
\end{rem}

\begin{df}\label{DefBaseChange}
    Let $R\to S$ be a morphism of discrete rings and let $V$ be a topological $R$-module.
    Define 
    $$V_S := V\hat{\otimes}_R S = \varprojlim_U (V/U\otimes_R S),$$   
    where projective limit is taken over all open submodules $U\subset V$, with the weakest topology such that the natural morphisms $V_S\to V/U\otimes_R S$ are continuous for all $U\subset V$.
\end{df}

Note that $V_S$ is a complete $S$-module as a completed tensor product. In particular, $V_R = \hat{V}$ is the completion of $V$. If $V$ is a topological $R$-algebra, then $V_S$ is a topological $S$-algebra for any $R$-algebra $S$ by \cite[Chapter III, \S 6.5, Theorem 1]{Bo89}. Similarly, if $W$ is a $V$-module, then $W_S$ is a $V_S$-module.

\begin{lemma}[{cf. \citeleft\citen{BBE02}\citemid \S2.11\citepunct \citen{EGAI}\citemid Chapitre 0, \S7.7\citeright}]\label{LemmaBaseChange}
    Let $V$ be a topological $R$-module and let $S$ be an $R$-algebra. 
    \begin{enumerate}[label = \arabic*), itemsep=0.03em]

        \item If $V\cong V_1\oplus V_2$ is a topological isomorphism for some topological $R$-modules $V_1, V_2$, then $V_S\cong (V_1)_S\oplus (V_2)_S$ as topological $S$-modules.

        \item For any $S$-algebra $S'$ we have a topological isomorphism $(V_S)_{S'} \cong V_{S'}$ of $S'$-modules.

        \item Let $W$ be a complete $S$-module. Then there is a natural isomorphism
        $$\mathrm{Hom}_{R}(V, W) \cong \mathrm{Hom}_S(V_S, W).$$
    \end{enumerate}
\end{lemma}
\begin{proof}
    The proof is straightforward.
\end{proof}

\begin{example}\label{ExampleBaseChange} Let $R\to S$ be a morphism of discrete rings and let $V$ be a topological $R$-module.
\begin{enumerate}[label = \arabic*)]
    \item If $V$ is discrete, then $V_S = V\otimes_R S$ is the usual tensor product.
    \vskip 0.03in

    \item Let $V = \prod_I R$
    with the topology as in Example \ref{ExamplePfree}. Then $V_S =\prod_I S$ with analogous topology.
\end{enumerate}
\end{example}

The following definition is well-defined by \cite[Chapter III, \S\S6-7]{Bo89}.

\begin{df}\label{DefHomFunctor}
	\begin{enumerate}[label = \arabic*), itemsep = 0.03em, leftmargin=*, itemindent=0pt]
    \item Let $V_1, V_2$ be topological $R$-modules. Define a functor $\Hom(V_1, V_2)\colon \RAlg\to 		\mathrm{Set}$ as
    $$\Hom(V_1, V_2)(S) = \mathrm{Hom}_S\big((V_1)_S, (V_2)_S\big),$$
    i.e. $S$-points are continuous $S$-linear maps $(V_1)_S\to (V_2)_S$. Denote by $\Aut(V)$ the subfunctor of invertible elements in $\Hom(V, V)$. 
    
   \item For a topological $R$-algebra $V$, denote by $\Autalg(V)$ the subfunctor of $\Aut(V)$ of {\it continuous $S$-algebra automorphism} of $V_S$, i.e. $\Autalg(V)(S) = \AutS(V_S)$.
    
    \item For a $V$-module $W$, define a functor of {\it semilinear automorphisms} as follows
   \[
   		\Aut^{\mathrm{sl}}(V, W)(S) = \{(\sigma, \theta)\in \Aut^{\mathrm{alg}}(V)(S)\times\Aut(W)(S)\mid \forall\, v\in V_S, w\in W_S\colon  \theta(vw) = \sigma(v)\theta(w)\}.
   \]

   \end{enumerate}
\end{df}

Denote for an $R$-algebra $S$ maps $b_1, b_2\colon S\to S\otimes_R S$, $b_1(s) = s\otimes 1$, $b_2(s) = 1\otimes s$. By abuse of notation, for a topological $S$-module $W$ we will denote by the same letter $b_i\colon W\to W_{S\otimes_R S}$ the natural map induced by the map $b_i\colon S\to S\otimes_R S$. 

The next lemma establishes the flat descent for the functor $\Hom(R, V)$. 

\begin{lemma}\label{RemDescentTopMod}
    Let $V$ be a complete $R$-module. Let $R\to S$ be a faithfully flat ring map. Then the natural map
    $$V \longrightarrow \ker(V_S\xrightarrow{b_2 - b_1} V_{S\otimes_R S})$$
    is a topological isomorphism, where topology on the right hand side is the subspace topology.
\end{lemma}
\begin{proof} Denote $S' = S\otimes_R S$.
    Observe that
    $$V_S = \varprojlim_U (V/U \otimes_R S), \quad V_{S'} = \varprojlim_U (V/U \otimes_R S'),$$
    where the limit is taken over all open submodules of $V$. By the flat descent for discrete modules $V/U$ \cite[Tag 023N]{Sta} and the definition of the topology on $\varprojlim_U$, we obtain the assertion, since kernels commute with limits.
\end{proof}

\subsection{Perfect complexes} Denote by $D(R)$ the derived category of the category of $R$-modules. 
    An object $M^\bullet$ of $D(R)$ is called {\it perfect} if it is quasi-isomorphic to a bounded complex of finitely generated projective $R$-modules.

    \begin{lemma}[{\cite[Tag 0BYP]{Sta}}]\label{locallyzero}
    Let $M^{\bullet}$ be a perfect complex of $R$-modules. Suppose that for $\mathfrak{p} \in \Spec R$ the complex $M^{\bullet}\otimes_R^{\mathbf{L}} \kappa(\mathfrak{p})$ is quasi-isomorphic to $0$. Then there exists an element $f \notin \mathfrak{p}$ such that $M^{\bullet}\otimes R_{f}$ is quasi-isomorphic to $0$.
\end{lemma}
\begin{proof}
After localization at $\mathfrak{p}$, we can assume that $M^{\bullet}_\mathfrak{p}$ is a bounded complex of finite free $R_{\mathfrak{p}}$-modules. Since then $M^{\bullet}_{\mathfrak{p}}\otimes_R^{\mathbf{L}} \kappa(\mathfrak{p}) = M^{\bullet}_{\mathfrak{p}}\otimes_R\kappa(\mathfrak{p})$, we obtain by induction and the Nakayama lemma that $\ker(M^i_{\mathfrak{p}}\to M^{i + 1}_{\mathfrak{p}})$ is a finite projective $R_{\mathfrak{p}}$-module and $H^i(M^{\bullet}_{\mathfrak{p}}) = 0$ for any $i\in \Z$. Since $H^i(M^{\bullet}_{\mathfrak{p}}) = H^i(M^{\bullet})_{\mathfrak{p}}$ and $M^{\bullet}$ is perfect, one can see that there is $f\notin \mathfrak{p}$ such that $H^i(M^{\bullet})_f = 0$ for $i\in \Z$, hence the statement follows.
\end{proof}

\begin{lemma}[{\cite[Tag 068V]{Sta}}]\label{locality}
    Let $M^{\bullet}$ be a perfect complex of $R$-modules. Then the following conditions are equivalent.
    \begin{enumerate}[label = \arabic*)]
        \item $M^{\bullet}$ is quasi-isomorphic to $0$.
        \vskip 0.01in
        
        \item For all $\mathfrak{p} \in \Spec R,\: M^{\bullet}\otimes_R^{\mathbf{L}} \kappa(\mathfrak{p})$ is quasi-isomorphic to $0$.
    \end{enumerate}
\end{lemma}
\begin{proof}
The implication $1)\Rightarrow 2)$ is clear. The implication $2) \Rightarrow 1)$ follows from Lemma \ref{locallyzero}.
\end{proof}

\begin{lemma}\label{LemmaPerfComplexes}
Let $M$ be an $R$-module and let $L, N, N'$ be submodules. Assume that $N'\subset N$ and $N/N'$ is a finitely generated projective $R$-module. Then
\begin{enumerate}[label = \arabic*)]
\item the complex $L\oplus N\longrightarrow M$ is perfect iff the complex $L\oplus N'\longrightarrow M$ is perfect.
\end{enumerate}
If, moreover, $L + N = L + N' = M$, then 
\begin{enumerate}[label = \arabic*)]
\setcounter{enumi}{1}
\item $L\cap N/L\cap N' \cong N/N'$,

\item $L\cap N$ is finitely generated projective iff $L\cap N'$ is finitely generated projective.
\end{enumerate}
\end{lemma}
\begin{proof}
Consider the exact sequence of complexes
\begin{center}
\begin{tikzcd}
	0 \arrow[r] & N'\arrow[r]\arrow[d] & N\arrow[r]\arrow[d] &N/N' \arrow[r]\arrow[d] & 0 \\
	0 \arrow[r] & M/L\arrow[r] & M/L\arrow[r] & 0 \arrow[r] & 0.
\end{tikzcd}
\end{center}
One can deduce item $1$ from \cite[Tag 066R]{Sta}. If $L + N = L + N' = M$, then the vertical arrows are surjective, and item $2$ and item $3$ follow from the snake lemma.
\end{proof}

For a perfect complex $M^\bullet$, its {\it Euler characteristic} is
\[
    \chi(M^\bullet)\colon \Spec R\longrightarrow  \Z, \quad \mathfrak{p}\longmapsto \sum_i(-1)^i\dim_{\kappa(\mathfrak{p})}H^i\big(M^{\bullet}\otimes^{\bf L}_R\kappa({\mathfrak{p}})\big).
\]
By \cite[Tag 0BDJ]{Sta}, $\chi(M^\bullet)\in \underline{\Z}(R)$.

\subsection{Functors on affine $R$-schemes}\label{sect 1.3}
First, let us fix some notation.  

\begin{enumerate}[label = \arabic*), itemsep=0.03in, leftmargin=*, itemindent=0pt]
    \item An {\it $R$-scheme} or {\it scheme over $R$} is a scheme $X$ with a structure morphism $X\to \mathrm{Spec}\: R$. A {\it morphism} between $R$-schemes is a morphism of schemes compatible with structure morphisms to $\mathrm{Spec}\: R$.

    \item Let $\mathrm{Aff}/R = (\RAlg)^{op}$ and $\mathrm{Sch}/R$ be the categories of affine and all $R$-schemes. 

    \item For an $R$-scheme $X$ we will denote by the same letter the corresponding functor of points from $\RAlg$ to $\mathrm{Set}$.

    \item If for a functor $F\colon \RAlg\to \mathrm{Set}$ we have $F\cong X$ as functors for some $R$-scheme $X$, then we say that $F$ is a {\it scheme} or {\it representable by a scheme}.

    \item Denote by $\times_R$ the fibered product over $\mathrm{Spec}\: R$ in $\mathrm{Sch}/R$ and $\mathrm{Aff}/R$.

    \item For functors $F, G\colon \RAlg\to \mathrm{Set}$ denote by $F\times G$ the functor $S\mapsto F(S)\times G(S)$ for an $R$-algebra $S$. If we need to emphasize the base ring $R$, we will denote this product as $F\times_R G$. This notation coincides with the product in $\mathrm{Sch}/R$.

    \item \cite[Tag 025Y]{Sta} By an {\it algebraic space over $R$}, we mean a functor $F\colon \RAlg \to \mathrm{Set}$ satisfying the sheaf condition for the fppf topology such that there exists a $R$-scheme $X$ and a surjective, \'etale morphism $X\to F$ (in the sense of \cite[Tag 025V]{Sta}) and for any $R$-scheme $Y$ and any morphism $Y\to F\times F$ the functor $F\times_{F\times F} Y$ is representable.

    \item \citeleft\citen{SGA4_1}\citemid Expos\'e I, \S8\citepunct \citen{GO15}\citemid \S5\citeright\ An {\it ind-scheme} over $R$ is a functor $X\colon \RAlg\to \mathrm{Set}$ that can be expressed as a filtered colimit of $R$-schemes.
\end{enumerate}

\begin{rem}\label{RemContinueAffSch}
    It is a well known fact \cite[Tags 020W, 021E, 021V, and 022H]{Sta} that a functor $F\colon \RAlg\to \mathrm{Set}$, satisfying the corresponding sheaf condition for the Zariski/\'etale/fppf/fpqc topology, can be uniquely (up to an isomorphism) continued to a Zariski/\'etale/fppf/fpqc sheaf $\tilde{F}\colon (\mathrm{Sch}/R)^{op}\to \mathrm{Set}$.
\end{rem}

\begin{df}[{cf. \cite[Tag 025V]{Sta}}]\label{DefClosedOpenEmb}
    Let $G, F\colon \RAlg\to \mathrm{Set}$ be functors. A morphism $G\to F$ is {\it representable by a closed} (resp. {\it open}) {\it embedding} if for any affine $R$-scheme $X$ and any morphism $X\to F$ the functor $G\times_F X$ is representable by a closed (resp. open) subscheme of $X$.
\end{df}

\begin{rem}
    It is more customary to define a morphism of functors, which is representable by a closed or open embedding, by letting $X$ in Definition \ref{DefClosedOpenEmb} be {\it any} $R$-scheme. Though one can see that these two definitions actually coincide. 
\end{rem}

\begin{df}[{\cite[Tag 01JI]{Sta}}]
    Let $F\colon \RAlg\to \mathrm{Set}$ be a functor. Then a collection $(F_i)_{i\in I}$ of subfunctors of $F$ is an {\it open cover} of $F$ if $F_i\subset F$ is representable by an open embedding for every $i\in I$ and for any $R$-scheme $X$ and any morphism $X\to F$ pullbacks $\{U_i = F_i\times_F X \to X\}_{i\in I}$ form an open cover of $X$.
\end{df}

Recall a well known result on representability of a functor (see also Remark \ref{RemContinueAffSch}).

\begin{prop}[Representability criterion, {\cite[Tag 01JJ]{Sta}}]\label{RepresentCriterion}
    Let $F\colon \RAlg\to \mathrm{Set}$ be a functor. Assume that
    \begin{enumerate}[label = \arabic*)]
        \item $F$ satisfies the sheaf condition for the Zariski topology,

        \item there exists an open cover $(F_i)_{i\in I}$ of $F$ by representable subfunctors.
    \end{enumerate}
    Then $F$ is representable by an $R$-scheme.
\end{prop}

Recall that for a morphism of rings $f\colon R\to S$ there is an adjoint pair of functors
\[
    f_!\colon \mathrm{Fun}(\SAlg, \mathrm{Set})\rightleftarrows \mathrm{Fun}(\RAlg, \mathrm{Set})\,\mathord{:}f^* ,
\]
i.e. $f_!$ is left adjoint to $f^*$ \cite[Tag 0494]{Sta}. More precisely, if $u\colon \SAlg\to \RAlg$ denotes the forgetful functor induced by $f$, then $f^*(F) = F\circ u$, $f_!(F) = \mathrm{Lan}_uF$, i.e. $f_!(F)$ is the left Kan extension of $F$ along $u$. In other words, for $A\in \RAlg$,
    \[
        f_{!}(F)(A) = \bigsqcup_{\varphi\colon S\to A} F(A_{\varphi}),
    \]
    where $A_{\varphi}$ means $A$ with the induced $S$-algebra structure by $\varphi$. We will denote $f^*(F)$ as $F_S$.

    Note that both $f^*$ and $f_!$ preserve representable functors and sheaves for the Zariski/\'etale/fppf/fpqc topologies, namely, if $X$ is an $S$-scheme, then $f_!(X) = X$ considered as an $R$-scheme via $f$. In particular, if $F, G$ are representable by $S$-schemes and  $g\colon F \to G$ is representable by a closed embedding, then $f_!(g)\colon f_{!}(F) \to f_!(G)$ is also representable by a closed embedding.

    By \cite[Tag 03EE]{Sta}, $f_!f^*(X) = X\times \Spec S$ for any $X\in \mathrm{Fun}(\RAlg, \mathrm{Set})$. Hence, since $f_!$ commutes with fibered products \cite[Tag 04BB]{Sta}, we obtain
    \[
        f_!(X_S\times_{Y_S}\Spec S) \cong X\times_Y \Spec S,
    \]
    where $X\to Y$ and $\Spec S\to Y$ are morphisms in $\mathrm{Fun}(\RAlg, \mathrm{Set})$.

    For $F\in \mathrm{Fun}(\RAlg, \mathrm{Set})$ and $x, y\in F(R)$, denote by
    \[
        \mathrm{Eq}(x, y) = \mathrm{Eq}\big(\Spec R \overset{x}{\underset{y}{\rightrightarrows}} F\big)
    \]
    the corresponding {\it equalizer} in $\mathrm{Fun}(\RAlg, \mathrm{Set})$.
    
    \begin{prop}\label{reprClosedEmb}
    Let $X, Y\in \mathrm{Fun}(\RAlg, \mathrm{Set})$ and let $g\colon X\to Y$. Suppose that for any $R$-algebra $S$ and any $S$-point $\Spec S \to Y$, there exist the following data
    \begin{enumerate}[label = \arabic*)]
        \item a functor $G\in \mathrm{Fun}(\SAlg, \mathrm{Set})$ which is representable by an affine $S$-scheme,
        \item a pair of $S$-points $x, y \in G(S),$
        \item an isomorphism $X_{S}\times_{Y_{S}} \Spec S \xrightarrow{\sim} \mathrm{Eq}(x,y)$ in $\mathrm{Fun}(\SAlg, \mathrm{Set})$.
    \end{enumerate}
    Then $g$ is representable by a closed embedding.
\end{prop}
\begin{proof}
    Since $\mathrm{Eq}(x,y)$ is the equalizer of maps of affine $S$-schemes, it is clear that $\mathrm{Eq}(x,y)\to \Spec S$ is a closed embedding. Therefore, $X_{S}\times_{Y_{S}} \Spec S \to \Spec S$ is also a closed embedding. Taking $f_!$, we obtain that $X\times_Y \Spec S\to \Spec S$ is a closed embedding, from what the assertion follows.
\end{proof}

\section{Tate $R$-modules and lattices}\label{sectTateMod}
\subsection{Tate $R$-modules}\label{sectTateSubsect}
Recall some generalities on Tate $R$-modules which were introduced by Drinfeld \cite{Dr06}. For the sake of completeness, we provide detailed proofs of the following statements.

\begin{df}[{\citeleft\citen{Dr06}\citemid Definition 3.2.1\citepunct \citen{BBE02}\citemid \S2.11\citeright}] Let $P, Q$ be projective $R$-modules. 
\begin{enumerate}[label = \arabic*), itemsep=0.03em]
    \item A topological $R$-module of the form $P^{*}$ is called {\it linearly compact Tate $R$-module}.
    \item A topological $R$-module of the form $P^{*} \oplus Q$ is called an {\it elementary Tate $R$-module}.
    \item A {\it Tate $R$-module} is a direct summand of an elementary Tate $R$-module.
\end{enumerate}

\end{df}

In particular, any Tate $R$-module is complete. One can verify using Remark \ref{RemarkSummandStandardTate} below that the topologies on $V^*$ in the sense of \cite[\S 3.2.4]{Dr06} and in the sense of Definition \ref{dfTopDual} coincide.

\begin{df}
Let $I, J$ be arbitrary sets. We call the module $\bigoplus_I R \oplus \prod_J R$ a {\it standard Tate $R$-module}, where we consider $\prod_J R$ with the topology described in Example \ref{ExamplePfree}.
\end{df}

\begin{rem}\label{RemarkSummandStandardTate}
    Note that every Tate $R$-module is a direct summand of a standard one. In particular, the base of neighborhoods of $0$ can be taken as an image of the base of neighborhoods of $0$ in a standard Tate $R$-module, and the latter can be generated by explicit compact lattices, see Remark \ref{RemBUB}.
\end{rem}

\begin{prop}[{\cite[\S\S 3.2.4--3.2.5]{Dr06}}]\label{PropBaseChangeTateMod}
    Let $V$ be a Tate $R$-module. Then $V^*$ is a Tate $R$-module and $V_S$ is a Tate $S$-module for any $R$-algebra $S$.
\end{prop}
\begin{proof}
    For standard Tate $R$-modules the statement follows from Lemma \ref{LemmaBaseChange} and Example \ref{ExampleBaseChange}. The general case follows from Remark \ref{RemarkSummandStandardTate} and Lemma \ref{LemmaBaseChange}.
\end{proof}

\begin{prop}\label{PropDualBaseChange}
    Let $V$ be a Tate $R$-module. Then $(V_S)^*\cong (V^*)_S$ as Tate $S$-modules for any $R$-algebra $S$.
\end{prop}
\begin{proof}
	First, let us construct a natural morphism $(V^*)_S\to (V_S)^*$. From Definition \ref{DefHomFunctor}, we obtain a natural morphism of $R$-modules $V^* \to (V_S)^*$. This morphism is continuous if $V$ is standard by Example \ref{ExamplePfree} and Example \ref{ExampleBaseChange}. For general $V$ it is continuous by Remark \ref{RemarkSummandStandardTate} and \cite[Chapter III, \S6.2, Proposition 4]{Bo89}. By Lemma \ref{LemmaBaseChange} and Proposition \ref{PropBaseChangeTateMod}, we obtain a natural continuous morphism $(V^*)_S\to (V_S)^*$.

    Let $V = \bigoplus_I R\oplus \prod_J R$ be a standard Tate $R$-module. Then $V^* = \prod_I R\oplus \bigoplus_J R$ and $V_S = \bigoplus_I S\oplus \prod_J S$ by Example \ref{ExamplePfree} and Example \ref{ExampleBaseChange}. Thus we obtain $(V^*)_S\cong (V_S)^*$. 

    If $V$ is an arbitrary Tate $R$-module, then, by Remark \ref{RemarkSummandStandardTate}, there exists a Tate $R$-module $W$ such that $V\oplus W$ is standard. Since there are natural continuous maps $(V^*)_S\to (V_S)^*$, $(W^*)_S\to (W_S)^*$ and their sum $(V^*)_S\oplus(W^*)_S\to (V_S)^*\oplus (W_S)^*$ is a topological isomorphism by the previous case, we obtain that the map $(V^*)_S\to (V_S)^*$ is also a topological isomorphism.
\end{proof}

\begin{lemma}[{\cite[Theorem 3.2(c)]{Dr06}}]\label{projective}
    Let $L$ be a discrete Tate $R$-module. Then $L$ is projective.
\end{lemma}
\begin{proof}
    By Remark \ref{RemarkSummandStandardTate}, $L$ is a direct summand of the standard Tate $R$-module $V = F \oplus \prod_I R$, where $F$ is a free discrete $R$-module. In other words, there is a topological isomorphism $T\oplus L \cong V$ for some Tate $R$-module $T$. Since $L$ is discrete, $T$ is open in $V$. By definition of the topology of $V$, there exists a finite subset $I_0\subset I$ such that $\prod_{I - I_0} R \subset T$. Taking quotients by $\prod_{I - I_0} R$, we obtain a topological isomorphism $L \oplus T' \cong F \oplus \prod_{I_0} R$, where $T' = T/\prod_{I - I_0} R$. Since the module on the right hand side is free, we obtain that $L$ is projective.
\end{proof}

\begin{prop}[{\cite[\S 3.2.4]{Dr06}}]\label{PropEquivCat}
For any Tate $R$-module $V$ the natural map $V \to V^{**}$ is a topological isomorphism. In particular, the functor $(-)^{*}\colon \mathrm{Tate}(R) \to \mathrm{Tate}(R)^{op}$ is an equivalence of categories.
\end{prop}
\begin{proof}
    The assertion easily follows from \cite[Chapter III, \S6.2, Proposition 4]{Bo89}, Proposition \ref{duality1}, and Example \ref{ExamplePfree}.
\end{proof}

\begin{lemma}[{cf. \cite[Theorem 3.3]{Dr06}}]\label{CompactAfterBaseChange}
    Let $R\to S$ be a faithfully flat ring map. Let $V$ be a complete $R$-module such that $V_{S}$ is linearly compact Tate $S$-module. Then $V$ is a linearly compact Tate $R$-module.
\end{lemma}
\begin{proof} Denote $S' = S\otimes_R S$.
    By our assumptions, $V_{S} \cong Q^{*},$ where $Q$ is a discrete projective $S$-module. This defines a descent datum for $Q^*$ relative to $R\to S$, i.e. an isomorphism $\sigma\colon (Q^*)_{S'}\xrightarrow{\sim} (Q^*)_{S'}$, where these two completed tensor products are taken via maps $b_1$ and $b_2$ (see notation before Lemma \ref{RemDescentTopMod}), satisfying the usual cocycle condition. By Proposition \ref{PropEquivCat}, this also defines a descent datum for $Q$. By \citeleft\citen{RG71}\citemid Th\'eor\`eme 3.1.3\citepunct \citen{Pe10}\citemid Theorem 9.6\citeright, there exists a discrete projective $R$-module $P$ such that $P_S\cong Q$. By Proposition \ref{PropDualBaseChange}, $(P^*)_S = (P_S)^*\cong Q^*$. By construction of $P$ and Lemma \ref{RemDescentTopMod}, 
    $$V = \ker(V_S\xrightarrow{b_2 - b_1} V_{S'}) \cong \ker(Q^* \xrightarrow{b_2 - \sigma\circ b_1} (Q^*)_{S'}) \cong \ker\big((P^*)_S\xrightarrow{b_2 - b_1} (P^*)_{S'}\big) = P^*.$$
\end{proof}

We aim to introduce an exact structure on $\operatorname{Tate}(R)$, which will turn out to be split exact. This holds for Tate $R$-modules with a countable base of neighborhoods of $0$ by \cite[Lemma 5.3]{OZ16}. 
Before doing so, however, we establish several auxiliary splitting results. 

\begin{prop}\label{split}
    Let $L$ be a discrete closed submodule of a topological $R$-module $V$. Suppose that there is a topological isomorphism $V/L \cong Q^{*}$ for some discrete projective $R$-module $Q$. Then there exists a continuous retraction $r\colon V \to L$ (i.e., $r$ is continuous and $r|_L = \id_L$).
\end{prop}
\begin{proof}
    Denote by $\pi\colon V \to Q^{*}$ the induced open projection. Note that finding the continuous splitting of the inclusion $L \to V$ is the same as finding the continuous splitting of $\pi:V \to Q^*,$ and the latter is the same as finding the splitting of $\pi \oplus \text{id}_{(Q')^{*}}: V \oplus (Q')^{*} \to Q^{*} \oplus (Q')^{*}$ for any discrete $R$-module $Q'$. Thus, taking $\bigoplus_I R = Q\oplus Q'$ instead of $Q$, we can assume that $Q$ is free, so that $Q^* = \prod_I R$.
    Therefore there is a sequence of topological $R$-modules   
    $$ 0 \longrightarrow L \longrightarrow V \longrightarrow \prod_I R \longrightarrow 0$$
    which is set-theoretically exact.
    
    By hypothesis, $L$ is a discrete submodule, so there exists an open submodule $V_{0} \subset V$ such that $\pi |_{V_0}$ is injective. Moreover, $\pi$ is open, so $\pi(V_{0})$ is an open subset of $ \prod_I R$ and $\pi|_{V_{0}}: V_{0} \to \pi(V_{0})$ is a topological isomorphism. It follows that there exists a finite subset $I_{0} \subset I$ such that $\prod_{I_{0}} \{0\} \times \prod_{I-I_{0}} R \subset \pi(V_{0}).$ Let $U_{0}\subset V_{0}$ be the preimage of this module with respect to $\pi|_{V_0}$. By definition, $U_{0}$ is open in $V$. Denote by $\{e_{i}\}_{i\in I_{0}}$, the standard basis of the free module $\prod_{I_{0}}R \subset \prod_I R$. For any $i\in I_0$ choose an arbitrary lift $u_{i} \in V$ of $e_i$. Let $U\subset V$ denote a submodule generated by $U_{0}$ and the elements $\{u_{i}\}_{i\in I_0}.$ Note that $U$ is open because it contains $U_0$. It also bijectively maps to $\prod_I R.$ Since $\pi$ is open, it follows that $\pi|_{U}$ is a topological isomorphism. Thus $(\pi|_U)^{-1}\colon \prod_I R\to V$ is a continuous section of $\pi$.
\end{proof}

\begin{cor}\label{split2}
    Suppose that we have an exact sequence of topological $R$-modules
    \begin{equation*}
0 \longrightarrow V_{0} \overset{i}{\longrightarrow} V_{1} \overset{\pi}{\longrightarrow} V_{2} \longrightarrow 0
    \end{equation*}
such that all arrows are continuous, $i$ is a closed embedding, and $\pi$ is an open surjection. Suppose that $V_{0}$ is discrete and $V_{2}$ is a Tate $R$-module. Then there exists a continuous splitting $s\colon V_{2} \to V_{1}.$
\end{cor}
\begin{proof}
    Using the same argument as in the proof of Proposition \ref{split}, we can assume that $V_{2}$ is a standard Tate $R$-module, i.e. $V_{2} = F_{0} \oplus F_{1}^{*}$, where $F_{0}$ and $F_{1}$ are discrete free $R$-modules.

    Consider a morphism of exact sequences
    \begin{center}
    \begin{tikzcd}
    0\arrow{r} & V_0\arrow{r}\arrow{d} & V_1    \arrow{r}\arrow{d} & V_2 \arrow{r}\arrow{d} & 0 \\
    0\arrow{r} & 0 \arrow{r} & F_0 \arrow{r} & F_0 \arrow{r} & 0,
\end{tikzcd}
\end{center}
where the map $V_1\to F_0$ is equal to the composition $V_1\to V_2\to F_0$. Let $V' = \ker(V_1\to F_0)$. Since all maps are continuous, we see that $V'$ is a closed submodule of $V_1$. But $V'$ is also open as a kernel of a map to a discrete module. Taking the kernels in the above diagram, we obtain by the snake lemma an exact sequence
$$0 \longrightarrow V_{0} \longrightarrow V' \longrightarrow F_1^* \longrightarrow 0.$$
By definition, the first map is a closed embedding. Note that the second map is open as a composition $V'\to V_1\to V_2\to F_1^*$ of open maps.
By Proposition \ref{split}, there is a topological isomorphism $V' = V_0 \oplus F_1^*$. It remains to note that since $F_0$ is free and discrete and $V_1\to F_0$ is a continuous surjection, there is a continuous section $s'\colon F_0\to V_1$ such that the induced composition $F_0\xrightarrow{s'}V_1\to V_2= F_0 \oplus F_1^*$ is the standard inclusion. Thus we obtain a topological isomorphism $V_1\cong F_0 \oplus V' = F_0 \oplus V_0\oplus F_1^* = V_0\oplus V_2$. From this the assertion follows.
\end{proof}

\begin{lemma}\label{surjection_on_duals}
    Suppose we have an exact sequence of topological $R$-modules
    \begin{equation*}
0 \longrightarrow V_{0} \overset{i}{\longrightarrow} V_{1} \overset{\pi}{\longrightarrow} V_{2} \longrightarrow 0
    \end{equation*}
such that all arrows are continuous, $i$ is a closed embedding, and $\pi$ is an open surjection. Suppose that $V_{0}$ and $V_{2}$ are Tate $R$-modules. Then the dual map $i^{*}\colon V_{1}^{*} \to V_{0}^{*}$ is surjective.
\end{lemma}
\begin{proof}
    We can assume that $V_{0} = F_{0} \oplus F_{1}^{*}$, where $F_{0}, F_{1}$ are free discrete $R$-modules (the argument is similar to the one used in Proposition \ref{split}). Suppose that $\varphi\colon V_{0} \to R$ is a continuous $R$-linear map. By definition of the topology on $V_0$, there is a finitely generated free splittable submodule $F\subset F_{1}$ such that $F^{\perp} \subset \ker \varphi.$ We have an exact sequence
    \begin{equation*}
    0 \longrightarrow V_{0}/F^{\perp} \overset{i'}{\longrightarrow} V_{1}/F^{\perp} \overset{\pi'}{\longrightarrow} V_{2} \longrightarrow 0
    \end{equation*}
    Note that $V_{0}/F^{\perp}$ is discrete and free because $F_{1}^{*}/F^{\perp} \cong F^{*}$. By construction, $\pi'$ is an open surjection and $i'$ is a closed embedding (consider $V_0/F^\perp$ as the preimage of $0\in V_1/V_0$ in $V_1/F^\perp$ and use \cite[Chapter III, \S2.6, Proposition 18 and Chapter III, \S2.8, Remarks to Proposition 24]{Bo89}).
    But this sequence splits by Corollary \ref{split2}. Thus we obtain a composition of continuous maps
    $$V_0\longrightarrow V_1\longrightarrow V_1/F^\perp \longrightarrow V_0/F^\perp \longrightarrow R,$$
    where the third map comes from the above splitting and the last one is induced by $\varphi$. Since this composition equals $\varphi$ by construction, the statement follows.
\end{proof}

The following definition introduces an exact structure on $\operatorname{Tate}(R)$.

\begin{df}\label{dfAdmSeq}
    A sequence of Tate $R$-modules
    \begin{equation}\label{seq}
0 \longrightarrow V_{0} \overset{i}{\longrightarrow} V_{1} \overset{\pi}{\longrightarrow}  V_{2} \longrightarrow 0
    \end{equation}
is called {\it admissible exact} if it is exact as a sequence of $R$-modules, $i$ is a closed embedding, and $\pi$ is an open surjection.
\end{df}

\begin{thm}\label{splitting_final}
    Every admissible exact sequence of Tate $R$-modules splits.
\end{thm}
\begin{proof}
    Let 
\begin{equation*}
0 \longrightarrow V_{0} \overset{i}{\longrightarrow} V_{1} \overset{\pi}{\longrightarrow}  V_{2} \longrightarrow 0
    \end{equation*}
    be an admissible exact sequence of Tate $R$-modules.
    We can assume that $V_{0} = F_{0} \oplus F_{1}^{*}$, where $F_{0}, F_{1}$ are free discrete $R$-modules (the argument is similar to the one used in Proposition \ref{split}). By Lemma \ref{surjection_on_duals}, the map $i^{*}\colon V_{1}^{*} \to V_{0}^{*}$ is a surjection. Denote by $p\colon V_{0} \to F_{1}^{*}$ the standard projection. Then the dual map is $p^{*}\colon F_{1} \to V_{0}^{*}.$ Since $F_{1}$ is a free $R$-module, $p^{*}$ can be lifted to a map $j\colon  F_{1} \to V_{1}^{*}.$ In other words, $i^{*} \circ j = p^{*}$. Thus $j^{*} \circ i = p$ after taking duals by Proposition \ref{PropEquivCat}. 

    Let $s\colon F_1^*\to V_0 = F_0\oplus F_1^*$ be a standard embedding. Since $s$ is a section of $p$, we see that $i\circ s$ is a section of $j^*$. Thus, by
\cite[Chapter III, \S6.2, Proposition 4]{Bo89}, 
    we obtain a splitting $V_1 = V\oplus F_1^*$, where $V = \ker j^*$ with the induced topology. Note that the image of $F_0\to V_1$ is contained in $V$. Thus we obtain an admissible exact sequence of Tate $R$-modules
    \begin{equation*}
0 \longrightarrow F_{0} \longrightarrow V \longrightarrow V_{2} \longrightarrow 0,
    \end{equation*}
    which splits by Corollary \ref{split2}. Thus the original exact sequence also splits.
\end{proof}

\begin{rem}\label{remTopCatExactEquiv}
    In fact, Theorem \ref{splitting_final} shows that the categorical approach of \cite[Remarks 5.31(1) and 6.10(2)]{BGW16} to Tate $R$-modules and the topological one coincide in the sense that they yield equivalent split exact categories.
\end{rem}

\subsection{Lattices in Tate $R$-modules}\label{sectLatticesTate}
Recall some notions on lattices in Tate $R$-modules.

\begin{df}[{cf. \citeleft\citen{Dr06}\citemid \S3.2.3\citepunct \citen{BBE02}\citemid \S2.11\citepunct \citen{BGW16}\citemid Definition 6.1\citeright}]
    Let $V$ be a Tate $R$-module.
    \begin{enumerate}[label = \arabic*)]
        \item  We call a closed submodule $W\subset V$ an {\it admissible subobject} if $W$ and $V/W$ are Tate $R$-modules.
        \vskip 0.03in
        
        \item We call an arbitrary submodule $B\subset V$ a {\it weak lattice} if it is open and for every open submodule $U\subset B$ the module $B/U$ is finitely generated.
        \vskip 0.03in

        \item We call an admissible subobject $B\subset V$ a {\it compact lattice} if $B^{*}$ and $V/B$ are discrete.        \vskip 0.03in

        \item We call an admissible subobject $L\subset V$ a {\it discrete lattice} if $L$ and $(V/L)^{*}$ are discrete.
    \end{enumerate}
\end{df}

\begin{example}\label{exDiscLatField}
If $R = \Bbbk$, then any discrete lattice $L\subset \Bbbk((t))$ is exactly a $\Bbbk$-vector subspace such that cohomology groups of the complex 
$$L\oplus \Bbbk[[t]]\longrightarrow \Bbbk((t))$$
are finite-dimensional (cf. Proposition \ref{PropPerfComplex}). A compact lattice $B\subset \Bbbk((t))$ is exactly a closed $\Bbbk$-vector subspace such that it is {\it commensurable} with $\Bbbk[[t]]$, i.e. the space $(B + \Bbbk[[t]])/B\cap \Bbbk[[t]]$ is finite-dimensional. 
\end{example}

\begin{rem}\label{RemBUB}
For a weak lattice $U$ in a standard Tate $R$-module $V$ there exist compact lattices $B = \prod_J R$ and $B' = \prod_{J'}R$ with $J\subset J'$ such that $B\subset U\subset B'$ and $J'-J$ is finite.
\end{rem}

\begin{rem}\label{RemarkDiscrCompProjective}
    By Lemma \ref{projective}, a discrete lattice $L\subset V$ is a projective $R$-module and $V/L\cong Q^*$ for some discrete projective $R$-module $Q$. Thus there is a splitting $L\oplus Q^*\cong V$ by Proposition \ref{split}. 
    Similarly, $V/B$ and $B^*$ are projective for a compact lattice $B\subset V$. Consequently, a Tate $R$-module $V$ has a discrete or compact lattice iff $V$ is elementary (cf. \citeleft\citen{Dr06}\citemid \S 3.2.3\citepunct \citen{BBE02}\citemid \S 2.13\citeright). 
\end{rem}

\begin{rem}
    Our terminology differs slightly from that of \cite{Dr06}. Namely, what we call a {\it compact lattice} is called a {\it coprojective lattice} in loc. cit. (see Lemma \ref{projective}). Analogously, what we call a {\it weak lattice} is called a {\it lattice} there.
\end{rem}

\begin{lemma}\label{StrOfDLattices}
	Let $L\subset R((t))$ be a discrete lattice. Denote by $L_{m} = L \cap t^{-m}R[[t]]$. Then there exists $m_{0}$ such that for any $m \geq m_{0}$ the inclusion $L_{m} \to t^{-m}R[[t]]$ induces an isomorphism
    \[
        L_m/L_{m-1} \overset{\sim}{\longrightarrow} t^{-m}R[[t]] / t^{-m + 1}R[[t]].
    \]
	Moreover, $L_{m}$ is a finitely generated projective $R$-module for $m \geq m_{0}$.
	\end{lemma}	
\begin{proof}
The assertion follows from Proposition \ref{split}, Remark \ref{RemBUB}, and Lemma \ref{LemmaPerfComplexes}.
\end{proof}

\begin{lemma}\label{SequenceOfProjectives}
\begin{enumerate}[label = \arabic*), leftmargin=*, itemindent=0pt]
    \item Let $\{P_i\}_{i\in\mathbb{N}}$ be an inverse system of finitely generated projective $R$-modules with surjective transition maps $P_{i+1} \twoheadrightarrow P_i$. Then the projective limit $\varprojlim P_i$ equipped with the inverse limit topology is a linearly compact Tate $R$-module.
    
    \item Let $\{P_{ij}\}_{i \le j}$ be a family of finitely generated projective $R$-modules indexed by pairs of integers with $i \le j$ such that $P_{ii} = \{0\}$. Assume that for all $i \le j \le k$ we have transition maps
    $P_{jk} \hookrightarrow P_{ik}$ and $P_{ik} \twoheadrightarrow P_{ij}$ such that the sequence
    $$ 0 \longrightarrow P_{jk} \longrightarrow P_{ik} \longrightarrow P_{ij} \longrightarrow 0$$
    is exact. Denote $V_i = \varprojlim_{j \ge i} P_{ij}$. Then the $R$-module
    $$V = \varinjlim_{i\leq 0} V_i$$
    equipped with the direct limit topology is an elementary Tate $R$-module, and $V_i$ is a compact lattice in $V$ for any $i\in \Z$.
\end{enumerate}
\end{lemma}
\begin{proof}
    For the first item, denote $Q_{i} = P_{i}^{*}.$ We obtain a direct system with $Q_{i} \hookrightarrow Q_{i+1}$ being a split monomorphism. Hence the module $Q = \varinjlim Q_{i}$ is projective. Now, one can directly check that $Q^{*}$ is naturally isomorphic to inverse limit of $P_{i}$.

    For the second item, note that for every $i \leq -1$ we have an exact sequence of linearly compact Tate $R$-modules
    $$0 \longrightarrow V_{0} \longrightarrow V_{i} \longrightarrow P_{i,0} \longrightarrow 0.$$
    Taking the direct limit over $i \leq -1$ we obtain an exact sequence
    $$0 \longrightarrow V_{0} \longrightarrow V \longrightarrow P \longrightarrow 0,$$
    where $P = \varinjlim P_{i,0}$ and the direct limit is taken over $i \leq -1$. By our assumptions, each map $P_{j, 0}\hookrightarrow P_{i, 0}$ is a split monomorphism for each pair of integers $i \leq j$, since the cokernel is projective and equals $P_{ij}$. Thus $P$ is projective. Note that the map $V_{0} \to V$ is a closed embedding. Hence this sequence topologically splits, and it follows that $V \cong V_{0} \oplus P$. Since $V_0$ is an inverse limit of projective modules with surjective transition maps. In particular, we obtain that $V_0$ is a compact lattice in $V$. Since the same argument can be applied for any $V_i$, the assertion follows.
\end{proof}

\begin{prop}
    Let $V$ be a Tate $R$-module. If $L$ (resp. $B$) in $V$ is a discrete lattice (resp. compact lattice), then $L_S$ (resp. $B_S$) is a discrete (resp. compact) lattice in $V_S$ for any $R$-algebra $S$.
\end{prop}
\begin{proof}
    If $L$ is a discrete lattice, then there exists a splitting $V = L\oplus B$ with $B$ being a compact lattice by Proposition \ref{split}. Hence $V_S = L_S\oplus B_S$. Since $L$ and $B^*$ are discrete projective $R$-modules, we obtain that $L_S = L\otimes_R S$, $(B^*)_S = B^*\otimes_R S$ are discrete projective $S$-modules. By Proposition \ref{PropDualBaseChange}, we have $(B^*)_S = (B_S)^*$, from what follows that $L_S$ is a discrete lattice in $V_S$. The case of a compact lattice $B$ is analogous.
\end{proof}

\begin{prop}\label{EmbeddingAfterBaseChange}
    Let $L$ be a discrete projective $R$-module and let $V$ be a Tate $R$-module. Let $i\colon L \to V$ be an $R$-linear map. Suppose that there exists a faithfully flat $R$-algebra $S$ such that $i_{S}\colon L_{S} \to V_{S}$ is an embedding of a discrete lattice. Then $i$ is an embedding of a discrete lattice.
\end{prop}
\begin{proof}
    Note that $L_S = L\otimes_R S$. Thus $i_S$ factors through $L\otimes_R S\to V\otimes_R S$. Since $i_S$ is injective and $S$ is faithfully flat over $R$, we see that $i\colon L\to V$ is also injective. The map $V\to V_S$ is continuous and its restriction to $L$ is injective with a closed image. Hence $i$ has a closed image. By \cite[Theorem 3.1]{AE24}, $V/L$ is complete.

    Now let us prove that $V_{S}/L_{S} \cong (V/L)_{S}.$ Note that by functoriality there is a map $V_{S} \to (V/L)_{S}$, and $L_{S} = L\otimes_R S$ lies in its kernel. Hence we obtain a continuous map $V_{S}/L_{S} \to (V/L)_{S}$. On the other hand, there exists natural map $V \to V_{S}/L_{S}$, and $L$ lies in its kernel. Hence we obtain a continuous map $V/L \to V_{S}/L_{S}$. Since $V_{S}/L_{S}$ is complete by \cite[Theorem 3.1]{AE24}, it extends to a map $(V/L)_{S} \to V_{S}/L_{S}$ (see item $3$ in Lemma \ref{LemmaBaseChange}). 
    By construction, these maps are inverse to each other.
    
    By Lemma \ref{CompactAfterBaseChange}, we obtain that $V/L$ is a linearly compact Tate $R$-module, from what the statement follows.
\end{proof}

\begin{prop}\label{PropPerfComplex}
Let $V$ be a Tate $R$-module. Let $L$ and $B$ be discrete and compact lattices in $V$ respectively. Then the complex $L\oplus B\longrightarrow V$ is perfect.
\end{prop}
\begin{proof}Note that $V$ is elementary by Remark \ref{RemarkDiscrCompProjective}.
First, assume $V$ is standard. By Proposition \ref{split}, there exists a decomposition $L\oplus B' = V$ with $B'$ being a compact lattice. Since $V$ is standard, there exists a compact lattice $B''$ containing $B$ and $B'$. By Lemma \ref{LemmaPerfComplexes},  complexes $L\oplus B''\rightarrow V$ and $L\oplus B\rightarrow V$ are perfect.

Now, assume $V$ is arbitrary elementary. Then there exists an elementary Tate $R$-module $V' = L'\oplus B'$, where $L'$ is a discrete lattice and $B'$ is a compact lattice, such that $V\oplus V'$ is standard. By the previous case, the complex
$$(L\oplus L')\oplus (B\oplus B')\longrightarrow V\oplus V'$$
is perfect. By \cite[Tag 066S]{Sta}, the complex $L\oplus B\rightarrow V$ is also perfect.
\end{proof}

\begin{rem}\label{remRelRkDet}
    It follows from Proposition \ref{PropPerfComplex} that a discrete lattice $L$ determines a dimension theory in the sense of \cite[\S3.5.2]{Dr06} by the rule $B \mapsto \chi(L_S\oplus B\to V_S)$, where $S$ is an $R$-algebra and $B$ is a compact lattice in $V_S$. In particular, 
    \[
        \mathrm{rk}(B\mid B') = \chi(L\oplus B\to V) - \chi(L\oplus B'\to V)
    \]
    is the {\it relative rank} of compact lattices $B, B'\subset V$. Considering determinants of  perfect complexes, we similarly obtain the notion of a {\it relative determinant} of a pair of compact lattices, see \citeleft\citen{Dr06}\citepunct \citen{OZ16}\citepunct \citen{Zhu17}\citeright\ for  details.
\end{rem}

\begin{cor}
    Let $V$ be a Tate $R$-module. Let $L\subset L'$ be discrete lattices in $V$. Then $L'/L$ is a finitely generated projective $R$-module.
\end{cor}
\begin{proof}
    By Proposition \ref{split}, there exists a decomposition $L\oplus B = V$ with $B$ being a compact lattice. By Proposition \ref{PropPerfComplex}, the the complex
    \[
        L'\longrightarrow V/B
    \]
    is perfect. This is a surjective map of projective $R$-modules, hence $L'\cap B$ is a projective $R$-module. Besides, by \cite[Tag 064S]{Sta}, it is finitely generated. One can also easily see from the snake lemma that $L'/L\cong L'\cap B$.
\end{proof}

\begin{prop}
    Let $V = \bigoplus_I R \oplus \prod_J R$ be a standard Tate $R$-module, where $I$ is infinite. Then any discrete lattice $L\subset V$ is a free $R$-module of rank $|I|$.
\end{prop}
\begin{proof}
    By Proposition \ref{split}, there is a splitting $V = L\oplus B$, where $B$ is a compact lattice in $V$.
    By Remark \ref{RemBUB}, there exists a compact lattice $B'$ such that $B\subset B'$ and $V/B'$ is a free $R$-module of rank $|I|$. 
    Since $L\oplus B = V \cong V/B'\oplus B'$, then after factorization of both sides by $B$, we obtain that 
    $$L\cong V/B'\oplus B'/B\cong \bigoplus_I R\oplus B'/B.$$
    Note that $B'/B$ is a finitely generated projective $R$-module, hence, by the Eilenberg swindle \cite[Tag 0GVF]{Sta}, we obtain that $L\cong \bigoplus_I R$, since $I$ is infinite.
\end{proof}

\begin{thm}\label{ThmDiscrLatEquivDef}
Let $V$ be a Tate $R$-module. Let $L\subset V$ be a submodule. Then $L$ is a discrete lattice if and only if
\begin{enumerate}[label = \arabic*)]
\item for any $R$-algebra $S$ the natural map $L\otimes_R S\rightarrow V_S$ is injective,
\vskip 0.02in

\item there exists a compact lattice $B\subset V$ such that $L + B = V$ and $L \cap B$ is a finitely generated projective $R$-module.
\end{enumerate}
\end{thm}
\begin{proof}
If $L$ is a discrete lattice, then, by Proposition \ref{split}, there exists a decomposition $L\oplus B = V$. Thus items $1$ and $2$ are satisfied.
	
	Now, assume $L$ satisfies items $1$ and $2$. In particular, $V$ is elementary by Remark \ref{RemarkDiscrCompProjective}. Let $V' = L'\oplus B'$ be an elementary Tate $R$-module, where $L'$ is a discrete lattice and $B'$ is a compact lattice, such that $V\oplus V'$ is standard. Since $L\oplus L'$ also satisfies conditions of the theorem, it suffices to prove that $L\oplus L'$ is a discrete lattice. Therefore we can assume that $V$ is standard. By Lemma \ref{LemmaPerfComplexes}, we can take any compact lattice $B'\supset B$ instead of $B$. Since $V$ is standard, we can take $B = \prod_J R$ by Remark \ref{RemBUB}.
	
	There is a short exact sequence
	$$0\longrightarrow L\cap B\longrightarrow L\longrightarrow V/B\longrightarrow 0.$$
	Since $V/B$ and $L\cap B$ are projective, we obtain that $L\cong V/B\oplus L\cap B$ is also projective and $(L\cap B)\otimes_R S \hookrightarrow L\otimes_R S\hookrightarrow V_S$ for any $R$-algebra $S$. Since the composition factors through $B_S$, we obtain that $(L\cap B)\otimes_R S\hookrightarrow B_S = \prod_J S$. 
    
    Note that there is also a splitting $V\cong V/B\oplus B$, so to prove that $L\cong V/B\oplus L\cap B$ is a discrete lattice in $V$, it suffices to prove that $L\cap B$ is a direct summand of $B$. 
	
	Let $\mathfrak{p}\in \Spec R$. Denote $P = L\cap B$. Since $P$ is finitely generated projective, there is an open neighborhood $\Spec R'$ of $\mathfrak{p}$ such that $P\otimes_R R'$ is free.
	In particular, its localization $P_\mathfrak{p}$ is a finitely generated free $R_\mathfrak{p}$-module. Let $\kappa(\mathfrak{p}) = R_\mathfrak{p}/\mathfrak{p}R_\mathfrak{p}$. Since $P_{\kappa(\mathfrak{p})}$ is a finite-dimensional vector space, there is a finite $J_0\subset J$ such that the projection $P_{\kappa(\mathfrak{p})}\rightarrow \prod_{J_0}\kappa(\mathfrak{p})$ is an isomorphism. Since $P_\mathfrak{p}$ and $\prod_{J_0}R_\mathfrak{p}$ are free, then, by the Nakayama lemma, we obtain that the natural projection $P_\mathfrak{p}\rightarrow \prod_{J_0}R_\mathfrak{p}$ is also an isomorphism. Hence there is a open set $\Spec R''\subset \Spec R'$ such that $P\otimes_R R'' \rightarrow \prod_{J_0}R''$ is an isomorphism. In particular, $P\otimes_R R''/\mathfrak{a} \xrightarrow {\sim}\prod_{J_0}R''/\mathfrak{a}$ for any ideal $\mathfrak{a}\subset R''$. Denote $R(\mathfrak{p}) = R''$, $J(\mathfrak{p}) = J_0$.
	
	From the quasi-compactness of $\Spec R$, we obtain that there exists a finite number of $\mathfrak{p}_i$ such that $\Spec R = \bigcup_{\mathfrak{p}_i}\Spec R(\mathfrak{p}_i)$. Let $I = \bigcup_{\mathfrak{p}_i}J(\mathfrak{p}_i)$. By construction, $I$ is a finite set and for any $\mathfrak{p}\in \Spec R$ and for any ideal $\mathfrak{a}\subset R$ the projections $P_\mathfrak{p}\rightarrow \prod_I R_\mathfrak{p}$ and $P\otimes_R R/\mathfrak{a}\rightarrow \prod_I R/\mathfrak{a}$ are injective. Thus the projection $P\rightarrow \prod_I R$ is also injective. Let $N$ be the cokernel of this embedding. 
	
	Let $\mathfrak{a}\subset R$ be an ideal. Since $P\otimes_R R/\mathfrak{a}\hookrightarrow \prod_I R/\mathfrak{a}$, we obtain from the long Tor-exact sequence that $\mathrm{Tor}_1^R(N, R/\mathfrak{a}) = 0$. Thus $N$ is a flat $R$-module \cite[Tag 00M5]{Sta}. 
    Note also that $N$ is finitely presented as a cokernel of a map of finitely generated projective modules. Hence $N$ is a projective $R$-module \cite[Tag 058R]{Sta}.
    Thus there is a splitting $\prod_I R \cong P\oplus N$, from what follows the splitting $B \cong (L\cap B)\oplus N\oplus \prod_{J - I}R$. Hence there is a (non-canonical) topological isomorphism $V \cong L\oplus (N\oplus \prod_{J - I}R)$, where $L$ has induced topology, and the second summand  is a compact lattice. Therefore $L$ is a discrete lattice.
\end{proof}

\begin{lemma}\label{lemmaR[x-1]}
    Let $L$ be a discrete lattice in $R((t))^{\oplus r}$. Then there exists $k_0 > 0$ such that for any $x = t^{-k} + \ldots\in t^{-k}R[[t]]$ with $k\geq k_0$ and $xL\subset L$ we have that $L$ is a finitely generated free $R[x]$-module of rank $kr$. 
\end{lemma}
\begin{proof}
    Denote $L_m = L\cap (t^{-m}R[[t]])^{\oplus r}$. By Theorem \ref{ThmDiscrLatEquivDef}, there exists a compact lattice $B$ such that $L\oplus B = R((t))^{\oplus r}$. By Remark \ref{RemBUB}, there exist integers $k_0 > 0$ and $m > 0$ such that $(t^{k - m}R[[t]])^{\oplus r}\subset B\subset (t^{-m}R[[t]])^{\oplus r}$ for any $k\geq k_0$. Then there is a commutative diagram
    \begin{center}
        \begin{tikzcd}
            L\oplus B/(t^{k - m}R[[t]])^{\oplus r} \arrow{r}{\resizebox{0.4cm}{0.1cm}{$\sim$}} & R((t))^{\oplus r}/(t^{k - m}R[[t]])^{\oplus r} \\
            L_m\oplus B/(t^{k - m}R[[t]])^{\oplus r}\arrow[hook]{u}\arrow{r}{\resizebox{0.4cm}{0.1cm}{$\sim$}} & (t^{-m}R[[t]])^{\oplus r}/(t^{k - m}R[[t]])^{\oplus r}\arrow[hook]{u}.
        \end{tikzcd}
    \end{center}
    Hence 
    $$L_m\longhookrightarrow (t^{-m}R[[t]])^{\oplus r}/(t^{k - m}R[[t]])^{\oplus r}$$
    is a split monomorphism of finitely generated projective $R$-modules. 

    Let $x= t^{-k} + \ldots\in t^{-k}R[[t]]$ with $xL\subset L$. Then there is a commutative diagram
    \begin{equation}\label{eqAx-1}
        \begin{tikzcd}
            L_m\arrow[hook]{r}\arrow{d}{\cdot x}[swap, rotate = -90, xshift = 1.6ex, yshift = -1.2ex]{\resizebox{0.4cm}{0.1cm}{$\sim$}} & (t^{-m}R[[t]])^{\oplus r}/(t^{k - m}R[[t]])^{\oplus r}\arrow{d}{\cdot x}[swap, rotate = -90, xshift = 1.6ex, yshift = -1.2ex]{\resizebox{0.4cm}{0.1cm}{$\sim$}}\\
            xL_m \arrow[hook]{r} & (t^{- m - k}R[[t]])^{\oplus r}/(t^{-m}R[[t]])^{\oplus r}.
        \end{tikzcd}
    \end{equation}
    Therefore $xL_m \hookrightarrow (t^{- m -k}R[[t]])^{\oplus r}/(t^{-m}R[[t]])^{\oplus r}$ is a split monomorphism of finitely generated projective $R$-modules. On the other hand, inclusions $xL_m\hookrightarrow L_{m + k}\hookrightarrow (t^{ - m - k}R[[t]])^{\oplus r}$ induce the following diagram
    \begin{equation}\label{eqAsAk}
        \begin{tikzcd}
            xL_m \arrow[hook]{r}\arrow{d} & (t^{ - m - k}R[[t]])^{\oplus r}/(t^{-m}R[[t]])^{\oplus r}\\
            L_{m + k}/L_m \arrow{ru}[rotate = 20, xshift = 1ex, yshift = 0ex]{\resizebox{0.4cm}{0.1cm}{$\sim$}}, &
        \end{tikzcd}
    \end{equation}
    where the diagonal isomorphism follows from the snake lemma applied to a commutative diagram 
    \begin{center}
        \begin{tikzcd}
            0 \arrow{r} & L_m\arrow{r}\arrow[hook]{d} & L \arrow{r} \arrow[equal]{d}& R((t))^{\oplus r}/(t^{-m}R[[t]])^{\oplus r}\arrow{r}\arrow[two heads]{d} & 0\\
            0 \arrow{r} & L_{m + k}\arrow{r} & L \arrow{r} & R((t))^{\oplus r}/(t^{ - m - k}R[[t]])^{\oplus r}\arrow{r} & 0.
        \end{tikzcd}
    \end{center}
    Thus $xL_m\hookrightarrow L_{m + k}/L_m$ is a split monomorphism of finitely generated projective $R$-modules. In other words, $xL_m\oplus L_m\hookrightarrow L_{m + k}$ is a split monomorphism of finitely generated projective $R$-modules, i.e. $L_{m + k} = xL_m\oplus L_m \oplus L'$. Denote $M = L_m\oplus L'$.
    Consider morphism $R[x]\otimes_R M\to L$, $f\otimes m\mapsto fm$. Note that 
    $$R[x]\otimes_R M = (L_m\oplus L')\oplus(xL_m\oplus xL')\oplus\ldots$$
    and 
    $$L\cong L_m\oplus L_{m + k}/L_m\oplus L_{m + 2k}/L_{m + k}\oplus\ldots,$$
    and the above morphism induces isomorphisms of $R$-modules
    \begin{align*}
        L_m&\xrightarrow{\sim} L_m,\\
        L'\oplus xL_m &\xrightarrow{\sim} L_{m + k}/L_m,\\
        xL'\oplus x^2L_m&\xrightarrow{\sim} L_{m + 2k}/L_{m + k},\\
        &\quad\vdots
    \end{align*}
    where the third and the next maps are isomorphisms, since they are $x$-multiple of the previous isomorphisms (see diagrams \eqref{eqAx-1} and \eqref{eqAsAk}). Thus $L\cong R[x]\otimes_R M$. From this and from the fact that $M = L_m\oplus L'\cong xL_m\oplus L'\cong L_{m + k}/L_m\cong (t^{-m-k}R[[t]])^{\oplus r}/(t^{-m}R[[t]])^{\oplus r}$, we obtain the assertion.
\end{proof}

\begin{prop}\label{propMonProjT}
    Let $L$ be a discrete lattice in $R((t))^{\oplus r}$. Let $k_0$ be as in Lemma \ref{lemmaR[x-1]}.
    Let $x = t^{-k} + \ldots \in t^{-k}R[[t]]$ with $k \geq k_0$ be such that $xL\subset L$. Let 
    \[
        T_* = \bigoplus_{n\geq 0} R[x]\cap t^{-n}R[[t]], \quad L_* = \bigoplus_{n\in \Z} L\cap (t^{-n}R[[t]])^{\oplus r}.
    \]
    Then $\widetilde{L_*}$ is a finite locally free sheaf on $\operatorname{Proj} T_* \cong \mathbb{P}^{1}_{R}$.
\end{prop}
\begin{proof}
    Denote 
    \[
        T_n = R[x]\cap t^{-n}R[[t]], \quad L_n = L\cap (t^{-n}R[[t]])^{\oplus r}.
    \]
    Then $L = \bigcup_{n\in\Z}L_n$.
    
    Let us denote $1\in T_1$ by $X$ and $x\in T_k$ by $Y$.
    Then the natural map $R[X, Y]\to T_*$ defines an isomorphism of graded rings. Here, $\deg X = 1$, $\deg Y = k$. Thus $\operatorname{Proj} T_*\cong \mathbb{P}^1_R$. Note that $(T_*)_{(X)}\cong R[Y/X^k] = R[x]$ and $(T_*)_{(Y)} \cong R[X^k/Y] = R[x^{-1}]$, so $\operatorname{Proj} T_*$ is a glueing of $R[x]$ and $R[x^{-1}]$ along $R[x, x^{-1}]$.
    
    Define 
    \begin{equation}\label{eqLXL}
        (L_*)_{(X)}\longrightarrow L, \quad m/X^n \longmapsto m,
    \end{equation}
    where $m\in L_n$.
    Since $Xm = 1\cdot m = m\in L_{n + 1}$, the above map is well-defined. It is clearly an isomorphism. Hence $(L_*)_{(X)}$ is a finitely generated projective $(T_*)_{(X)}$-module by Lemma \ref{lemmaR[x-1]}. 

    Define 
    \begin{equation}\label{eqLYN}
        (L_*)_{(Y)}\longrightarrow R[[t]]^{\oplus r}, \quad m/Y^n \longmapsto x^{-n}m,
    \end{equation}
    where $m\in L_{nk}$. Observe that $xL_{nk}\subset L_{(n + 1)k}$, so $x^{-n}L_{nk}\subset x^{- n - 1}L_{(n + 1)k}$. Thus the image of the above map is equal to $N = \bigcup_{n\geq 0}x^{-n}L_{nk}$.
    By Lemma \ref{StrOfDLattices}, $L_{nk}$ is a flat $R$-module for $n\gg 0$, so $N$ is a flat $R$-module as a filtered colimit of $x^{-n}L_{nk}$. 
    Note that $N$ is an $R[x^{-1}]$-module. By definition, $N\subset L_x$ as $R[x^{-1}]$-modules, so $N_{x^{-1}}\subset L_x$ as $R[x, x^{-1}]$-modules. Observe also, that if $m\in L_n$, then $x^{-n}m\in N$, so $m\in N_{x^{-1}}$, and thus the opposite inclusion $N_{x^{-1}}\supset L_x$ holds. Therefore, there is an equality of $R[x, x^{-1}]$-modules
    \begin{equation}\label{eqNxLx1}
       N_{x^{-1}} = L_x
    \end{equation}
    in $R((t))^{\oplus r}$.
    Moreover,  
    \begin{equation}\label{eqEQEQ}
        N = N_{x^{-1}}\cap R[[t]]^{\oplus r} = L_x\cap R[[t]]^{\oplus r}.
    \end{equation}
    Indeed,  
    if $x^{-n}l\in R[[t]]^{\oplus r}$ for some $l\in L$, $n\geq 0$, then $l\in (t^{-nk}R[[t]])^{\oplus r}$, i.e. $l\in L_{nk}$. Hence $x^{-n}l\in x^{-n}L_{nk}\subset N$. This proves \eqref{eqEQEQ}.

    Denote $K_n = L_{nk}$. Note that $K_n = L\cap x^nR[[t]]^{\oplus r}$. By Lemma \ref{StrOfDLattices}, there is $n_0 > 0$ such that for any $n\geq n_0$ we have
    \[
        K_n/K_{n - 1}\xrightarrow{\sim} x^nR[[t]]^{\oplus r}/x^{n - 1}R[[t]]^{\oplus r}.
    \]
    Multiplying this isomorphism by $x$, we obtain that $K_{n + 1} = K_n + xK_n.$ Hence,
    \[
        x^{-n - 1}K_{n + 1} = x^{-1}\cdot x^{-n}K_n + x^{-n}K_n.
    \]
    Iterating this equality, we obtain that 
    \begin{equation}\label{eqNR[x]}
        N = R[x^{-1}]\cdot x^{-n}K_n.
    \end{equation}

    Consider a complex 
    \begin{equation}\label{eqKnNExactSeq}
        0\longrightarrow R[x^{-1}]\otimes_R K_{n - 1}\overset{\alpha}{\longrightarrow} R[x^{-1}]\otimes_R K_n\overset{\beta}{\longrightarrow} N \longrightarrow 0
    \end{equation}
    of $R[x^{-1}]$-modules, where
    \[
        \alpha(f\otimes m) = f\otimes m - x^{-1}f\otimes xm,\quad \beta(g\otimes l) = g\cdot x^{-n}l.
    \]
    Note that $\beta$ is surjective by \eqref{eqNR[x]}. Considering the degrees of polynomials in $R[x^{-1}]$, one can see that $\alpha$ is injective. One can also show by an induction argument that \eqref{eqKnNExactSeq} is exact in the middle term. In other words, it is an exact sequence of $R[x^{-1}]$-modules. By Lemma \ref{StrOfDLattices}, we obtain that $N$ is a finitely presented $R[x^{-1}]$-module.  

    By Lemma \ref{StrOfDLattices}, $L + x^nR[[t]]^{\oplus r} = R((t))^{\oplus r}$ for $n\gg 0$. Tensoring the exact sequence
\[
    0\longrightarrow K_n\longrightarrow L \longrightarrow R((t))^{\oplus r}/x^nR[[t]]^{\oplus r}\longrightarrow 0
\]
 by an $R$-algebra $S$, we obtain that $(K_n)\otimes_R S = L_S\cap x^nS[[t]]^{\oplus r}$. Hence 
 \[
    N_S = \bigcup_{n\gg 0} x^{-n}(K_n)_S \subset S((t))^{\oplus r}.
 \]
 In particular, $N_{\kappa(\mathfrak{p})}$ has no $\kappa(\mathfrak{p})[x^{-1}]$-torsion for any prime ideal $\mathfrak{p}\subset R$. Since $\kappa(\mathfrak{p})[x^{-1}]$ is a Dedekind domain, this means that $N_{\kappa(\mathfrak{p})}$ is a flat $\kappa(\mathfrak{p})[x^{-1}]$-module. From this and since $N$ is flat over $R$ and finitely presented over $R[x^{-1}]$, we obtain that $N$ is a finitely generated projective $R[x^{-1}]$-module by \cite[Th\'eor\`eme 11.3.10]{EGAIV3}.

    Since $\widetilde{L_*}$ is a glueing of finite locally free sheaves associated with $(L_*)_{(X)} = L$ and $(L_*)_{(Y)} = N$, we obtain the assertion.
\end{proof}

\subsection{Hom-functor between Tate $R$-modules}\label{Ind-schemeStructure}
Let $V_{1}, V_{2}$ be Tate $R$-modules. 

\begin{lemma}\label{reprHom}
 Let $P_{1}, P_{2}$ be discrete projective $R$-modules. Then $\Hom(P_{1}, P_{2}^{*})$ is representable by an affine $R$-scheme.
\end{lemma}
\begin{proof}
    If $P_{1}$ and $P_{2}$ are free, the statement is clear, since any morphism from a discrete $R$-module is continuous and $\mathrm{Hom}(-, -)$ commutes with products in the right argument and transforms direct sums to products in the left argument. For the general case, choose free $R$-modules $F_{1}$ and $F_{2}$ and idempotents $p_{i}:F_{i} \to F_{i}$ such that $\im p_{i} \cong P_{i}$. Denote the induced maps $p_i\colon\Hom(F_{1}, F_{2}^{*})\to \Hom(F_{1}, F_{2}^{*})$, $i = 1, 2$, by the same letters.
    Then there is a natural bijection
    $$\Hom(P_{1}, P_{2}^{*})(S) \cong \left\{\varphi \in \Hom(F_{1}, F_{2}^{*})(S)\;\middle|\; p_{2}\varphi p_{1} = \varphi \right\}.$$
    The right-hand side defines a closed subscheme of $\Hom(F_{1}, F_{2}^{*})$. More concretely, there is a cartesian square
    \begin{center}
        \begin{tikzcd}
            \Hom(P_{1}, P_{2}^{*}) \arrow{r}\arrow{d} & \Hom(F_{1}, F_{2}^{*}) \arrow{d}{\varphi - p_2\varphi p_1}\\
            \{0\}\arrow{r} & \Hom(F_{1}, F_{2}^{*}),
        \end{tikzcd}
    \end{center}
    and the bottom arrow is clearly representable by a closed embedding.
    This completes the proof.
\end{proof}

Now, suppose that $F_{1}, F_{2}$ are free modules over $R$. Let $\{e_{i}\}_{i\in I}$ be a basis of the module $F_{1}$ and let $\{f_{j}\}_{j\in J}$ be a basis of the module $F_{2}$, i.e. $F_{1} = \bigoplus_{i\in I} R e_{i}, F_{2} = \bigoplus_{j\in J} R f_{j}$. Suppose that we are given a collection $K = (K_{i})_{i\in I}$ of finite subsets of $J$.

Define subfunctor $X_{K}$ of the functor $\Hom(F_{1}, F_{2})$ by the formula

$$X_{K}(S) = \left \{ \varphi\colon (F_{1})_{S} \to (F_{2})_{S} \;\middle|\; \forall i\in I\colon \varphi(e_{i}) = \sum_{j\in K_{i}}a_{ij} f_{j} \right\}.$$
It is easy to see that $X_K$ is an affine scheme.

For two such collections $K = (K_i)_{i\in I},\: T = (T_i)_{i\in I}$ we say that $K \leq T$ if $K_i \subset T_i$ for every $i\in I.$ Now, if $K \leq T$ there is a natural closed embedding $X_K \hookrightarrow X_T$ of $R$-schemes. Moreover,
$$ \Hom(F_{1}, F_{2}) = \varinjlim_{K} X_{K}$$
as functors. Thus we obtain that $\Hom(F_{1}, F_{2})$ is an ind-scheme over $R$.

\begin{prop}\label{propHomTateIndScheme}
    For any Tate $R$-modules $V_{1}, V_{2}$ the functor $\Hom(V_{1}, V_{2})$ is representable by an ind-scheme over $R$. In particular, $\Hom(V_{1}, V_{2})$ is an fpqc sheaf.
\end{prop}
\begin{proof}
    First, assume that $V_{1}, V_{2}$ are standard. Then $V_{1} = L_{1} \oplus (F_{1})^{*}$ and $V_{2} = L_{2} \oplus (F_{2})^{*}$ for some free $R$-modules $L_{1}, L_{2}, F_{1}, F_{2}$. Suppose that $F_{1} = \bigoplus_{i\in I} R e_{i}.$ Observe that
    $$\Hom(F_{1}^{*}, L_{2}) = \varinjlim_{J \subset I} \Hom\big((\bigoplus_{i\in J} R e_{i})^{*}, L_{2}\big),$$
    where the limit is taken over all finite subsets $J\subset I$. Note that each functor under the direct limit is an $\ind$-scheme by the observations before the proposition. Thus $\Hom(F_{1}^{*}, L_{2})$ is also an ind-scheme over $R$.
    By Proposition \ref{PropEquivCat}, $\Hom(F_{1}^{*}, F_{2}^{*}) = \Hom(F_{2}, F_{1})$, and by the observations before the proposition, it is an ind-scheme over $R$. By Lemma \ref{reprHom}, $\Hom(L_1, F_{2}^{*})$ is an affine $R$-scheme. Hence $\Hom(V_1, V_2)$ is also an ind-scheme over $R$.

    Now, let $V_1, V_2$ be arbitrary Tate $R$-modules. By Remark \ref{RemarkSummandStandardTate}, there are standard Tate $R$-modules $V'_1, V_2'$ such that $V_1, V_2$ are direct summands in them. In other words, there exist continuous idempotents $p_i\colon V_i'\to V_i'$ such that $\im p_i = V_i$. One can see that 
    $$\Hom(V_{1}, V_{2})(S) \cong \left\{\varphi \in \Hom(V_{1}', V_2')(S)\;\middle|\; p_{2}\varphi p_{1} = \varphi \right\}.$$
    As in the proof of Lemma \ref{reprHom}, we obtain that $\Hom(V_{1}, V_{2})\subset \Hom(V_{1}', V_{2}')$ is representable by a closed embedding, where the latter is an ind-scheme, hence $\Hom(V_{1}, V_{2})$ is an ind-scheme over $R$.

    The second part of the assertion follows from the fact that filtered colimits commute with finite limits.
\end{proof}

\section{Sato Grassmannian}\label{sectSatoGrass}
The next definition is a variation of the co-Sato Grassmannian \cite[\S 3.7]{Dr06} applied to discrete lattices.

\begingroup
\renewcommand{\theeq}{\thesection.\arabic{eq}}
\renewcommand{\theequation}{\thesection.\arabic{equation}}

\begin{df}
    Let $V$ be a Tate $R$-module. Define the {\it Sato Grassmannian functor}
    $$\GrV:\RAlg\longrightarrow \mathrm{Set}$$
    which sends an $R$-algebra $S$ to the set of all discrete lattices of $V_{S}.$
\end{df}
By Example \ref{exDiscLatField}, the $\Bbbk$-points $\Gr_{\Bbbk((t))}(\Bbbk)$ coincide with previous definitions of $\Bbbk$-points of the Sato Grassmannian \citeleft\citen{SS83}\citepunct\citen{BS88}\citepunct\citen{Mu90}\citepunct \citen{Os03}\citeright.

The next proposition establishes flat descent for $\GrV$. Recall that the analogous result  also holds for the co-Sato Grassmannian \cite[Proposition 3.8]{Dr06}. In fact, the proposition below can also be deduced from the general flat descent for Tate $R$-modules \cite[Theorem 3.3]{Dr06}.

\begin{prop}
       The functor $\GrV$ satisfies a faithfully flat descent, i.e. for every faithfully flat map of $R$-algebras $S \to S'$ we have 
    $$\GrV(S) \longrightarrow \mathrm{Eq}\big(\GrV(S') \rightrightarrows \GrV(S'\otimes_S S')\big)$$
    is an isomorphism. Consequently, $\Gr_V$ is a sheaf in fpqc topology. 
\end{prop}
\begin{proof}
    By assumptions, $\Spec S' \to \Spec S$ is a faithfully flat map of affine schemes over $R$, and let $L'\in \GrV(S')$ be such that $L'$ maps to the same element under the maps $$\GrV(S') \rightrightarrows \GrV(S'\otimes_S S')$$
    induced by two natural maps $S'\to S'\otimes_SS'$. It defines a descent datum on $L'$ relative to $\Spec S' \to \Spec S.$ By \citeleft\citen{RG71}\citemid Th\'eor\`eme 3.1.3\citepunct \citen{Pe10}\citemid Theorem 9.6\citeright, it is effective and defines a projective module $L$ over $S$ together with an isomorphism $L_{S'} \cong L'$. Moreover, recall that $V_{S'} \cong \varprojlim V/U \otimes_R S'$, where the limit is taken over all open $R$-submodules of $V$. Using this, we obtain a collection of maps $L' \to V/U \otimes_{R} S'$. For a fixed open submodule $U \subset V$, it defines a morphism of descent datum for $L'$ and $V/U \otimes_{R} S'$. Hence we have a map $L \to V/U\otimes_R S$ of $R$-modules, which gives a map $L \to V_S$ such that $L' \cong L_{S'} \to V_{S'}$ is the given inclusion. By Proposition \ref{EmbeddingAfterBaseChange}, it follows that $L \to V_S$ is an inclusion of a discrete lattice. This proves the first part of the assertion.

    The second part of the assertion follows from the first one and from the fact that $\Gr_V$ commutes with finite products.
\end{proof}

Next, we investigate the representability of the Sato Grassmannian functor. We begin with some statements which apply to a general $V$.

\begin{df}
    Suppose that $B\subset V$ is a compact lattice. Define a subfunctor $\UB$ of the functor $\GrV$ as follows
    $$\UB(S) = \left\{ L\in \GrV(S) \;\middle|\; L\oplus B_{S} = V_{S}\right\}.$$
\end{df}

\begin{prop}\label{represented}
    Let $B$ be a compact lattice in $V$ and let $L$ be a complement to $B$, i.e. $L\oplus B = V$. Then there is a canonical isomorphism of functors $\UB \cong \Hom(L, B)$. In particular, $\UB$ is representable by an affine $R$-scheme.
\end{prop}
\begin{proof}
    Observe that elements of $\UB(S)$ are in bijection with sections of the standard open projection $\pi_{S}:V_{S} = L_S\oplus B_S \to L_S$ for an $R$-algebra $S$. The latter, in turn, is in bijection with $\Hom(L, B)(S)$. From this, the statement follows.
    \end{proof}
    
\begin{prop}\label{open}
    The inclusion $\UB\subset \GrV$ is representable by an open embedding.
\end{prop}
\begin{proof}
    Let $\Spec S \to \GrV$ be a map corresponding to a discrete lattice $L\subset V_{S}.$ Put $F = \UB \times_{\GrV} \Spec  S.$ Unwinding the definitions, one can immediately see that
    $$F(R') = \left\{ \varphi\colon S \to R' \;\middle|\; \  L_{R'} \in \UB(R')     \right\}.$$
    
    We have to prove that the natural map $F\to \Spec S$ is an open embedding of $R$-schemes. By construction, it is inclusion of functors. Define
    $$ U = \left\{x\in \Spec S \;\middle|\; L_{\kappa(x)} \in \UB(\kappa(x))\right\}\subset \Spec  S.$$

     Let us show that $U$ is open. Suppose that $x \in U$. By definition, it means that the map $L \to V_{S}/B_{S}$ becomes an isomorphism after tensoring with $\kappa(x)$, since both $S$-modules are discrete. Note that $L\to V_S/B_S$ is a perfect complex of projective $S$-modules by Proposition \ref{PropPerfComplex}.
     Thus, by Lemma \ref{locallyzero}, some neighborhood of $x$ lies in $U$. Hence $U$ is open. 

     By definition, $U$ represents the functor
     $$R' \mapsto \left\{f\colon \Spec R'\to \Spec S \;\middle|\; \forall x\in \Spec R' : L_{\kappa(f(x))} \in \UB\big(\kappa(f(x))\big)\right\}.$$
     Suppose that morphism of $R$-schemes $\Spec R'\to \Spec S$ factors through $U$, i.e. for any $x\in \Spec R'$ we have $L_{\kappa(f(x))} \in \UB(\kappa(f(x)))$. Since the field extension $\kappa(f(x)) \hookrightarrow \kappa(x)$ is a faithfully flat ring map, we obtain that $L_{\kappa(x)}\in \UB(\kappa(x))$ for any $x\in \Spec R'$.
     Since the complex $L_{R'}\to V_{R'}/B_{R'}$ is a perfect complex of projective $R'$-modules by Proposition \ref{PropPerfComplex}, we conclude by Lemma \ref{locality} that the last condition is equivalent to $L_{R'} \in \UB(R')$. Thus $F$ is represented by $U$, from what the statement follows.
\end{proof}

\begin{prop}\label{diagclosed}
    The diagonal morphism $\Delta\colon \GrV \to \GrV \times \GrV$ is representable by a closed embedding.
\end{prop}
\begin{proof}
    Let  $(L_1, L_2)$ be a pair of lattices given by $z\colon\Spec S \to \Gr_V\times \Gr_V$. Note that we can consider it as an $S$-point of a functor $\Gr_{V_S}\times \Gr_{V_S}$. Then denote by $F\colon \SAlg \to \mathrm{Set}$ the pullback of $\Delta\colon \Gr_{V_S} \to \Gr_{V_S} \times \Gr_{V_S}$ along $z\colon\Spec S \to \Gr_{V_S} \times \Gr_{V_S}$. Pick a pair of compact lattices $B_{1}, B_{2} \subset V_{S}$ such that
    $$L_{1} \oplus B_{1} = L_{2} \oplus B_{2} = V_{S}.$$

    Put $G = \Hom(L_{1}, B_{2}) \times \Hom(L_{2}, B_{1})$ and $x = (0, 0) \in G(S).$ Construct a pair of compositions
    \begin{align*}
      y_{1}\colon L_{1} \longrightarrow V_{S} = L_{2} \oplus B_{2} \longrightarrow B_{2},\\
      y_{2}\colon L_{2} \longrightarrow V_{S} = L_{1} \oplus B_{1} \longrightarrow B_{1},
    \end{align*}
     where the first maps are standard inclusions and the second maps are standard projections. Put $y = (y_{1}, y_{2})\in G(S).$ It is easy to see that $\mathrm{Eq}(x,y) \cong F.$ Hence we deduce the statement by Proposition \ref{reprClosedEmb} and Lemma \ref{reprHom}.
\end{proof}

Let $V_1, V_2$ be arbitrary Tate $R$-modules and put $V = V_1\oplus V_2$. Denote $p_{1}, p_{2}\colon V \to V$ the corresponding idempotents, i.e. $p_{1}(v_{1} +v_{2}) = v_{1}, \ p_{2}(v_{1} + v_{2}) = v_{2}$ for $v_{1} \in V_{1}, v_{2} \in V_{2}$.

Consider a morphism of functors
\begin{equation}\label{SumOfLat}
\Gr_{V_1} \times \Gr_{V_2} \longrightarrow \GrV,  
\end{equation}
which for an $R$-algebra $S$ sends a pair of discrete lattices $(L_{1}, L_{2}) \in \Gr_{V_1}(S) \times \Gr_{V_2}(S)$ to the discrete lattice $L_{1}\oplus L_{2} \in \GrV(S).$

\begin{thm}\label{thmProdClosedEmbed}
    The map \eqref{SumOfLat} is representable by a closed embedding.
\end{thm}
\begin{proof}
     Let $z\colon \Spec S \to \Gr_{V_{S}}$ be an $S$-point given by a lattice $L \subset V_{S}.$ Denote $F\colon \SAlg \to \mathrm{Set}$ the pullback of \eqref{SumOfLat} along the map $z$.  Pick a compact lattice $B\subset V_{S}$ such that $L \oplus B = V_S$. Put $G = \Hom(L, B) \times \Hom(L, B)$ and $x = (0, 0) \in G(S).$ Define
    \begin{align*}
    y_{1}\colon L \longrightarrow V_{S} \overset{p_1}{\longrightarrow} V_{S} \longrightarrow B,\\
      y_{2}\colon L \longrightarrow V_{S} \overset{p_2}{\longrightarrow} V_{S} \longrightarrow B,    
    \end{align*}
    where the first maps are natural inclusions and the last maps are natural projections. Put $y = (y_{1}, y_{2})\in G(S)$. Observe that $L\subset V_S$ is of the form $L_{1}\oplus L_{2}$, where $L_{1} \subset (V_{1})_S$ and $L_{2} \subset (V_{2})_S$, if and only if $p_1(L) \subset L,\: p_2(L) \subset L$. The latter is equivalent to $y_1 = y_2 = 0$. The same holds after replacing $S$ with any $S$-algebra $A$.
    Using this, we obtain that $\mathrm{Eq}(x, y) \cong F$. Hence the theorem follows from Proposition \ref{reprClosedEmb} and Lemma \ref{reprHom}.
\end{proof}

\endgroup

\subsection{The case of a standard Tate $R$-module}\label{sectStandTate}
In this subsection, $V$ is supposed to be of the form $\bigoplus_I R \oplus \prod_J R.$

\begin{lemma}\label{CompletionToBases}
    Let $R$ be a ring. Suppose $F$ is a free $R$-module with a basis $\{e_i\}_{i\in I}.$ Moreover, suppose that we have a splittable injection $L \to F$ of $R$-modules with the cokernel of finite type over $R$. Then Zariski locally on $\Spec R$ there exists a finite subset $J \subset I$ such that $L \oplus K = F$, where $K$ is the submodule of $F$ generated by $\{e_i\}_{i \in J}.$
\end{lemma}
\begin{proof}
    Let $\mathfrak{p} \in \Spec R$. Let $J\subset I$ be a finite subset such that $L_{\kappa(\mathfrak{p})} \oplus K_{\kappa(\mathfrak{p})} = F_{\kappa(\mathfrak{p})}$, where $K\subset F$ is generated by $e_{i},\: i\in J$. Such $J$ exists, since $F_{\kappa(\mathfrak{p})}/L_{\kappa(\mathfrak{p})}$ is a finite-dimensional vector space over $\kappa(\mathfrak{p})$. Since $K$ and $F/L$ are finitely generated projective $R$-modules by our assumptions, we obtain by Lemma \ref{locallyzero} that $K_{R_f}\to F_{R_f}/L_{R_f}$ is an isomorphism for some $f\notin \mathfrak{p}$, from what the statement follows. 
\end{proof}

\begin{prop}\label{Cover}
    The collection of subfunctors $\UB$ forms an open cover of the functor $\GrV$.
\end{prop}
\begin{proof}
    Let $\Spec S \to \GrV$ be a map corresponding to a discrete lattice $L\subset V_{S}.$ Denote $U_{B} = \UB \times_{\GrV}\nolinebreak\Spec S$. By Proposition \ref{open}, it is an open subscheme of $\Spec S.$ We want to show that $\Spec S =  \bigcup U_{B}$, where the union is taken over all compact lattices $B$ of $V.$

    Since $L\subset V_{S}$ is a discrete lattice, we see that, by Proposition \ref{split}, there exists a compact lattice $B' \subset V_{S}$, such that $L \oplus B' = V_{S}.$ Since $V = \bigoplus_I R \oplus \prod_J R$ is standard, there exists a subset $J'\subset J$ such that $J-J'$ is finite and $\prod_{J'} S\subset B'$. Denote $K = \prod_{J'} S$. Then we have
    $$L\oplus B'/K = V_{S}/K.$$
    Since $V$ is standard, $V_{S}/K$ is a free $S$-module, hence the proposition follows from Lemma \ref{CompletionToBases}.
\end{proof}

\begin{thm}\label{thmGrStandVScheme}
    Let $V$ be a standard Tate $R$-module, i.e. $V = \bigoplus_I R \oplus \prod_J R.$ Then the functor $\GrV$ is representable by a separated $R$-scheme.
\end{thm}
\begin{proof}
    This follows from the fact that $\GrV$ is a Zariski sheaf, Proposition \ref{represented}, Proposition \ref{Cover}, Proposition \ref{RepresentCriterion}, and Proposition \ref{diagclosed}.
\end{proof}

\subsection{The case of an arbitrary Tate $R$-module}\label{sectArbitrTateRepr}

\begin{thm}\label{thmGrElementRepr}
    Let $V$ be an elementary Tate $R$-module. Then $\Gr_V$ is a separated $R$-scheme.
\end{thm}
\begin{proof}
    We can pick an elementary Tate $R$-module $V'$ such that $V \oplus V'$ is standard. Pick any discrete lattice $L' \in \Gr_{V'}(R)$, which exists since $V'$ is elementary, and consider the induced map
    \begin{equation}\label{inclusionMAP}
    \Gr_{V} \xrightarrow{(\id, L')} \Gr_{V} \times \Gr_{V'}.    
    \end{equation}
    Note that $\Gr_{V} \times \Gr_{V'}$ is a separated $R$-scheme by Theorem \ref{thmGrStandVScheme} and Theorem \ref{thmProdClosedEmbed}.
    
    Consider two maps $\Gr_{V} \times \Gr_{V'} \to \Gr_{V} \times \Gr_{V'}$. The first map is the identity map and the second one maps a pair of discrete lattices $(L_{1}, L_{2})$ to the pair $(L_{1}, L').$ Then (\ref{inclusionMAP}) induces an isomorphism between $\Gr_{V}$ and the equalizer of these two maps. Thus, by \cite[Tag 01KM]{Sta}, the map (\ref{inclusionMAP}) is a closed embedding, from what the statement follows.
\end{proof}

\begin{rem}
    Let $B$ be a compact lattice in a Tate $R$-module $V$. In particular, $V$ is elementary. Hence $\Gr_V$ is an $R$-scheme by Theorem \ref{thmGrElementRepr}. Then there is a {\it determinant line bundle} $\mathcal{D}et_B$ on $\Gr_V$ such that for a point $x\in \Gr_V(S)$ corresponding to a discrete lattice $L$ in $V_S$, we have
    \[
        x^*\mathcal{D}et_B=  \operatorname{det}(L\oplus B_S \longrightarrow V_S)
    \]
    on $\Spec S$.
    However, we do not use this notion in the paper.
\end{rem}

\begin{thm}\label{thmGrAlgSpace}
    Let $V$ be a Tate $R$-module. Then $\GrV$ is represented by a separated algebraic space over $R$.
\end{thm}
\begin{proof}
    By \cite[Theorem 3.4]{Dr06} (see also \cite[Proposition 2.12(ii)]{BBE02}), there exists an \'etale (even Nisnevich) covering $\Spec S \to \Spec R$ induced by $f\colon R\to S$ such that $V_{S}$ is an elementary Tate $S$-module. Note that
    $$f_!\Gr_{V_S} = \GrV\times \Spec S,$$
    from what one can easily see that the map of functors $f_!\Gr_{V_S} \to \GrV$ is surjective and \'etale. Since $\Gr_{V_S}$ is an $S$-scheme, we obtain that $f_!\Gr_{V_S}$ is an $R$-scheme.
    The diagonal is representable by a closed embedding by Proposition \ref{diagclosed}. Hence the result follows.
\end{proof}

\subsection{Construction of $\KrV$ and $\Sc_{V, W}$}\label{sectKrScConstruct}
Let $V$ be a topological $R$-algebra which is a Tate $R$-module and let $W$ be a $V$-module which is a Tate $R$-module. For example, one can take $W = R((t))$ as a module over itself.
Note that $W_S$ is a $V_S$-module for any $R$-algebra $S$ by \cite[Chapter III, \S 6.5, Theorem 1]{Bo89}.

\begin{df}
Define functors $\KrV\subset \GrV$ and $\Sc_{V, W}\subset \KrV\times_R \Gr_W$ as follows: for an $R$-algebra $S$ set
\begin{align*}
\KrV(S) &= \{A\in \GrV(S)\mid A\cdot A\subset A, \: 1_V\in A\},\\
\Sc_{V, W}(S) &= \{(A, L)\in \KrV(S)\times\Gr_W(S)\mid A\cdot L\subset L\}.
\end{align*}
\end{df}
In other words, $\KrV(S)$ parametrizes all subalgebras of $V_S$, which are discrete lattices,  and $\Sc_{V, W}(S)$ parametrizes all pairs $(A, L)$, where $A\subset V_S$ is a subalgebra and $L\subset W_S$ is an $A$-module such that both $A$ and $L$ are discrete lattices.

\begin{rem}
    Let us point out that the abbreviations $\Kr$ and $\Sc$ stand for {\it Krichever} and {\it Schur}, respectively. This notation is motivated by the Krichever correspondence and the theory of Schur pairs (e.g., see \citeleft\citen{Mu90}\citepunct\citen{Zh23}\citeright).
\end{rem}

\begin{prop}\label{propKrScClosedGr}
    Inclusions $\KrV\subset  \GrV$ and $\Sc_{V, W}\subset \KrV\times \Gr_W$ are representable by closed embeddings. In particular, $\KrV$ and $\Sc_{V,W}$ are separated algebraic spaces over $R$ and, when $V$ and $W$ are elementary, separated $R$-schemes.
\end{prop}
\begin{proof}
    First, let us prove that $\Kr_{V}\subset \GrV$ is a closed embedding. Suppose that $z\colon \Spec S \to \Gr_{V_{S}}$ is an $S$-point given by a discrete lattice $L \subset V_{S}.$ Put $F\colon \SAlg \to \mathrm{Set}$ the pullback of the inclusion $\Kr_{V_{S}} \subset \Gr_{V_{S}}$ along the map $z$.
    
    Pick a compact lattice $B \subset V_{S}$ such that $L \oplus B = V_{S}$ and put $G = \Hom(L\otimes_{S} L, B)\times \Hom(S, B),\  x = (0, 0)\in G(S)$. Define $y = (y_1,y_2)\in G(S)$ as compositions
    \[
    \begin{aligned}
        y_1 &\colon L\otimes_{S} L \longrightarrow V_{S} \otimes_{S} V_{S} \overset{\mathrm{mult}}\longrightarrow V_{S} = L \oplus B \longrightarrow B, \\
        y_2 &\colon S \longrightarrow V_S = L\oplus B \longrightarrow B,
    \end{aligned}
    \]
    where the first map of $y_1$ is the tensor product of standard inclusions, the first map of $y_2$ is the structure morphism, and the last maps are the standard projections. It is easy to see that $\mathrm{Eq}(x,y) \cong F$. Hence the assertion about the first inclusion follows from Proposition \ref{reprClosedEmb} and Lemma \ref{reprHom}.

    Now let us prove that $\Sc_{V, W}\subset \KrV\times_R \Gr_W$ is representable by a closed embedding. Suppose that $z\colon \Spec S \to  \Kr_{V_{S}}\times \Gr_{W_{S}}$ is an $S$-point given by a pair of lattices $(L_{1}, L_{2})$, where $L_{1} \subset V_{S}, L_{2} \subset W_{S}$. Denote $F\colon \SAlg \to \mathrm{Set}$ the pullback of the inclusion $\Sc_{V_{S}} \subset \Kr_{V_{S}} \times \Gr_{W_{S}}$ along $z$.

    Pick a compact lattice $B_{2} \subset W_{S}$ such that $L_{2} \oplus B_{2} = W_{S}$ and put $G = \Hom(L_{1} \otimes_{S} L_{2}, B_{2}), \ x = 0 \in G(S).$ Define an element $y\in G(S)$ as a composition
    $$y\colon L_{1} \otimes_{S} L_{2} \longrightarrow V_{S} \otimes_{S} W_{S} \overset{\mathrm{mult}}{\longrightarrow} W_{S} = L_{2} \oplus B_{2} \longrightarrow B_{2},$$
    where the first map is the tensor product of standard inclusions and the last map is the standard projection. It is easy to see that $\mathrm{Eq}(x,y) \cong F$. From this, Proposition \ref{reprClosedEmb}, and Lemma \ref{reprHom}, we deduce the assertion about the second inclusion.

    The second part of the assertion follows from Theorems \ref{thmGrAlgSpace} and \ref{thmGrElementRepr}.
\end{proof}

\section{Krichever correspondence}\label{sectKrichCorr}
The main goal of this section is to establish a functorial correspondence between certain {\it discrete lattices} and certain {\it geometric data}.

\subsection{Twisted Laurent series}\label{sectTwistLaur}

In this subsection, we define Tate $R$-modules ``Zariski locally looking like $R((t))$'' with some additional structure. 
See also Proposition \ref{propFpqcTwLaurSerZar} in Appendix, which shows that replacing ``Zariski locally'' with ``fpqc locally'' yields no greater generality.

\begin{df}\label{dfTwistedLaurent}
	Let $R$ be a commutative ring. By {\it twisted Laurent series} $\V$ over $R$, we mean a pair $(V, {\bf B})$, where $V$ is a topological $R$-algebra which is a Tate $R$-module and
	$${\bf B}\colon \ldots\subset B_{-1}\subset B_0\subset B_1\subset \ldots \subset V$$
	is an increasing filtration of $V$ by compact lattices such that there is a Zariski open cover $\Spec R = \bigcup_{i\in I}\Spec R_i$ and for any $i\in I$ there exists an isomorphism $\phi_i\colon V_{R_i}\xrightarrow{\sim}R_i((t))$ of topological $R_i$-algebras such that $\phi_i\big((B_n)_{R_i}\big) = t^{-n}R_i[[t]]$ for any $n\in \Z$.
\end{df}

Note that ${\bf B}$ is a separated and exhaustive filtration, $B_0$ is topological $R$-algebra which is a Tate $R$-module, and $B_n B_m\subset B_{n + m}$ for any $n, m\in \Z$. There is also a well-defined homomorphism
\[
    \nu\colon V^{\times}\longrightarrow \underline{\Z}(R)
\]
induced by similar homomorphisms on $R_i((t))^{\times}$. Observe also that $R\to B_0/B_{-1}$ is an isomorphism of rings, since this holds locally. Hence there is a natural projection $B_0\to R$ locally looking like $R_i[[t]]\xrightarrow{t \mapsto 0} R_i$. 

\begin{rem}\label{remTwLaurSerGlue}
If $V$ is as above, then the choice of such filtration $\mathbf{B}$ is equivalent to giving a Zariski cover $\Spec R = \bigcup \Spec R_i$ and isomorphisms $V_{R_i}\cong R_i((t))$ such that for all $i,j$ the induced transition automorphism of $R_{ij}((t))$ (where $R_{ij}=R_i\otimes_R R_j$) preserves $tR_{ij}[[t]]$. This also shows by \cite[Theorem 3.3]{Dr06} that the set of isomorphism classes of twisted Laurent series is in bijection with $\check{H}^1_{\mathrm{Zar}}(\Spec R, \Aut^{\mathrm{alg}, +})$, where $\Aut^{\mathrm{alg}, +}$ is a Zariski sheaf on $\Spec R$ whose $S$-points are continuous $S$-algebra automorphisms of $S((t))$ preserving $tS[[t]]$. In fact, the transition automorphisms above can be taken of the form $t\mapsto at$ for $a\in R^*_{ij}$, see Proposition \ref{propTwLaurSerPicR} in Appendix.
\end{rem}

\begin{df}\label{dfModTwistLaur}
    Let $ \V = (V, {\bf B})$ be twisted Laurent series and $r \in \underline{\Z}_{\geq 0}(R).$ By a {\it $\V$-module $\W$ of rank $r$}, we mean a pair $(W, {\bf C})$, where $W$ is a $V$-module which is a Tate $R$-module and
    $${\bf C}\colon \ldots\subset C_{-1}\subset C_0\subset C_1\subset \ldots \subset W$$
    is an increasing filtration by compact lattices such that there is a Zariski open cover $\Spec R = \bigcup_{i\in I}\Spec R_i$ and for any $i\in I$, $r$ is constant on $\Spec R_i$ and there is an isomorphism $\psi_i\colon W_{R_i}\xrightarrow{\sim} V_{R_i}^{\oplus r}$ of $V_{R_i}$-modules such that $\psi_i\big((C_n)_{R_i}\big) = (B_n^{\oplus r})_{R_i}$ for any $n\in \Z$.
\end{df}

As in the case of twisted Laurent series, ${\bf C}$ is a separated and exhaustive filtration. Moreover, $ B_{m} C_{n} \subset C_{n+m}$. Observe that $\V$ and $\W$ are elementary Tate $R$-modules by Remark \ref{RemarkDiscrCompProjective}. 

Note that there is a notion of the {\it base change} for twisted Laurent series and modules over them. Namely, let $R\to S$ be a ring map, $\V$ be twisted Laurent series, and $\W$ be a $\V$-module.
Define $\V_S = (V_S, {\bf B}_S)$ and $\W_S = (W_S, {\bf C}_S)$, where $V_S$ and $W_S$ are base changes (in the sense of Definition \ref{DefBaseChange}) of the corresponding Tate $R$-modules $V$ and $W$, and ${\bf B}_S$ and ${\bf C}_S$ are the termwise base changes of the corresponding filtrations.

    Observe that the filtration in Definition \ref{dfTwistedLaurent} can be recovered from $B_0$ and $B_{-1}$. Indeed, since the trivialization of $(B_{-1})_{R_i}$ is equal to $tR_i[[t]]$, we see that the transition isomorphism $\phi_j\circ\phi^{-1}_i\colon R_{ij}((t))\to R_{ij}((t))$ is of the form $t\mapsto at+\ldots$ with $a\in R^\times_{ij}$. Hence compact lattices $t^{-n}R_{ij}[[t]]$ for $n\in \Z$ are preserved under these transition maps, from what follows that $B_n$ is a glueing of $\phi^{-1}_i(t^{-n}R_i[[t]])$. By the same argument, one can see that the filtration in Definition \ref{dfModTwistLaur} can be recovered from $B_0$, $B_{-1}$, and $C_0$. We prefer to include all filtrations in the notation, since they form part of the data needed for the Krichever correspondence. This motivates the following definition.

\begin{df}\label{dfIsoTwistLaurSer}
    \begin{enumerate}[label = \arabic*), itemsep=0.03em, leftmargin=*, itemindent=0pt]

        \item Let $\V = (V, {\bf B})$ and $\V' = (V', {\bf B}')$ be twisted Laurent series. A {\it morphism} between $\V$ and $\V'$ is a continuous morphism $\sigma\colon V\to V'$ of topological $R$-algebras such that $\sigma(B_0) \subset B_0'$ and $\sigma(B_{-1})\subset B_{-1}'$.

        \item Let $\W = (W, {\bf C})$ be a $\V$-module and let $\W' = (W', {\bf C'})$ be a $\V'$-module. A {\it $\sigma$-semilinear morphism} between $\W$ and $\W'$, where $\sigma\colon\V\to \V'$ is a morphism of twisted Laurent series, is a continuous morphism $\theta\colon W\to W'$ of topological $R$-modules such that $\theta(v w) = \sigma(v)\theta(w)$ for any $v\in V$, $w\in W$ and $\theta(C_0)\subset C_0'$.
    \end{enumerate}
\end{df}

Note that it follows from the above definition that $\theta(C_{-1})\subset C'_{-1}$. Indeed, this can be verified locally on $\Spec R$ (see Lemma \ref{RemDescentTopMod}), and in the case of Laurent series we have $C_{-1} = B_{-1}C_0$, whence $\theta(C_{-1}) = \sigma(B_{-1})\theta(C_0)\subset B_{-1}'C_0'\subset C_{-1}'$. By the same argument, we obtain that $\sigma(B_{n}) \subset B'_{n}$ and $\theta(C_{n}) \subset C'_{n}$ for $n\leq 0$. But note that such inclusions do not hold in general for $n > 0$, e.g. consider a continuous morphism $R((t))\to R((t))$, $t\mapsto t^2$. In fact, using decomposition from \cite[Proposition 4.3]{GO15}, one can show that if $\sigma(B_{n})\subset B_n'$ for $n\in \Z$, then $\sigma$ is an isomorphism.

\begin{rem}  
    Consider a category of pairs $(B_{-1}\subset B_0)$ of linearly compact Tate $R$-modules Zariski locally looking like $(tR[[t]]\subset R[[t]])$, where $B_0$ is a topological $R$-algebra. Morphisms are defined similarly as in Definition \ref{dfIsoTwistLaurSer} with the requirement that Zariski locally $t$ maps to $R[[t]]\cap R((t))^\times$. Then there is a forgetful functor
    \[
        \V = (V, {\bf B}) \longmapsto (B_{-1}\subset B_0)
    \]
    from the category of twisted Laurent series, which turns out to be an equivalence by \cite[Theorem 3.3]{Dr06} and discussion before Definition \ref{dfIsoTwistLaurSer}. 
\end{rem}

\begin{rem}
    Any morphism between twisted Laurent series is injective, see Lemma \ref{RemDescentTopMod} and Proposition \ref{propInjLaurentMorph} in Appendix.
\end{rem}

\begin{lemma}
    Let $\V$ be a twisted Laurent series and let $\W$ be a $\V$-module. Let $\sigma\colon \V\to \V'$ be an isomorphism of twisted Laurent series and let $\theta\colon \W\to \W'$ be a $\sigma$-semilinear isomorphism. Then $\sigma(B_n) = B_n'$ and $\theta(C_n) = C_n'$ for any $n\in \Z$.
\end{lemma}
\begin{proof}
   Since the statement is local on $\Spec R$ (cf. Lemma \ref{RemDescentTopMod}), it suffices to assume $\V = \V' = R((t))$ and $\W = \W' = R((t))^{\oplus r}$. In this case, $\sigma$ maps $t$ to $t\mapsto at + \ldots$, where $a\in R^*$, hence preserves $t^{-n}R[[t]]$ for any $n\in \Z$. Thus $\sigma(B_n) = B_n'$ for $n\in \Z$. Since $C_n = B_nC_0$ and $C_n' = B_n'C_0'$ in case of Laurent series, we also obtain $\theta(C_n) = C_n'$ for $n\in \Z$.
\end{proof}

\begin{df}\label{dfMorphKrSc}
    \begin{enumerate}[label = \arabic*), itemsep = 0.03em, leftmargin=*, itemindent=0pt]
        \item Define a category $\Krc$ as follows. Object in $\Krc$ is a tuple $\big(S, \V, A \big)$, where $S$ is an $R$-algebra, $\V = (V, {\bf B})$ is a twisted Laurent series over $S$, and $A\in \Kr_V(S)$. A morphism $\big(S', \V', A'\big)\to \big(S, \V, A\big)$ is a collection $(\varphi, \sigma)$, where $\varphi\colon S\to S'$ is a morphism of $R$-algebras and $\sigma\colon \V_{S'}\to \V'$ is a morphism of twisted Laurent series such that $\sigma(A_{S'})\subset A'$.
        \vspace{0.1cm}

        \item Define a category $\Scc$ as follows. Object in $\Scc$ is a tuple $\big(S, \V, \W, A, L \big)$, where $S$ is an $R$-algebra, $\V = (V, {\bf B})$ is a twisted Laurent series over $S$, $\W = (W, {\bf C})$ is a $\V$-module, and $(A, L)\in \Sc_{V, W}(S)$. A morphism $\big(S', \V', \W', A', L'\big)\to \big(S, \V, \W, A, L\big)$ is a collection $(\varphi, \sigma, \theta)$, where $\varphi\colon S\to S'$ is a morphism of $R$-algebras, $\sigma\colon \V_{S'}\to \V'$ is a morphism of twisted Laurent series such that $\sigma(A_{S'})\subset A'$, and $\theta\colon \W_{S'}\to \W'$ is a $\sigma$-semilinear morphism such that $\theta(L_{S'})\subset L'$.
    \end{enumerate}
\end{df}
 
It follows from Proposition \ref{propHomTateIndScheme}, \cite[Theorem 3.3]{Dr06}, Proposition \ref{EmbeddingAfterBaseChange}, and Proposition \ref{propFpqcTwLaurSerZar} in Appendix that $\Krc$ and $\Scc$ are fpqc stacks over $\mathrm{Aff}/R$.
We will denote by $\Krc(S)$ and $\Scc(S)$ its fibers over an $R$-algebra $S$.
There is an obvious forgetful functor $\Scc\to \Krc$, which forgets $\W$ and $L$.
Moreover, there is a strict section to this functor sending $A$ to $(A, A)$ with $\W = \V$.

\subsection{Triplets and quintets}\label{sectTriplQuint}
Let $\pi \colon C\to \Spec R$ be a separated morphism with fibers of pure dimension $1$.
Denote by $\mathcal{O}$ the structure sheaf of $C$.
Let $p$ be an $R$-point of $C$, i.e. $p\in C(R)$. Since $\pi$ is separated, $p$ defines a closed subscheme of $C$ isomorphic to $\Spec R$ which we will also denote by $p$. Assume also that $C$ is smooth near $p$. Then $p$ is an effective Cartier divisor on $C$ by \cite[Th\'eor\`eme 17.12.1]{EGAIV4}.

Let also $\F$ be a quasicoherent sheaf which is locally free of rank $r\in \underline{\Z}_{\geq 0}(R)$ near $p$. Put $\F(kp)= \F \otimes_\mathcal{O} \mathcal{O}(kp)$. Note that $\mathcal{O}\big((n - k)p\big)$, where $n, k\in \Z$ with $n < k$, is an ideal sheaf of a thickening of $p$ in $C$ in the sense of \cite[Tag 04EW]{Sta}; by \cite[Tag 06AD]{Sta}, it is an affine scheme. Hence $H^1\big(C, \mathcal{F}(kp)/\mathcal{F}(np)\big) = 0$ for $n < k$. Since $p$ is a Cartier divisor and $\mathcal{F}$ is locally free near $p$, one can see that $H^0\big(C, \mathcal{F}(kp)/\mathcal{F}(np)\big)$ is finitely generated projective $R$-module and commute with any base change.

For $n < k$ there are maps
\begin{align*}
H^0\big(C, \F(kp)/\F(np)\big) &\longhookrightarrow H^0\big(C, \F((k + 1)p)/\F(np)\big), \\
H^0\big(C, \F(kp)/\F(np)\big)&\longtwoheadrightarrow H^0\big(C, \F(kp)/\F((n + 1)p)\big),
\end{align*}
where the last map is a surjection, since $H^1$ vanishes by the above considerations. Hence for any $k \in \Z$ we can define
$$\Fhat_{p}(k) = \varprojlim_{n < k} H^0\big(C, \F(kp)/\F(np)\big)$$
equipped with an inverse limit topology. By Lemma \ref{SequenceOfProjectives}, $\widehat{\F}_{p}(k)$ is a linearly compact Tate $R$-module. Define also
$$\KK_{p}(\F) = \varinjlim_{k>0} \  \Fhat_p(k)$$
equipped with a direct limit topology. Applying Lemma \ref{SequenceOfProjectives} again, we obtain that $\KK_p(\F)$ is an elementary Tate $R$-module, and $\Fhat_p(k)$ is a compact lattice for $k\in \Z$.  
Denote
$$ \Ohat_{p} = \Ohat_{p}(0), \quad \KK_{p} = \KK_{p}(\mathcal{O}).$$
Note that $\Ohat_p$ and $\KK_p$ are topological $R$-algebras which are Tate $R$-modules. Besides, $\Fhat_p(k)$ is an $\Ohat_p$-module for $k\in \Z$ and $\KK_p(\mathcal{F})$ is a $\KK_p$-module. We will write $\KK_{C, p}(\mathcal{F})$ and $\Fhat_{C, p}(k)$ if we need to emphasize $C$.

By the base change property discussed above, for any ring map $f\colon R\to S$ we have
$$H^0\big(C_{S}, \F_{S}(kp)/\F_{S}(np)\big) \cong H^0\big(C, \F(kp)/\F(np)\big)\otimes_{R} S,$$
where $C_{S} = C \times_{ R} \Spec S$, $\F_{S}$ is a pullback of $\F$, and we denote the image of $p$ under the map $C(R) \to C(S)$ by the same letter. Therefore, we obtain a natural topological isomorphism
\begin{equation}\label{eqKKiso}
\KK_{p}(\F_{S}) \cong \KK_{p}(\F)_{S},
\end{equation}
where the right hand side is the base change of a Tate $R$-module (see Definition \ref{DefBaseChange}).
The analogous statement holds for $\Fhat_{p}(k)$.

\begin{lemma}
    Let $C$ be a separated $R$-scheme with
    fibers of pure dimension $1$ and let $p \in C(R)$ be such that $C$ is smooth near $p$. Let also $\F$ be a quasicoherent sheaf which is locally free of rank $r\in \underline{\Z}_{\geq 0}(R)$ near $p$. Then
    \begin{enumerate}[label = \arabic*)]
        \item The pair $\K_{C,p} = \big(\KK_{p}, \{\Ohat_{p}(k)\}_{k\in \Z})$ is twisted Laurent series over $R$,
        \item The pair $\K_{C, p}(\F) = \big(\KK_{p}(\F), \{\Fhat_{p}(k)\}_{k \in \Z})$ is a $\K_{C, p}$-module of rank $r$.
    \end{enumerate}
\end{lemma}
\begin{proof}
    Since (the image of) $p$ is an effective Cartier divisor, there exists a Zariski cover \linebreak $\Spec R = \bigcup_i \Spec R_{i}$ such that $p$ restricted to $C_{R_{i}}$ is cut out by a single equation $t_{i} = 0$ in some neighborhood of $p$, where $t_i$ is a non-zero divisor. Hence one can identify the $R_{i}$-module 
    \[
        H^0\big(C, \mathcal{O}(kp)/\mathcal{O}(np)\big)\otimes_{R} R_{i}
    \]
    for $n < k$ with $t_i^{-k}R_{i}[[t_i]] / t_{i}^{-n} R_{i}[[t_i]]$. Therefore,
    $$\Ohat_{p}(k)_{R_{i}} \cong t_{i}^{-k}R_{i}[[t_{i}]] \ \  \mathrm{and} \ \ (\KK_{p})_{R_i} \cong R_{i}((t_{i})),$$
    from what the first item follows. Since $\mathcal{F}$ is locally free near $p$, the second item can be proved similarly.
\end{proof}

\begin{lemma}\label{lemmaFlocallyfree}
    Let $\pi \colon C\to \Spec R$ be a separated finitely presented morphism
    with irreducible fibers of dimension $1$. Let $\mathcal{F}$ be a finitely presented quasicoherent sheaf on $C$ which is flat over $R$. Let $r\in \underline{\Z}_{\geq 0}(R)$.
    Assume that $\mathcal{F}|_{C_x}$ is a torsion-free sheaf of  rank $r$ on the fiber $C_x$ for any $x\in \Spec R$. Then $\mathcal{F}|_{C^\mathrm{sm}}$ is a locally free sheaf of rank $r$, where $C^{\mathrm{sm}}$ is the smooth locus of $\pi$.
\end{lemma}
\begin{proof}
    Let $y\in C^\mathrm{sm}$ and $x = \pi(y)$. Since $C_x= C\times_R \Spec \kappa(x)$ is one-dimensional and smooth at $y$ and $\mathcal{F}|_{C_x}$ is torsion-free, we obtain that $\mathcal{F}|_{C_x}$ is flat at $y$. Thus $\mathcal{F}|_{C^\mathrm{sm}}$ is flat by \cite[Th\'eor\`eme 11.3.10]{EGAIV3}. Since $\mathcal{F}|_{C^{\mathrm{sm}}}$ is finitely presented and flat, the assertion follows.
\end{proof}

\begin{df}\label{dfTripQuin}
    \begin{enumerate}[label = \arabic*), itemsep = 0.03em, leftmargin=*, itemindent=0pt]
        \item Let $\V$ be twisted Laurent series. A {\it triplet with respect to $\V$} is a collection $(C, p, \phi)$, where
        \begin{enumerate}[label = (\roman*)]
            \item $C$ is a flat proper finitely presented scheme over $R$ such that all geometric fibers are integral one-dimensional schemes,

            \item $p\in C(R)$ is an $R$-point such that $C$ is smooth near $p$, 

            \item $\phi\colon \K_{C, p}\to \V$ is an isomorphism of twisted Laurent series.
    \end{enumerate}
    \vspace{0.1cm}
    \item Let $\W$ be a $\V$-module of rank $r\in \underline{\Z}_{\geq 0}(R)$. A 
    {\it quintet with respect to 
    $\W$} is a collection $(C, p, \phi, \mathcal{F}, \psi)$, where 
    \begin{enumerate}[label = (\roman*)]
        \item $(C, p, \phi)$ is a triplet with respect to $\V$,

        \item $\mathcal{F}$ is a finitely presented quasicoherent sheaf on $C$ which is flat over $\Spec R$ and for any $x\in \Spec R$ the restriction $\mathcal{F}|_{C_x}$ is a torsion-free sheaf of rank $r$ on the fiber $C_x$, 

        \item $\psi\colon \K_{C, p}(\F)\to \W$ is a $\phi$-semilinear isomorphism. 
    \end{enumerate}
    \end{enumerate}
\end{df}

\begin{df}\label{dfMorphTripQuin}
    \begin{enumerate}[label = \arabic*), itemsep = 0.03em, leftmargin=*, itemindent=0pt]
        \item Define a category $\Tr$ as follows. Object in $\Tr$ is a tuple $\big(S, \V, (C, p, \phi)\big)$, where $S$ is an $R$-algebra, $\V$ is a twisted Laurent series over $S$, and $(C, p, \phi)$ is a triplet over $S$ with respect to $\V$. A morphism $\big(S', \V', (C', p', \phi')\big)\to \big(S, \V, (C, p, \phi)\big)$ is a collection $(\varphi, f)$, where $\varphi\colon S\to S'$ is a morphism of $R$-algebras and $f\colon C'\to C_{S'}$ is a morphism of $S'$-schemes such that $f$ maps $p'\in C'(S')$ to $p\in C_{S'}(S')$ and $f(C'\setminus p')\subset C_{S'}\setminus p$.
        \vspace{0.1cm}

        \item Define a category $\Qu$ as follows. Object in $\Qu$ is a tuple $\big(S, \V, \W,  (C, p, \phi, \mathcal{F}, \psi)\big)$, where $S$ is an $R$-algebra, $\V$ is a twisted Laurent series over $S$, $\W$ is a $\V$-module, and $(C, p, \phi, \mathcal{F}, \psi)$ is a quintet over $S$ with respect to $\W$. A morphism $\big(S', \V', \W',  (C', p', \phi', \mathcal{F}', \psi')\big)\to \big(S, \V, \W,  (C, p, \phi, \mathcal{F}, \psi)\big)$ is a collection $(\varphi, f, \alpha)$, where $(\varphi, f)$ is a morphism of triplets
        and $\alpha\colon f^*\mathcal{F}_{S'}\to \mathcal{F}'$ is a morphism of quasicoherent sheaves on $C'$.
    \end{enumerate}
\end{df}

It follows from Proposition \ref{propHomTateIndScheme}, \cite[Theorem 3.3]{Dr06}, Proposition \ref{propFpqcTwLaurSerZar} in Appendix, \cite[Tags 040L and 023T]{Sta}, and \cite[Expos\'e VIII, Proposition 7.8]{SGA1} that $\Tr$ and $\Qu$ are fpqc stacks over $\mathrm{Aff}/R$. We will denote by $\Tr(S)$ and $\Qu(S)$ its fibers over an $R$-algebra $S$. There is an obvious forgetful functor $\Qu\to \Tr$, which forgets $\W$, $\mathcal{F}$, and $\psi$. Moreover, there is a strict section to this functor sending $(C, p, \phi)$ to $(C, p, \phi, \mathcal{O}_C, \phi)$ with $\W = \V$.

\begin{rem}\label{remPureGeomCondition}
    Let $\mathrm{Curv}_*$ and $\mathrm{Curv}_*^{\mathrm{tf}}$ denote the fpqc stacks over $\mathrm{Aff}/R$ of tuples $(S, C, p)$ and $(S, C, p, \mathcal{F})$, respectively, with objects and morphisms as in Definitions \ref{dfTripQuin} and \ref{dfMorphTripQuin}. Then there are natural forgetful functors
    \[
        \Tr\longrightarrow \mathrm{Curv}_*, \quad \Qu \longrightarrow \mathrm{Curv}_*^{\mathrm{tf}}
    \]
    with canonical strict sections 
    \[
        (S, C, p)\mapsto \big(S, \K_{C, p}, (C, p, \id_{\K_{C, p}})\big), \quad (S, C, p, \mathcal{F})\mapsto \big(S, \K_{C, p}, \K_{C, p}(\mathcal{F}), (C, p, \id_{\K_{C, p}}, \mathcal{F}, \id_{\K_{C, p}(\mathcal{F})})\big).
    \]
    These are equivalences of fpqc stacks over $\mathrm{Aff}/R$. Nevertheless, we consider categories $\Tr$ and $\Qu$ to make the exposition more natural and to address moduli problems.
\end{rem}

\subsection{Construction of Krichever functors}\label{sectKrichMap}
 Let $\pi\colon C \to \Spec R$ be a flat proper finitely presented scheme such that all geometric fibers are integral one-dimensional schemes. Let $p\in C(R)$ be an $R$-point such that $C$ is smooth near $p$. Then $p$ is an effective Cartier divisor, see Subsection \ref{sectTriplQuint}. Let $U$ be an open complement to $p$ in $C$. Since the restriction of $p$ to any fiber is an ample Cartier divisor, one can deduce from \cite[Corollaire 9.6.4]{EGAIV3} that $p$ is a $\pi$-ample Cartier divisor on $C$ (see also \cite[Proposition 26.168]{GW23}). In particular, $U$ is affine \cite[Tags 0C6J, 01X0, and 01PZ]{Sta} and $\pi$ is projective.

 \begin{rem}\label{remBaseChangeCurve}
     Note that for any ring map $R\to S$, the base change $C_S = C\times_R \Spec S$ is a flat proper finitely presented scheme over $S$ with all fibers being geometrically integral one-dimensional schemes, and $C_S$ is smooth near $p\in C_S(S)$ (as before, we denote the image of $p$ under the map $C(R)\to C(S)$ by the same letter). 
 \end{rem}
 
 Let $r\in \underline{\Z}_{\geq 0}(R)$ and let $\mathcal{F}$ be a finitely presented quasicoherent sheaf on $C$ which is flat over $R$ such that $\mathcal{F}|_{C_x}$ is a torsion-free sheaf of rank $r$ on the fiber $C_x$ for any $x\in \Spec R$. By Lemma \ref{lemmaFlocallyfree}, $\F$ is locally free near $p$, so for any pair of integers $m < n$ there is a short exact sequence of sheaves on $C$
 $$0\longrightarrow \F(mp)\longrightarrow \F(np)\longrightarrow \F(np)/\F(mp)\longrightarrow 0,$$
and from the long cohomology sequence we obtain an embedding 
\begin{equation}\label{eqEmbCohom}
H^0(C, \mathcal{F}(np))/H^0(C, \mathcal{F}(mp))\longhookrightarrow H^0\big(C, \mathcal{F}(np)/\mathcal{F}(mp) \big).
\end{equation}
 
 There is the following composition
 \begin{align}\label{eqCompDiscrLat}
     \mathcal{F}(U) = \varinjlim_{n > 0}H^0(C, \mathcal{F}(np))\longrightarrow \varinjlim_{n > 0}\varprojlim_{m > 0} H^0\big(C, \mathcal{F}(np)/\mathcal{F}(-mp) \big) = \KK_{p}(\F).
 \end{align}
We will show in Lemma \ref{lemmaEmbDiscrLat} below that this composition is an embedding of a discrete lattice. 
Note that by Remark \ref{remBaseChangeCurve}, we can make the same construction for any ring map $R\to S$, since the pullback $\F_S$ of $\F$ to $C_S$ is torsion-free of rank $r$ on fibers. Moreover, there is the following commutative diagram
\begin{equation}\label{eqDiagFKK}
    \begin{tikzcd}
        \F(U)\otimes_R S\arrow{r}\arrow[equals]{d}[rotate = -90, xshift = -2ex, yshift = 1ex]{\resizebox{0.4cm}{0.1cm}{$\sim$}} & \KK_p(\F)_S\arrow[equals]{d}[rotate = -90, xshift = -2ex, yshift = 1ex]{\resizebox{0.4cm}{0.1cm}{$\sim$}}\\
        \F_S(U_S)\arrow{r} & \KK_p(\F_S).
    \end{tikzcd}
\end{equation}
The left isomorphism follows from the fact that $U$ is affine and the right isomorphism is \eqref{eqKKiso}.

\begin{lemma}\label{lemmaVanishCohomology}
    Let $C$, $p$, and $\mathcal{F}$ be as above. Then for $m\gg 0$, $H^0\big(C, \mathcal{F}(mp)\big)$ is a finitely generated projective $R$-module and $H^0\big(C, \mathcal{F}(-mp)\big) = H^1\big(C, \mathcal{F}(mp)\big) = 0$. 
\end{lemma}
\begin{proof}
    The first part of the assertion follows from \cite[Proposition 23.153]{GW23}. The vanishing of $H^1\big(C, \mathcal{F}(mp)\big)$ for $m\gg 0$ follows from \cite[Corollary 23.144]{GW23}, since it vanishes fiberwise.

    Let $x\in \Spec R$. Denote the (scheme-theoretic) intersection of $p$ and $C_x$ by the same letter $p$.
    By our assumptions, the sheaf $\F_x$ is torsion-free on $C_x$. Hence
    $$\bigcap_{m > 0}H^0\big(C_x, \mathcal{F}_x(-mp)\big)\longhookrightarrow \bigcap_{m > 0}\big(\mathcal{F}_x(-mp)\big)_p = 0,$$
    where the equality follows from the Nakayama lemma, since $p$ is smooth on $C_x$ and $\mathcal{F}_x$ is torsion-free of rank $r$ and hence finite locally free at $p$. Since $H^0\big(C_x, \mathcal{F}_x(-mp)\big)$ is finite-dimensional over $\kappa(x)$, we obtain that $H^0\big(C_x, \mathcal{F}_x(-mp)\big) = 0$ for $m\gg 0$. Hence from \cite[Theorem 23.140]{GW23}, we can deduce that $H^0\big(C, \mathcal{F}(-mp)\big) = 0$ for $m\gg 0$.
\end{proof}

\begin{lemma}\label{lemmaEmbDiscrLat} 
    \begin{enumerate}[label = \arabic*), itemsep = 0.03em, leftmargin=*, itemindent=0pt]
    \item The composition \eqref{eqCompDiscrLat} is an embedding of a discrete lattice in
    $\KK_{p}(\F)$.

     \item We have $\F(U)\cap \Fhat_p(n) = H^0(C, \F(np))$ for any $n\in \Z$.
    \end{enumerate}
\end{lemma}
\begin{proof}
    Since the second map in \eqref{eqCompDiscrLat} is a direct limit of maps
    $$H^0(C, \mathcal{F}(np))\longrightarrow \varprojlim_{m > 0}H^0(C, \mathcal{F}(np))/H^0(C, \mathcal{F}(-mp))\longhookrightarrow \varprojlim_{m > 0}H^0\big(C, \mathcal{F}(np)/\mathcal{F}(-mp) \big),$$
    where the first map is an isomorphism by Lemma \ref{lemmaVanishCohomology} and the second one is an inclusion by \eqref{eqEmbCohom}, we obtain that the composition \eqref{eqCompDiscrLat} is an embedding. Applying the same argument for a ring map $R\to S$, we obtain that $\F(U)\otimes_R S\hookrightarrow \KK_p(\F)_S$ by \eqref{eqDiagFKK}.

    Fix $n, m\in \Z$ with $n\geq m$. From the long cohomology sequence, we obtain an exact sequence
    \begin{equation}\label{eqLNCISBI}
        0\longrightarrow H^0(C, \mathcal{F}(mp))\longrightarrow H^0(C, \F(np))\longrightarrow H^0\big(C, \F(np)/\F(mp)\big).
    \end{equation}
    Taking $\varinjlim_{n}$, we obtain 
    \begin{equation}\label{eqOJSONION}
        0\longrightarrow H^0(C, \mathcal{F}(mp))\longrightarrow\F(U) \longrightarrow \varinjlim_{n\geq m}H^0\big(C, \F(np)/\F(mp)\big).
    \end{equation}
    One can see that the last term is equal to $\KK_p(\F)/\Fhat_p(m)$ (see also the proof of Lemma \ref{SequenceOfProjectives}).
    Hence 
    \[
        \F(U)\cap \Fhat_p(m) = H^0(C, \F(mp))
    \]
    for any $m\in \Z$. 
    
    Now, let $m \gg 0$ such that $H^1(C, \F(mp)) = 0$ and $H^0(C, \F(mp))$ is a finitely generated projective $R$-module. Such an $m$ exists by Lemma \ref{lemmaVanishCohomology}. Then sequences \eqref{eqLNCISBI} and \eqref{eqOJSONION} are also right exact. Therefore 
    \[
        \F(U) + \Fhat_p(m) = \KK_p(\F).
    \]
    By Theorem \ref{ThmDiscrLatEquivDef}, we deduce the assertion.
\end{proof}

\begin{lemma}\label{lemmaMorTriplet}
    Let $(C, p, \mathcal{F})$ and $(C', p', \mathcal{F}')$ be as in Definition \ref{dfTripQuin}. Let $f\colon C'\to C$ be a morphism of $R$-schemes such that it maps $p'\in C'(R)$ to $p\in C(R)$ and $f(C'\setminus p')\subset C\setminus p$
    and let $\alpha\colon f^*\mathcal{F}\to \mathcal{F}'$ be a morphism of quasicoherent sheaves on $C'$. Then the induced map $f^*\colon \K_{C, p}\to \K_{C', p'}$ is a morphism of twisted Laurent series and $\alpha_*\colon \K_{C, p}(\F)\to \K_{C', p'}(\F')$ is an $f^*$-semilinear morphism.
\end{lemma}
\begin{proof}
First, note that $\mathcal{O}_{C'}(-f^*(p))\subset \mathcal{O}_{C'}(-p')$, since $f$ maps an $R$-point $p'$ to an $R$-point $p$. 
Here, by $f^*(p)$ we mean a pullback of a Cartier divisor $p$, which is a Cartier divisor by \cite[Tag 02OO]{Sta}.
Since $f(C'\setminus p')\subset C\setminus p$ and from the finiteness of $f$ (see \cite[Tags 01W6 and 02LS]{Sta}), we obtain that $f^*(p)$ is a finite order thickening of $p'$ in the sense of \cite[04EX]{Sta}. Thus there exists $l> 0$ such that $\mathcal{O}_{C'}(-lp')\subset \mathcal{O}_{C'}(-f^*(p))$. Hence we obtain that $\mathcal{O}_{C'}(p')\subset \mathcal{O}_{C'}(f^*(p))\subset \mathcal{O}_{C'}(lp')$.
 Therefore $f$ and $\alpha$ induce maps for $n, m\geq 0$
\begin{align*}
    H^0\big(C, \mathcal{O}_C(np)/\mathcal{O}_C(-mp)\big)&\longrightarrow H^0\big(C', \mathcal{O}_{C'}(nlp')/\mathcal{O}_{C'}(-mp')\big),\\
    H^0\big(C, \mathcal{F}(np)/\mathcal{F}(-mp)\big)&\longrightarrow H^0\big(C', \mathcal{F}'(nlp')/\mathcal{F}'(-mp')\big).
\end{align*}
Taking $\varinjlim_n\varprojlim_m$, we obtain a continuous $R$-algebra morphism $f^*\colon \KK_{C, p}\to \KK_{C', p'}$ and a continuous $R$-module morphism $\alpha_*\colon \KK_{C, p}(\F)\to \KK_{C', p'}(\F')$. It is clear that $\alpha_*$ is $f^*$-semilinear. Moreover, from the above maps it follows that $f^*(\Ohat_{C, p})\subset \Ohat_{C', p'}$ and $\alpha_*\big(\Fhat_{C, p}(0)\big)\subset \Fhat_{C', p'}(0)$. Note that for $m > 0$ there is a map
\begin{align*}
    H^0\big(C, \mathcal{O}_C(-p)/\mathcal{O}_C(-mp)\big)&\longrightarrow H^0\big(C', \mathcal{O}_{C'}(-p')/\mathcal{O}_{C'}(-mp')\big).
\end{align*}
Taking $\varprojlim_m$, we obtain that $f^*\big(\Ohat_{C, p}(-1)\big)\subset \Ohat_{C', p'}(-1)$,
which proves the assertion. 
\end{proof}

Now, let $\V = (V, {\bf B})$ be a twisted Laurent series over an $R$-algebra $S$ . If there is a triplet $(C, p, \phi)$ with respect to $\V$, then the image of the composition $\mathcal{O}(C\setminus p)\hookrightarrow \KK_{C, p}\xrightarrow{\phi} V$ is a discrete lattice in $V$ by Lemma \ref{lemmaEmbDiscrLat}, and the same holds for quintets. If $(\varphi, f)\colon \big(S', \V', (C', p', \phi')\big)\to \big(S, \V, (C, p, \phi)\big)$ is a morphism of triplets, then there is a commutative diagram 
\begin{center}
\begin{tikzcd}
	\mathcal{O}_{C_{S'}}(C_{S'}\setminus p) \arrow[hook]{r}\arrow{d}{f^*} & \KK_{C_{S'}, p} \arrow{r}{\phi_{S'}}[swap]{\sim}\arrow{d}{f^*} & V_{S'}\arrow[dashed]{d}{\sigma}\\
	\mathcal{O}_{C'}(C'\setminus p') \arrow[hook]{r} & \KK_{C', p'} \arrow{r}{\phi'}[swap]{\sim} & V',
\end{tikzcd}
\end{center}
where $\sigma = \phi'\circ f^*\circ (\phi_{S'})^{-1}$. By Lemma \ref{lemmaMorTriplet}, $\sigma$ is a morphism of twisted Laurent series. For a morphism $(\varphi, f, \alpha)\colon \big(S', \V', \W',  (C', p', \phi', \mathcal{F}', \psi')\big)\to \big(S, \V, \W,  (C, p, \phi, \mathcal{F}, \psi)\big)$ of quintets there is a commutative diagram
\begin{center}
\begin{tikzcd}
	\mathcal{F}_{S'}(C_{S'}\setminus p) \arrow[hook]{r}\arrow{d}{\alpha_*} & \KK_{C_{S'}, p}(\mathcal{F}_{S'}) \arrow{r}{\psi_{S'}}[swap]{\sim}\arrow{d}{\alpha_*} & W_{S'}\arrow[dashed]{d}{\theta}\\
	\mathcal{F}'(C'\setminus p') \arrow[hook]{r} & \KK_{C', p'}(\mathcal{F}') \arrow{r}{\psi'}[swap]{\sim} & W',
\end{tikzcd}
\end{center}
where $\theta = \psi'\circ \alpha_*\circ (\psi_{S'})^{-1}$.
Denote by $\sigma\colon V_{S'}\to V'$ the map as above. Again, by Lemma \ref{lemmaMorTriplet}, $\theta$ is a $\sigma$-semilinear morphism. 
Hence we obtain well-defined functors of fpqc stacks over $\mathrm{Aff}/R$
\begin{align*}
\Phi &\colon \Tr\longrightarrow \Krc, \quad \big(S, \V, (C, p, \phi)\big)\mapsto (S, \V, A), \quad (\varphi, f)\mapsto (\varphi, \sigma),\\
\Psi&\colon \Qu\longrightarrow \Scc, \quad \big(S, \V, \W,  (C, p, \phi, \mathcal{F}, \psi)\big)\mapsto (S, \V, \W, A, L), \quad (\varphi, f, \alpha)\mapsto (\varphi, \sigma, \theta),
\end{align*}
where
\[
    A = \mathrm{im}(\mathcal{O}_C(C\setminus p) \hookrightarrow \KK_{C, p} \xrightarrow[\sim]{\phi} V), \quad
    L = \mathrm{im}(\mathcal{F}(C\setminus p) \hookrightarrow \KK_{C, p}(\mathcal{F})\xrightarrow[\sim]{\psi}W).
\]

\begin{df}
We call functors $\Phi$ and $\Psi$ the \textit{Krichever functors}.
\end{df}

In the next subsection, we will show that Krichever functors are, in fact, equivalences.

\subsection{Krichever correspondence}\label{sectKrichCorrInverseConst}
Let $\V = (V, {\bf B})$ be a twisted Laurent series over $R$ and let $\W = (W, {\bf C})$ be a $\V$-module of rank $r\in \underline{\Z}_{\geq 0}(R)$.

For a pair $(A, L)\in \Sc_{V, W}(R)$ and $n\in \Z$, define $A_{n} = A\cap B_{n}$ and $L_{n} = L \cap C_{n}$, and consider a graded $R$-algebra
$$A_* = \bigoplus_{n\geq 0}A_{n}$$
and a graded $A_*$-module
$$L_* = \bigoplus_{n\in \Z}L_{n}.$$
For $d\geq 1$ and $k\in \Z$ denote 
	$$A_*^{(d)} = \bigoplus_{n\geq 0}A_{nd}, \quad L_{*\geq k}^{(d)} = \bigoplus_{n\geq k}L_{nd}.$$
    
\begin{prop}
    We have $A_0 = R$. In particular, $A_n = 0$ for $n < 0$.
\end{prop}
\begin{proof}
    Note that the statement is equivalent to the fact that the zeroth cohomology of the complex
    $$A \longrightarrow V/B_{0}$$
    is $R$. This statement is Zariski local on $\Spec R$, hence we may assume that $V = R((t))$, $B_n = t^{-n}R[[t]].$ Since $R\subset A\cap B_0$, we can reduce the assertion to showing that $A\cap tR[[t]] = 0$.

    Let $f \in A \cap tR[[t]]$. Then the sequence $\{f^m\}_{m\ge 0}$ converges to zero in $A$ as $m\to \infty$. But $A$ is discrete, so $f$ is nilpotent. If $R$ is a field, this immediately forces $f = 0$.

    Consider the two-term complex of projective $R$-modules
    \[
     A \longrightarrow R((t))/tR[[t]].
    \]
     This complex is perfect by Proposition \ref{PropPerfComplex}. Moreover, the zeroth cohomology group of this complex is zero after a base change to any field by the above discussion. Hence, this group is zero by \cite[Tag \nolinebreak 0BCD]{Sta}.
\end{proof}	

\begin{lemma}\label{lemmaProjAProjTWellDef}
    Suppose $V = R((t))$.
    Let $x = t^{-k} + \ldots \in A_k$ for some $k > 0$. Denote 
    \[
        T_* = \bigoplus_{n\geq 0} R[x]\cap t^{-n}R[[t]].
    \]
    Then the morphism of graded rings $T_*\to A_*$ induces a well-defined morphism $\operatorname{Proj}A_*\to \operatorname{Proj}T_*$.
\end{lemma}
\begin{proof}
    By Lemma \ref{StrOfDLattices}, there exists $m_0 > 0$ such that for any $m \geq m_0$ there is an isomorphism 
    \[
        A_m/A_{m - 1}\overset{\sim}{\longrightarrow} t^{-m}R[[t]]/t^{-m + 1}R[[t]].
    \]
    Multiplying both sides by $x$ and using the same isomorphism for $m + k$, we obtain that there is an isomorphism $xA_m/xA_{m - 1}\xrightarrow{\sim} A_{m + k}/A_{m + k - 1}$. Hence
    \[
        A_{m + k} = A_{m + k - 1} + xA_m.
    \]
    Denoting by $X$ the element $1\in T_1\subset T_*$ and by $Y$ the element $x\in T_k\subset T_*$, we obtain that
    \[
        A_{m + k} = X\cdot A_{m + k - 1} + Y\cdot A_m
    \]
    in $A_*$. Hence $(A_*)_+\subset \sqrt{(X, Y)A_*}\subset \sqrt{(T_*)_+A_*}$, from what follows the morphism $\operatorname{Proj}A_*\to \operatorname{Proj}T_*$ is well-defined.
\end{proof}

\begin{prop}\label{propProjAProjL}
    The morphism $\mathrm{Proj}\,A_*\to \Spec R$ is projective, flat, and finitely presented. The quasicoherent sheaf $\widetilde{L_*}$ is of finite presentation on $\mathrm{Proj}\, A_*$ and flat over $\Spec R$. Moreover, for any ring map $R\to S$, we have 
    $\mathrm{Proj}\,(A_S)_* \cong \mathrm{Proj}\, A_*\times_R \Spec S$, and the pullback of $\widetilde{L_*}$ to $\mathrm{Proj}\,(A_S)_*$ is isomorphic to $\widetilde{(L_S)_*}$.
\end{prop}
\begin{proof}
Note that for $d\geq 1$ and $k\in \Z$, $\mathrm{Proj}\,A_*^{(d)}\cong \mathrm{Proj}\,A_*$ and $L_*$, $L_{*\geq k}^{(d)}$ define isomorphic sheaves on $\mathrm{Proj}\, A_*$ \cite[Remarks 13.7 and 13.14]{GW20}. Choose $d$ such that $A + B_d = V$ and $L + C_d = W$. Such $d$ exists by Theorem \ref{ThmDiscrLatEquivDef} and Remark \ref{RemBUB}.

We can argue locally on $\Spec R$. Hence we can assume that $V = R((t))$, $W = R((t))^{\oplus r}$. By Lemma \ref{StrOfDLattices}, there is $k_0 > 0$ such that there exists $x = t^{-k} + \ldots\in t^{-k}R[[t]]$ for any $k\geq k_0$ with $x\in A$. Then $xA\subset A$ and $xL\subset L$. By Proposition \ref{propMonProjT}, $\widetilde{A_*}$ and $\widetilde{L_*}$ are finite locally free sheaves on $\operatorname{Proj} T_*\cong \mathbb{P}^1_R$. Hence a well-defined morphism (see Lemma \ref{lemmaProjAProjTWellDef}) $\operatorname{Proj}A_*\to \mathbb{P}^1_R$ is finite, flat, and finitely presented. Therefore, we obtain that the structure morphism $\mathrm{Proj}\, A_*\to \Spec R$ is of finite presentation, flat, and projective, and the quasicoherent sheaf $\widetilde{L_*}$ is finitely presented on $\mathrm{Proj}\, A_*$ and flat over $\Spec R$.

Tensoring the exact sequence
$$0\longrightarrow A\cap B_{nd}\longrightarrow A \longrightarrow V/B_{nd}\longrightarrow 0$$
for $n\geq 1$ by $S$, we obtain that $(A\cap B_{nd})\otimes_R S = A_S\cap (B_{nd})_S$, since $V/B_{nd}$ is a projective $R$-module. Thus $A_*^{(d)}\otimes_R S = (A_S)_*^{(d)}$, hence $\mathrm{Proj}\,(A_S)_* \cong \mathrm{Proj}\, A_*\times_R \Spec S$. Since $(L\cap C_{nd})\otimes_R S = L_S\cap (C_{nd})_S$ by the same argument, one can actually deduce that the pullback of $L^{(d)}_{*\geq 1}$ to $\mathrm{Proj}\, (A_S)_*$ is isomorphic to $\widetilde{(L_S)^{(d)}_{*\geq 1}}$. This completes the proof.
\end{proof}

\begin{cor}\label{corFiberLTorsFree}
    The fibers of the map $\mathrm{Proj}\,A_*\to \Spec R$ are geometrically integral one-dimensional schemes, and the restriction of $\widetilde{L_*}$ to each fiber is a torsion-free sheaf of rank $r$. 
\end{cor}
\begin{proof}
This follows from Proposition \ref{propProjAProjL} and \cite[Theorems 3.3 and 3.4]{Mu90}.
\end{proof}

Denote by $A(n)_*$ the graded $A_*$-module with $A(n)_m = A_{n + m}$. In particular, if $n < 0$, then $A(n)_*$ is an ideal of $A_*$.
Denote by $\mathbbold{1}$ the element $1\in A_1\subset A_*$. Note that $\mathbbold{1}$ generates the graded ideal $A(-1)_*$.

Recall that an open subscheme $U\subset X$ is {\it schematically dense} if for any open subscheme $V\subset X$ the scheme theoretic closure of $U\cap V$ in $V$ equals $V$.

\begin{prop}\label{propD1V1}
		 The standard open subscheme $D_+(\mathbbold{1})$ is schematically dense in $\mathrm{Proj} \, A_*$ and canonically isomorphic to $\Spec A.$ Moreover, $\Gamma\big(D_+(\mathbbold{1}), \widetilde{L_*}\big) = L$. In particular, $A$ is a finitely presented $R$-algebra and $L$ is a finitely presented $A$-module.
         
         The closed subscheme $V(\mathbbold{1})$ is canonically isomorphic to $\Spec R$, and $\Proj A_*$ is smooth along $V(\mathbbold{1})$. In addition, $\widetilde{L_*}$ is a locally free sheaf of rank $r$ near $V(\mathbbold{1})$.
	\end{prop}
	\begin{proof}
        Denote by $A'$ the $0$-th component of the graded algebra $(A_{*})_{(\mathbbold{1})}$. Then the map $A'\to A$, $\frac{a}{\mathbbold{1}^k}\mapsto a$ for $a\in A_k$ is well-defined and is an isomorphism. This proves that $D_+(\mathbbold{1})$ is canonically isomorphic to $\Spec A$. The equality $\Gamma\big(D_+(\mathbbold{1}), \widetilde{L_*}\big) = L$ is obtained in exactly the same way. Hence the assertion about finite presentation follows from Proposition \ref{propProjAProjL}. 
		
		Next, we prove that the composition $V(\mathbbold{1}) \hookrightarrow \mathrm{Proj} \, A_* \to \Spec R$ is an isomorphism. This proposition is local on $\Spec R,$ hence we may assume that $V = R((t)),$ $B_n = t^{-n}R[[t]].$
        
        Observe that $A_{*}/(\mathbbold{1})$ is a graded $R$-algebra such that for $m\geq m_0$
		$$\big(A_{*}/(\mathbbold{1})\big)_{m} = A_{m} / A_{m-1}$$
		is a free $R$-module of rank one by Lemma \ref{StrOfDLattices}. Moreover, for $m, m' \geq m_{0}$ the multiplication map
		$$A_{m}/A_{m-1} \otimes_{R} A_{m'}/A_{m'-1}  \longrightarrow A_{m+m'}/A_{m+m'-1}$$
		is an isomorphism. Hence the algebra $\big(A_{*}/(\mathbbold{1})\big)^{(m)}$ for $m \geq m_{0}$ is isomorphic to the graded polynomial algebra in one variable. Therefore we have canonical isomorphisms
		$$\mathrm{Proj}\, A_{*}/(\mathbbold{1}) \cong \mathrm{Proj}\, \big( A_{*}/(\mathbbold{1})\big)^{(m)}  \cong \Spec R.$$    
        By Corollary \ref{corFiberLTorsFree} and \cite[Theorem 3.3]{Mu90}, $V(\mathbbold{1})$ defines a smooth point on each fiber of the morphism $\Proj A_*\to \Spec R$, hence $D_+(\mathbbold{1})$ is dense on each fiber. Therefore, by Proposition \ref{propProjAProjL} and \cite[Expos\'e XVIII, Proposition 1.2]{SGA3_2}, $D_+(\mathbbold{1})$ is schematically dense in $\Proj A_*$. It also follows that $\Proj A_*$ is smooth along $V(\mathbbold{1})$ by \cite[Tag 01V9]{Sta}. In particular, $\widetilde{L_*}$ is locally free of rank $r$ near $V(\mathbbold{1})$ by Lemma \ref{lemmaFlocallyfree} and Corollary \ref{corFiberLTorsFree}.
	\end{proof}

From Proposition \ref{propD1V1}, we obtain a canonical section $p\colon \Spec R \cong V(\mathbbold{1}) \hookrightarrow \operatorname{Proj}A_*$ of a structure map $\pi\colon \operatorname{Proj}A_* \to \Spec R$. Moreover, the complement of $p$ is naturally isomorphic to $\Spec A$ and schematically dense in $\Proj A_*$. By Proposition \ref{propProjAProjL} and Proposition \ref{propD1V1}, we obtain that $p$ is a $\pi$-ample effective Cartier divisor, see Subsection \ref{sectKrichMap}.

\begin{prop}\label{propNeighbofp}
    Let $x\in A\cap V^{\times}$ with $\nu(x)\in \underline{\Z}_{< 0}(R)$. Then there is a unique dashed arrow 
    \[
        \begin{tikzcd}
            \Spec A[x^{-1}] \arrow{r}\arrow{d} & \Spec(A[x^{-1}]\cap B_0)\arrow[dashed]{d}\\
            \Spec A \arrow{r} & \operatorname{Proj} A_*.
        \end{tikzcd}
    \]
    fitting into the diagram and making it a pushout diagram, where
    \begin{enumerate}[label = \arabic*)]
        \item the bottom solid arrow is naturally identified with the open immersion $D_+(\mathbbold{1})\hookrightarrow \Proj A_*$,

        \item other solid arrows are induced by natural ring morphisms.
    \end{enumerate}
    Moreover, the dashed arrow is an open immersion, so $\Spec(A[x^{-1}]\cap B_0)$ is naturally identified with an open neighborhood of $p$. In fact, $p$ is induced by the composition 
    \[
        A[x^{-1}]\cap B_0\longrightarrow B_0\longrightarrow  R.
    \]
    Furthermore, for any $n, m\in \Z$ with $m\leq n$, we have
    \[
        \Gamma\big(\Spec(A[x^{-1}]\cap B_0), \widetilde{L_*}(np)\big) = L_x\cap C_n, \quad  \Gamma\big(\Spec(A[x^{-1}]\cap B_0), \widetilde{L_*}(np)/\widetilde{L_*}(mp)\big) = C_n/C_m.
    \]
\end{prop}
\begin{proof}
    The existence of such diagram with only solid arrows and satisfying both items follows from Proposition \ref{propD1V1}. From this proposition, it also follows that the map $\Spec A\to \Proj A_*$ is schematically dense. Hence by \cite[Tag 01RH]{Sta} and Proposition \ref{propProjAProjL}, there is at most one morphism 
    \[
        \Spec(A[x^{-1}]\cap B_0)\longrightarrow \operatorname{Proj} A_*
    \]
    fitting into the above diagram and making it a pushout diagram. Hence it suffices to find at least {\it some} pushout diagram as in the statement.

    Note that the statement is local on $\Spec R$, so we can assume that $V = R((t))$, $W = R((t))^{\oplus r}$, and $\nu(x) = -k < 0$ is constant. By Lemma \ref{StrOfDLattices}, there exists $m_{0}$ such that for any $m \geq m_{0}$, the lattice $A$ contains an element of the form
    $g_{m} = t^{-m} + t^{-m+1}h,$ where $h \in R[[t]].$ Let $n > 0$ be such that $nk > m_0$. Then $\nu(x^n) = -nk$ and
    \[
        x^n = a_{-l}t^{-l} + \ldots + a_{-nk - 1}t^{-nk - 1} + a_{-nk}t^{-nk} + \ldots,
    \]
    where $a_{-l}, \ldots, a_{-nk - 1}\in \operatorname{Nil}(R)$, $a_{-nk}\in R^*$, see \cite[Section 2]{GO16}.
    Consider an element 
    \[
        x^n - a_{-l}g_l = b_{-l + 1}t^{-l + 1} + \ldots,
    \]
    where $b_{-l + 1}\in \operatorname{Nil}(R)$ by construction. Note that $\nu(x^n - a_{-l}f_l) = -nk$, since we subtract a nilpotent element from $x^n$. Hence we can do this procedure inductively for $-l + 1, \ldots, -nk - 1$. In the end, we obtain an element $y = c_{-nk}t^{-nk} + \ldots$, where $c_{-nk}$ is equal to the sum of $a_{-nk}$ and some nilpotents, i.e. $c_{-nk}\in R^*$. Since $y$ is equal to the sum of $x^n$ and some nilpotents, there are equalities
    \[
        A[x^{-1}] = A[x^{-n}] = A[y^{-1}] = A[(c_{-nk}^{-1}y)^{-1}].
    \]
    Therefore, we can assume that $x = t^{-k} + \ldots$ with $k$ arbitrary large.

    We claim that $D_+(\mathbbold{1})$ and $D_+(x)$ cover $\Proj A_*$, where $x\in A_k\subset A_*$. We can see this as follows. Consider a graded ring
    \[
        T_* = \bigoplus_{n\geq 0} R[x]\cap t^{-n}R[[t]].
    \]
    Denote $1\in T_1\subset T_*$ by $X$ and $x\in T_k\subset T_*$ by $Y$. Then $T_* = R[X, Y]$ as graded rings. 
    By Proposition \ref{propMonProjT} and Lemma \ref{lemmaProjAProjTWellDef}, there is a finite locally free morphism $f\colon \Proj A_*\to \Proj T_* \cong \mathbb{P}_R^1$. Then $f^{-1}\big(D_+(X)\big) = D_+(\mathbbold{1})$ and $f^{-1}\big(D_+(Y)\big) = D_+(x)$, hence $D_+(\mathbbold{1})$ and $D_+(x)$ cover $\Proj A_*$, in particular,
    \begin{equation}\label{eqPushoutDiag}
        \begin{tikzcd}
            D_+(\mathbbold{1})\cap D_+(x) \arrow{r}\arrow{d} & D_+(x)\arrow{d}\\
            D_+(\mathbbold{1}) \arrow{r} & \operatorname{Proj} A_*
        \end{tikzcd}
    \end{equation}
    is a pushout diagram. Moreover, $p$ is contained in $D_+(x)$, since $p$ is complement to $D_+(\mathbbold{1})$. 
    
    For $n\in \Z$ consider a morphism of $R$-modules
    \begin{equation}\label{eqEEQQEQ}
        \big(A(n)_*\big)_{(x)} \longrightarrow A[x^{-1}]\cap t^{-n}R[[t]], \quad a/x^m\longmapsto x^{-m}a,
    \end{equation}
    where $a\in A(n)_{mk} = A_{n + mk}$. This map is clearly surjective. It is also injective, since we can factor out powers of $x$ and use the fact that $x$ is invertible in $R((t))$. Hence this map is an isomorphism. In particular,
    \[
        D_+(x) = \Spec\big(A[x^{-1}]\cap R[[t]]\big), \quad D_+(\mathbbold{1})\cap D_+(x) = \Spec A[x^{-1}].
    \]
    From \eqref{eqPushoutDiag}, we obtain the first part of the assertion.

    Since $p$ defines a Cartier divisor, and it is given by the ideal $\big(A(-1)_*\big)_{(x)}$ on $D_+(x)$, we see that 
    \[
        \big(A(-1)_*\big)_{(x)} = A[x^{-1}]\cap tR[[t]]
    \] 
    is an invertible $A[x^{-1}]\cap R[[t]]$-module. In particular, $p$ corresponds to the following ring
    \[
        \big(A_*/A(-1)_*\big)_{(x)} = A[x^{-1}]\cap R[[t]]/A[x^{-1}]\cap tR[[t]] = R[[t]]/tR[[t]] = R, 
    \]
    i.e. $p$ is induced by the composition
    \[  
        A[x^{-1}]\cap B_0\longrightarrow B_0\longrightarrow R.
    \]
    Let us denote 
    \[
        S = (A_*)_{(x)} = A[x^{-1}]\cap R[[t]], \quad I = \big(A(-1)_*\big)_{(x)}= A[x^{-1}]\cap tR[[t]].
    \]
    Hence from \eqref{eqEEQQEQ}, we obtain
    \begin{equation}\label{eqEEEEEEQ}
        I^{\otimes_S m}\cong \big(A(-m)_*\big)_{(x)} = A[x^{-1}]\cap t^mR[[t]],
    \end{equation}
    where for $m < 0$ we set $I^{\otimes_S m} = (I^\vee)^{\otimes_S -m}$ with
    \[
        I^\vee = \operatorname{Hom}_S(I, S).
    \]
    Then the equation \eqref{eqEEEEEEQ} induces the following sequence of morphisms for $n, m\in \Z$
    \[
        \big(L_x\cap (t^{-n}R[[t]])^{\oplus r}\big)\otimes _S I^{\otimes_S m} \otimes _S I^{\otimes_S -m}\longrightarrow \big(L_x\cap (t^{-n + m}R[[t]])^{\oplus r}\big)\otimes _S I^{\otimes_S -m} \longrightarrow L_x\cap (t^{-n}R[[t]])^{\oplus r}.
    \]
    Since $I$ is an invertible $S$-module, we obtain that the composition is an isomorphism. So the left arrow is injective and the right arrow is surjective. Using the flatness of $I$, $I^\vee$ over $S$, by the same argument for $n-m$ instead of $n$ we obtain that the left arrow is surjective and the right arrow is injective, so both morphisms are in fact isomorphisms. In particular, 
    \[
        \big(L_x\cap R[[t]]^{\oplus r}\big)\otimes _S I^{\otimes_S -n}\overset{\sim}{\longrightarrow} L_x\cap (t^{-n}R[[t]])^{\oplus r}
    \]
    Note that the left side is exactly $\Gamma\big(\Spec(A[x^{-1}]\cap B_0), \widetilde{L_*}(np)\big)$, so 
    \[
        \Gamma\big(\Spec(A[x^{-1}]\cap B_0), \widetilde{L_*}(np)\big) = L_x\cap C_n.
    \]

    To prove the last part of the assertion, observe that there are embeddings for $n, m\in \Z$ with $m \leq n$
    \[
        L_n/L_m\longhookrightarrow L_x\cap C_n/L_x\cap C_m \longhookrightarrow C_n/C_m.
    \]
    By Lemma \ref{StrOfDLattices}, there exists $m_0 > 0$ such that if $m\geq m_0$, then the composition is an isomorphism, so the right arrow is also an isomorphism. For an arbitrary $m\in \Z$, take $l > 0$ such that $m + lk \geq m_0$. Note that the multiplication by $x$ induces an isomorphism
    \[
        L_x\cap C_n\overset{\cdot x}{\underset{\sim}{\longrightarrow}} L_x\cap C_{n + k}.
    \]
    Then
    \[
       L_x\cap C_n/L_x\cap C_m  \overset{\cdot x^l}{\underset{\sim}{\longrightarrow}} L_x\cap C_{n + lk}/L_x\cap C_{m + lk} \overset{\sim}{\longrightarrow} C_{n + lk}/C_{m + lk} \overset{\cdot x^{-l}}{\underset{\sim}{\longrightarrow}} C_n/C_m.
    \]
    This completes the proof.
\end{proof}

\begin{cor}\label{corH0L}
    For $n, m\in \Z$ with $m\leq n$, we have 
    \[
        H^0\big(\Proj A_*, \widetilde{L_*}(np)\big) = L_n, \quad H^0\big(\Proj A_*, \widetilde{L_*}(np)/\widetilde{L_*}(mp)\big) = C_n/C_m.
    \]
\end{cor}
\begin{proof}
    The statement is local on $\Spec R$, so we can assume that $V = R((t))$, $W = R((t))^{\oplus r}$. By Lemma \ref{StrOfDLattices}, there exists $x\in A\cap R((t))^{\times}$ with $\nu(x) < 0$.
    
    By Proposition \ref{propNeighbofp} and Proposition \ref{propD1V1}, we obtain that
    \[
        H^0\big(\Proj A_*, \widetilde{L_*}(np)\big) = L\cap (L_x\cap C_n) = L\cap C_n = L_n.
    \]
    Since $\big(\widetilde{L_*}(np)/\widetilde{L_*}(mp)\big)\big|_{\Spec A} = 0$, we obtain 
    \[
        H^0\big(\Proj A_*, \widetilde{L_*}(np)/\widetilde{L_*}(mp)\big) = \Gamma\big(\Spec(A[x^{-1}]\cap B_0), \widetilde{L_*}(np)/\widetilde{L_*}(mp)\big) = C_n/C_m
    \]
    by Proposition \ref{propNeighbofp}.
\end{proof}

Corollary \ref{corH0L} allows us to construct formal trivializations $\phi$ and $\psi$. Namely, define
\begin{equation}\label{eqFormalTriv}
\begin{aligned}
    \phi&\colon \KK_{p} =  \varinjlim_n\varprojlim_mH^0\big(\Proj A_*, \mathcal{O}_{\Proj A_*}(np)/\mathcal{O}_{\Proj A_*}(mp)\big) \cong \varinjlim_n\varprojlim_m B_n/B_m  \cong \varinjlim_n B_n = V \\
    \psi&\colon \KK_{p}\big(\widetilde{L_*}\big) = \varinjlim_n\varprojlim_mH^0\big(\Proj A_*, \widetilde{L_*}(np)/\widetilde{L_*}(mp)\big) \cong \varinjlim_n\varprojlim_m C_n/C_m \cong \varinjlim_n C_n = W,
\end{aligned}
\end{equation}
where the second isomorphisms follow from the aforementioned corollary and the third isomorphisms are inverse to the natural isomorphisms
\[
B_n \overset{\sim}{\longrightarrow} \varprojlim_m B_n/B_m, \quad C_n \overset{\sim}{\longrightarrow} \varprojlim_m C_n/C_m.
\]
Fixing $n$, we obtain that $\phi\big(\Ohat_{p}(n)\big) = B_n$, $\psi\big(\Fhat_{p}(n)\big) = C_n$. In other words, $\phi$ is an isomorphism of twisted Laurent series and $\psi$ is a $\phi$-semilinear isomorphism.

Let 
\[
    (\varphi, \sigma, \theta)\colon (S', \V', \W', A', L')\to (S, \V, \W, A, L)
\]
be a morphism in $\Scc$. By Proposition \ref{propD1V1}, Proposition \ref{propProjAProjL}, and \cite[Tag 01RH]{Sta}, there is at most one morphism fitting into the following diagram
\begin{equation}\label{eqQWERT}
        \begin{tikzcd}
            \Spec A' \arrow{r}\arrow{d} & \Proj A'_*\arrow[dashed]{d}\\
            \Spec A_{S'} \arrow{r} & \operatorname{Proj} (A_{S'})_*.
        \end{tikzcd}
\end{equation}
Hence it suffices to construct this morphism locally on $\Spec S'$, since it glues due to the uniqueness.
So let $V_{S'} = V' = S'((t))$, $W_{S'} = S'((t))^{\oplus r}$, $W' = S'((t))^{\oplus r'}$. By Lemma \ref{StrOfDLattices}, there exists $x = t^{-k} + \ldots \in A_{S'}$ for $k\gg 0$. Since $\sigma(t)\in tS'[[t]]$ and $\nu(x) \in \underline{\Z}_{<0}(S')$, we obtain that $\nu\big(\sigma(x)\big)\in \underline{\Z}_{<0}(S')$. Since $\sigma$ is a morphism of twisted Laurent series and $\sigma(A_{S'})\subset A'$, it induces the following diagram
\[
        \begin{tikzcd}[row sep = small]
            \Spec A'[\sigma(x)^{-1}] \arrow{rd}\arrow{r}\arrow{d} & \Spec\big(A'[\sigma(x)^{-1}]\cap B'_0\big)\arrow{rd} &\\
            \Spec A'\arrow{rd} &\Spec A_{S'}[x^{-1}] \arrow{r}\arrow{d} & \Spec\big(A_{S'}[x^{-1}]\cap (B_0)_{S'}\big) \\
            & \Spec A_{S'}.  &
        \end{tikzcd}
\]
By Proposition \ref{propNeighbofp}, this induces a morphism
\[
    f\colon \Proj A'_*\longrightarrow \Proj (A_{S'})_*.
\]
Since $\sigma$ is a morphism of twisted Laurent series, we obtain that the diagram
\[
    \begin{tikzcd}[row sep = small, column sep = small]
        & \Spec S'\arrow{ld}[swap]{p'}\arrow{rd}{p} & \\
         \Spec\big(A'[\sigma(x)^{-1}]\cap B'_0\big)\arrow{rr} & & \Spec\big(A_{S'}[x^{-1}]\cap (B_0)_{S'}\big)
    \end{tikzcd}
\]
is commutative by Proposition \ref{propNeighbofp}. In other words, $f$
maps $p'$ to $p$. By construction, Proposition \ref{propD1V1}, and \eqref{eqQWERT}, we have 
\[
    f\big(\Proj A'_*\setminus p'\big)\subset \Proj (A_{S'})_*\setminus p.
\]
Next, observe that the map $\theta\colon L_{S'}\to L'$ induces the natural morphism of quasicoherent sheaves
\begin{equation}\label{eqSheafonSpecA}
    f^*\widetilde{(L_{S'})_*}|_{\Spec A'}\longrightarrow \widetilde{L'_*}|_{\Spec A'}.
\end{equation}
\begin{lemma}\label{lemmaUniqueExtensionSheaves}
    There exists at most one morphism 
    \[
        f^*\widetilde{(L_{S'})_*}\longrightarrow \widetilde{L'_*}
    \]
    extending \eqref{eqSheafonSpecA}.
\end{lemma}
\begin{proof}
    Denote by $j\colon \Spec A'\to \Proj A'_*$ the open immersion. Then the natural morphism of sheaves
    \[
        \widetilde{L'_*}\longrightarrow j_*\widetilde{L'_*}|_{\Spec A'}
    \]
    is injective by \cite[Proposition 11.9.17]{EGAIV3}, since $\widetilde{L'_*}$ is torsion-free on each fiber by Corollary \ref{corFiberLTorsFree}. From this, the assertion follows.
\end{proof}
Therefore, we can construct the extension of \eqref{eqSheafonSpecA} locally on $\Spec S'$, since Lemma \ref{lemmaUniqueExtensionSheaves} guarantees that these local extensions glue. So we use the notation introduced above.
Note that there is a natural morphism
\[
    (L_{S'})_x\cap (C_0)_{S'}\longrightarrow L'_{\sigma(x)}\cap C'_0
\]
induced by $\theta$. Hence there is a morphism of sheaves
\[
    f^*\widetilde{(L_{S'})_*}\big|_{\Spec\big( A'[\sigma(x)^{-1}]\cap B'_0\big)}\longrightarrow \widetilde{L'_*}\big|_{\Spec\big( A'[\sigma(x)^{-1}]\cap B'_0\big)},
\]
and it coincides with \eqref{eqSheafonSpecA} on $\Spec A'[\sigma(x)^{-1}]$ by construction. Hence there is a global morphism 
\[
        \alpha\colon f^*\widetilde{(L_{S'})_*}\longrightarrow \widetilde{L'_*}.
\]
By construction and uniqueness, the formation of both $f$ and $\alpha$ preserves compositions of morphisms and cartesian morphisms.

By the above considerations, Proposition \ref{propProjAProjL}, Corollary \ref{corFiberLTorsFree}, and Proposition \ref{propD1V1}, there are well-defined functors of 
fpqc stacks over $\operatorname{Aff}/R$
\begin{align*}
    \Phi^{-1}&\colon \Krc\longrightarrow \Tr,\\
    \Psi^{-1}&\colon \Scc \longrightarrow \Qu,
\end{align*}
given by
\begin{align*}
    (S, \V, A)&
    \longmapsto \big(S, \V, (\Proj A_*, p, \phi)\big), \quad (\varphi, \sigma)\longmapsto (\varphi, f),\\
    (S, \V, \W, A, L)& 
    \longmapsto\big(S, \V, \W, (\Proj A_*, p, \phi, \widetilde{L_*}, \psi)\big), \quad (\varphi, \sigma, \theta)\longmapsto (\varphi, f, \alpha).\\
\end{align*}

\begin{thm}[Krichever correspondence]\label{thmKrichCorr}
Krichever functors
\[
    \Phi\colon \Tr\longrightarrow \Krc, \quad \Psi\colon \Qu\longrightarrow \Scc
\]
are equivalences of fpqc stacks 
over $\operatorname{Aff}/R$ with quasi-inverses $\Phi^{-1}$ and $\Psi^{-1}$ respectively.
\end{thm}
\begin{proof}
    First, note that $\Phi\circ\Phi^{-1}\simeq \id_{\Krc}$ and $\Psi\circ\Psi^{-1}\simeq \id_{\Scc}$ by Proposition \ref{propD1V1} (see also \eqref{eqQWERT} and \eqref{eqSheafonSpecA}). Hence it remains to check that 
    \[
        \Phi^{-1}\circ\Phi\simeq \id_{\Tr}, \quad \Psi^{-1}\circ\Psi\simeq \id_{\Qu}.
    \]
    It suffices to prove only the second isomorphism.
    So let 
    \[
        (S, \V, \W, A, L) = \Psi\big(S, \V, \W,(C, p, \phi, \mathcal{F}, \psi)\big), \quad \big(S, \V, \W,(\Proj A_*, q, \zeta, \widetilde{L_*}, \xi)\big) = \Psi^{-1}(S, \V, \W, A, L).
    \]
    Define an isomorphism
    \[
        \Proj A_* = \Proj\big(\bigoplus_{n\geq 0}A_n\big)\overset{\sim}{\longrightarrow} \Proj\big(\bigoplus_{n\geq 0}H^0(C, \mathcal{O}_C(np))\big)\overset{\sim}{\longrightarrow} C,
    \]
    where the first isomorphism is induced by $\phi$ (cf. Lemma \ref{lemmaEmbDiscrLat}) and the second isomorphism is an inverse to the isomorphism from \cite[Tag 0C6J]{Sta}. The pullback of $\mathcal{F}$ under this morphism is naturally isomorphic to $\widetilde{L_*}$, see Lemma \ref{lemmaEmbDiscrLat} and \cite[Tag 01QJ]{Sta}. By construction, there is a commutative diagram
    \[
        \begin{tikzcd}
            & \Spec S\arrow{ld}[swap]{q}\arrow{rd}{p} & \\
            \Proj A_*\arrow{rr} & & C,
        \end{tikzcd}
    \]
    i.e. $q$ maps to $p$ under the above isomorphism. Hence we have constructed the required isomorphism $\Psi^{-1}\circ\Psi\simeq \id_{\Qu}$, from what the theorem follows.
\end{proof}

\begin{rem}\label{remEquivCatPurGeom}
    By Remark \ref{remPureGeomCondition} and Theorem \ref{thmKrichCorr}, there are equivalences   $\mathrm{Curv}_* \simeq \Krc$ and $\mathrm{Curv}_*^{\mathrm{tf}}\simeq \Scc$.
\end{rem}

Having established Theorem \ref{thmKrichCorr}, let us compare automorphisms of objects. Let 
\[
    (S, \V, A)\ \text{and}\ \big(S, \V, (C, p, \phi)\big), \qquad (S, \V, \W, A, L)\ \text{and}\ \big(S, \V, \W, (C, p, \phi, \mathcal{F}, \psi)\big)
\]
correspond to each other under the Krichever correspondence. Then the groups
\begin{equation}\label{eqERTYUI}
    \begin{aligned}
        &\mathrm{Aut}_{\Krc(S)} (S, \V, A) = \{\sigma\colon V\xrightarrow{\sim}V\mid \sigma(B_0) = B_0, \, \sigma(B_{-1}) = B_{-1}, \, \sigma(A) = A\}, \\
        &\mathrm{Aut}_{\Tr(S)}\big(S, \V, (C, p, \phi)\big) = \{f\colon C\xrightarrow{\sim} C\mid f(p) = p\},
    \end{aligned}
\end{equation}
are equal and the groups
\begin{equation}\label{eqPOIUYT}
    \begin{aligned}
        &\mathrm{Aut}_{\Scc(S)} (S, \V, \W, A, L) = \{\sigma\colon V\xrightarrow{\sim}V, \, \theta\colon W\xrightarrow{\sim} W\mid \theta(vw) = \sigma(v)\theta(w)\, \forall v\in V, w\in W,\, \\
        &\hspace{8.35cm} \sigma(B_0) = B_0, \, \sigma(B_{-1}) = B_{-1},\, \theta(C_0) = C_0, \, \\
        &\hspace{8.35cm} \sigma(A) = A, \, \theta(L) = L\}, \\
        &\mathrm{Aut}_{\Qu(S)}\big(S, \V, \W, (C, p, \phi, \mathcal{F}, \psi)\big) = \{f\colon C\xrightarrow{\sim} C, \, \alpha\colon f^*\mathcal{F}\xrightarrow{\sim}\mathcal{F}\mid f(p) = p\}
    \end{aligned}
\end{equation}
are also equal. Since Zariski locally $V = S((t))$, any continuous $S$-algebra automorphism of $V$ preserving $B_{-1}$ preserves also $B_0$. Hence the condition $\sigma(B_0) = B_0$ in \eqref{eqERTYUI} and \eqref{eqPOIUYT} can be omitted, since it is automatically satisfied.

By \cite[Tag 0B91]{Sta}, $R\pi_*\mathcal{F}$ is a perfect complex of $R$-modules. In light of Proposition \ref{PropPerfComplex}, the next proposition provides an explicit representative for the derived direct image of $\mathcal{F}$ (cf. \cite[Proposition 6 and Remark 11]{Os24}).

\begin{prop}\label{propDerivedDirImage}
    Let $(S, \V, \W, A, L)$ and $\big(S, \V, \W, (C, p, \phi, \mathcal{F}, \psi)\big)$ correspond to each other under the equivalence of Theorem \ref{thmKrichCorr}. Then 
    \[
        R\pi_*\mathcal{F}\simeq [L\oplus C_0\to W]
    \]
    in $D(S)$.
\end{prop}
\begin{proof}
    Let $U = C\setminus p$ and $j\colon U\to C$ be the open immersion.
    Consider an exact sequence of sheaves 
    \begin{equation}\label{eqPPPHIOGUGU}
        0\longrightarrow \mathcal{F}\longrightarrow j_*j^*\mathcal{F}\longrightarrow j_*j^*\mathcal{F}/\mathcal{F}\longrightarrow 0,
    \end{equation}
    where the inclusion follows from \cite[Proposition 11.9.17]{EGAIV3} (cf. the proof of Lemma \ref{lemmaUniqueExtensionSheaves}). Using \cite[Tags 01XC and 01F6]{Sta} and the Leray spectral sequence, we obtain that $j_*j^*\mathcal{F}$ is $\pi_*$-acyclic. Since $j_*j^*\mathcal{F}/\mathcal{F} = \varinjlim_{n}\mathcal{F}(np)/\mathcal{F}$, we obtain by \cite[Tags 07TB and 06AD]{Sta} that $j_*j^*\mathcal{F}/\mathcal{F}$ is also $\pi_*$-acyclic.
    Hence \eqref{eqPPPHIOGUGU} is a $\pi_*$-acyclic resolution of $\mathcal{F}$, and thus
    \[
        R\pi_*\mathcal{F}\simeq \big[\mathcal{F}(U)\to \varinjlim_nH^0(C, \mathcal{F}(np)/\mathcal{F})\big].
    \]
    Since $\psi$ maps isomorphically $\mathcal{F}(U)$ to $L$ and $H^0(C, \mathcal{F}(np)/\mathcal{F})$ to $C_n/C_0$ (see Corollary \ref{corH0L}), we obtain the assertion.
\end{proof}

\section{Moduli stacks and moduli functors}\label{sectModuliStacks} In this section, we investigate how geometric properties of triplets and quintets
carry over to discrete lattices and deduce the representability of the corresponding moduli functors.

\subsection{Geometric moduli}\label{sectGeomModuli} Note that imposing different conditions on $C$ and $\mathcal{F}$, one can obtain full subcategories in $\Tr$ and $\Qu$. Let us fix notation for some of them.
\begin{itemize}[label=\scriptsize$\bullet$, itemsep = 0.03em]
    \item $\pi\colon C\to\Spec S$ is smooth $\rightsquigarrow$ $\Tr^{\operatorname{sm}}$, $\Qu^{\operatorname{sm}}$.

    \item For $\mathsf{p}_{\mathrm{a}}\in \Z_{\geq 0}$, 
    the fibers of $\pi$ have arithmetic genus $\mathsf{p}_{\mathrm{a}}$ $\rightsquigarrow$  $\Tr^{\mathsf{p}_{\mathrm{a}}}$, $\Qu^{\mathsf{p}_{\mathrm{a}}}$.

    \item $\mathcal{F}$ is locally free on $C$ $\rightsquigarrow$ $\Qu^{\operatorname{lf}}$.

    \item $\mathcal{F}$ is locally free of rank $r\in \Z_{\geq 0}$ on $C$ $\rightsquigarrow$ $\Qu^{\operatorname{lf}, r}$.

    \item $\mathcal{F}$ is geometrically (semi)stable on each fiber of $\pi$ $\rightsquigarrow$ $\Qu^{\operatorname{st}}$ ($\Qu^{\operatorname{ss}}$).
\end{itemize}
 Let us recall what a (semi)stability condition is in the above setting. Let $C$ be an integral proper curve over a field $\Bbbk$ and let $\mathcal{F}$ be a non-zero torsion-free coherent sheaf on $C$.  Denote $r(\mathcal{F}) = \operatorname{rk}\mathcal{F}_\eta$, where $\eta$ is a generic point of $C$. Define the degree and the slope
 \[
    \deg \F = \chi(\F) - r(\F)\chi(\mathcal{O}_C), \quad \mu(\mathcal{F}) = \dfrac{\deg \mathcal{F}}{r(\F)},
 \]
 where $\chi(-)$ is the Euler characteristic of a coherent sheaf on $C$. Then $\mathcal{F}$ is called {\it stable} if for any non-zero coherent subsheaf $\mathcal{G}\subsetneq \mathcal{F}$ one has
 \[
    \mu(\mathcal{G}) < \mu(\mathcal{F}),
 \]
 and it is called {\it semistable} if there is a non-strict inequality above. $\mathcal{F}$ is called {\it geometrically (semi)stable} on a geometrically integral proper curve $C$ if $\mathcal{F}_{\overline{\Bbbk}}$ is (semi)stable on $C_{\overline{\Bbbk}}$. Since geometric semistability and semistability are equivalent (see \cite[Theorem 1.3.7]{HL10}), it follows that for $\Qu^{\mathrm{ss}}$ it is 
 enough to require that $\mathcal{F}$ is semistable on each fiber of $\pi$.

 There are the following relationships between the above categories
 \[
    \Tr^0\subset \Tr^{\operatorname{sm}}\subset \Tr, \quad \Qu^0\subset \Qu^{\operatorname{sm}}\subset \Qu^{\operatorname{lf}}\subset \Qu, \quad \Qu^{\mathrm{lf}, r}\subset \Qu^{\operatorname{lf}}, 
 \]
 where the superscript $0$ means a zero arithmetic genus. The first inclusions on the left and in the middle follow from \cite[Tag 0C6U]{Sta}, and the second inclusion in the middle follows from Lemma \ref{lemmaFlocallyfree}. Moreover, there are isomorphisms of categories
 \[
    \Qu^{\operatorname{sm}} \cong \Qu\times_\Tr \Tr^{\operatorname{sm}}, \quad \Qu^{\mathsf{p}_{\mathrm{a}}} \cong \Qu \times_\Tr \Tr^{\mathsf{p}_{\mathrm{a}}}.
 \]
Here, we mean a strict fibered product of categories.
Observe that all the above categories are fpqc substacks in $\Tr$ and $\Qu$ respectively. 

Write $\Tr^*$ or $\Qu^*$, where $* \in\{ \mathrm{sm}, \mathsf{p}_{\mathrm{a}}, \mathrm{lf}, \mathrm{st}, \mathrm{ss}, \varnothing\}$, to refer to any of the categories introduced above; here, $\varnothing$ stands for $\Tr$ and $\Qu$. 

Fix twisted Laurent series $\V = (V, {\bf B})$ over $R$ and a $\V$-module $\W = (W, {\bf C})$. Define substacks $\Tr^*_{\V}\subset \Tr^*$ and $\Qu^*_{\V, \W}\subset \Qu^*$ as follows. Objects are 
\[
    \big(S, \V_S, (C, p, \phi)\big)\in \Tr^* \quad \text{and}\quad \big(S, \V_S, \W_S, (C, p, \phi, \mathcal{F}, \psi)\big)\in \Qu^*
\]
respectively. Morphism
\[
    (\varphi, f, \alpha)\colon \big(S', \V_{S'}, \W_{S'}, (C', p', \phi', \mathcal{F}', \psi')\big)\longrightarrow \big(S, \V_S, \W_S, (C, p, \phi, \mathcal{F}, \psi)\big)
\]
is in $\Qu^*_{\V, \W}$ if and only if the diagrams
\begin{equation}\label{eqAIBSFIUBFU}
   \begin{tikzcd}[row sep = small]
       \K_{C_{S'}, p}\arrow{rd}{\phi_{S'}}\arrow{dd}[swap]{f^*} & \\
       & \V_{S'},\\
       \K_{C', p'}\arrow{ru}[swap]{\phi'} &
   \end{tikzcd}
   \hspace{1.7cm}
   \begin{tikzcd}[row sep = small]
       \K_{C_{S'}, p}(\mathcal{F}_{S'})\arrow{rd}{\psi_{S'}}\arrow{dd}[swap]{\alpha_*} & \\
       & \W_{S'}\\
       \K_{C', p'}(\mathcal{F}')\arrow{ru}[swap]{\psi'}&
   \end{tikzcd}
\end{equation}
are commutative. Morphisms in $\Tr^*_\V$ are defined similarly. Let $(\Tr_\V^*)^\simeq$ and $(\Qu_{\V, \W}^*)^\simeq$ be the maximal substacks in groupoids in $\Tr_\V^*$ and $\Qu _{\V, \W}^*$ respectively (cf. \cite[03YI]{Sta}). They are defined by restricting to only  cartesian morphisms.
\begin{lemma}\label{lemmaAtMostOneMorph}
    There is at most one morphism between any two objects in the fibers of $(\Tr_\V^*)^\simeq$ and $(\Qu_{\V, \W}^*)^\simeq$ over a fixed object of $\operatorname{Aff}/R$.
\end{lemma}
\begin{proof}
    Since these are the stacks in groupoids, it suffices to prove that any automorphism of an object is the identity. But this clearly follows from \eqref{eqERTYUI} and \eqref{eqPOIUYT}.
\end{proof}

Define functors from $\RAlg$ to $\mathrm{Set}$ 
\[
\mathcal{T}^*_\V = \pi_0\big((\Tr_\V^*)^\simeq\big), \quad \mathcal{Q}^*_{\V, \W} =  \pi_0\big((\Qu_{\V, \W}^*)^\simeq\big).
\]
Here, $\pi_0(-)$ stands for the presheaf of connected components of a stack in groupoids (cf. \cite[\S0.7]{DC12}).
In other words, for an $R$-algebra $S$,
\begin{align*}
    \mathcal{T}^*_\V(S) &= \{\text{triplets in } \Tr_{\V}^*(S)\}/\sim \\
    \mathcal{Q}^*_{\V, \W}(S) &= \{\text{quintets in } \Qu_{\V, \W}^*(S)\}/\sim,
\end{align*}
where two triplets or quintets are equivalent if and only if there is an isomorphism between them inducing commutative diagrams \eqref{eqAIBSFIUBFU}. By Lemma \ref{lemmaAtMostOneMorph} and \cite[Tag 0432]{Sta}, $\mathcal{T}^*_\V$ and $\mathcal{Q}^*_{\V, \W}$ are fpqc sheaves.

\begin{rem}\label{remQlfQpr}
    If we take $\V = R((t))$ with the standard filtration and $ \W = \V$, then the stack $(\Qu^{\mathrm{lf}, 1}_{\V, \W})^\simeq$ and the functor  $\mathcal{Q}^{\mathrm{lf}, 1}_{\V, \W}$ coincide with the moduli stack $\mathcal{M}_{\mathrm{pr}}$ of proper quintets and the corresponding functor $\mathcal{Q}_{\mathrm{pr}}$ from \cite[\S6.1]{Os24}.
\end{rem}

\subsection{Moduli of discrete lattices}\label{sectModuliDiscrLat} We now turn to discrete lattices. First, let us introduce some terminology.  Let $(S, \V, A)\in \Krc$ and $(S, \V, \W, A, L)\in \Scc$. Recall that by Proposition \ref{PropPerfComplex}, the complexes
\[
   A \oplus B_0 \longrightarrow V, \quad L\oplus C_0 \longrightarrow W
\]
are perfect.

\begin{df}
    \begin{enumerate}[label = \arabic*), itemsep = 0.03em, leftmargin=*, itemindent=0pt]
        \item The {\it arithmetic genus} of $A$ is 
        \[
            \mathsf{p}_{\mathrm{a}}(A) = 1 - \chi(A\to V/B_0).
        \]
    
        \item The {\it rank} $r(L)$ of $L$ is a rank of $\W$ as a $\V$-module, see Definition \ref{dfModTwistLaur}.

        \item The {\it degree} of $L$ is
    \[
        \deg L = \chi(L\to W/C_0) - r(L)\chi(A\to V/B_0).
    \]

    \item If $r(L)\in \underline{\Z}_{> 0}(S)$, then define the {\it slope} of $L$ as
    \[
        \mu(L) = \dfrac{\deg L}{r(L)} \in \underline{\Q}(S).
    \]
    \end{enumerate}
\end{df}

\begin{rem}\label{remNotDependFiltr}
    Let us point out that $\mathsf{p}_{\mathrm{a}}(A)$ and $r(L)$ are {\it independent} of the respective filtrations ${\bf B}$ and ${\bf C}$ of $V$ and $W$, whereas $\deg L$ and $\mu(L)$ are not.
    More precisely, let $\V' = (V, {\bf B}')$ be another structure of twisted Laurent series on $V$ and let $\W' = (W, {\bf C}')$ be a $\V'$-module. Then $r(L)$ clearly remains unchanged. 
    Using the relative rank from Remark \ref{remRelRkDet}, we obtain 
    \[
        \chi(A\to V/B_0) = \chi(A\to V/B_0') + \mathrm{rk}(B_0\mid B_0'),\quad \chi(L\to W/C_0) = \chi(L\to W/C_0') + \mathrm{rk}(C_0\mid C_0').
    \]
    Since Zariski locally $V = S((t))$, one can deduce from \cite[Proposition 3.4]{Os23} that $\mathrm{rk}(B_0\mid B_0') = 0$.
    Thus  $\mathsf{p}_{\mathrm{a}}(A)$ remains unchanged. On the other hand, $\mathrm{rk}(C_0\mid C_0')$ can be non-zero.
\end{rem}

These invariants resemble those for triplets and quintets. Namely, for a quintet $\big(S, \V, \W, (C, p, \phi, \mathcal{F}, \psi)\big)$, we can define $\mathsf{p}_{\mathrm{a}}(C)$, $r(\mathcal{F})$, $\deg\mathcal{F}$, and $\mu(\mathcal{F})$ as locally constant functions on $\Spec S$ via their fiberwise values considered in the previous subsection. The next lemma shows that all these notions coincide under the Krichever correspondence.
In particular, this allows us to derive the assertion of  Remark \ref{remNotDependFiltr} geometrically.

\begin{lemma}\label{lemmaInvCoincide}
    Let $(S, \V, \W, A, L)$ and $\big(S, \V, \W, (C, p, \phi, \mathcal{F}, \psi)\big)$ correspond to each other under the equivalence of Theorem \ref{thmKrichCorr}. Then $\mathsf{p}_{\mathrm{a}}(A) = \mathsf{p}_{\mathrm{a}}(C)$, $r(L) = r(\mathcal{F})$, $\deg L = \deg \mathcal{F}$, and $\mu(L) = \mu(\mathcal{F})$.
\end{lemma}
\begin{proof}
    This is clear for ranks. Other functions for the quintet are expressed in terms of the rank $r(\mathcal{F})$ and Euler characteristics $\chi(R\pi_*\mathcal{O}_C)$ and $\chi(R\pi_*\mathcal{F})$. Hence the assertion follows from Proposition \ref{propDerivedDirImage}.
\end{proof}

Now, let us introduce stability notions for discrete lattices, analogous to that for sheaves on curves.

\begin{df}\label{defStabofL}
    An object $(S, \V, \W, A, L) \in \Scc$ is called {\it (semi)stable} if $r(L)\in \underline{\Z}_{> 0}(S)$ and for any morphism
    \[
        (\id_S, \id_\V, \theta)\colon (S, \V, \W, A, L)\longrightarrow (S, \V, \W', A, L')
    \]
    in $\Scc$ such that 
    \begin{enumerate}[label = \roman*), itemsep = 0.03em]
        \item $\theta|_{L'}\colon L'\to L$ is injective, and

        \item $0 < r(L') < r(L)$,
    \end{enumerate}
    we have $\mu(L') < \mu(L)$ \big($\mu(L') \leq \mu(L)$\big). 

    A quintet $(S, \V, \W, A, L)$ is called {\it geometrically (semi)stable} if for any $S$-algebra $S'$ the quintet $(S', \V_{S'}, \W_{S'}, A_{S'}, L_{S'})$ is (semi)stable.
\end{df}

Observe that by Theorem \ref{thmKrichCorr}, the categories $\Tr^*$ and $\Qu^*$ determine categories $\Krc^*$ and $\Scc^*$ respectively, where $* \in\{ \mathrm{sm}, \mathsf{p}_{\mathrm{a}}, \mathrm{lf}, \mathrm{st}, \mathrm{ss}\}$. The following proposition provides their explicit description as full subcategories in $\Krc$ and $\Scc$.

\begin{prop}
    There are the following characterizations of $\Krc^*$ and $\Scc^*$ in $\Krc$ and $\Scc$.
    
    \begin{enumerate}[label = \arabic*), itemsep = 0.04em]

    \item $(S, \V, A)\in\Krc^\mathrm{sm}$, $(S, \V, \W, A, L)\in \Scc^\mathrm{sm}$ $\iff$ $A$ is a smooth $S$-algebra.
    
    \item $(S, \V, A)\in\Krc^{\mathsf{p}_{\mathrm{a}}}$, $(S, \V, \W, A, L)\in\Scc^{\mathsf{p}_{\mathrm{a}}}$ $\iff$ $A$ is of constant arithmetic genus $\mathsf{p}_{\mathrm{a}}$.

    \item $(S, \V, \W, A, L)\in\Scc^{\mathrm{lf}}$ $\iff$ $L$ is a projective $A$-module.

    \item $(S, \V, \W, A, L)\in\Scc^{\mathrm{lf}, r}$ $\iff$ $L$ is a projective $A$-module of a constant rank $r$.

    \item $(S, \V, \W, A, L)\in\Scc^{\mathrm{st}}$ ($\Scc^{\mathrm{ss}}$) $\iff$ $L$ is geometrically (semi)stable.
    \end{enumerate}
\end{prop}
\begin{proof}
    Items 1, 3, and 4 are clear. Item 2 follows from Lemma \ref{lemmaInvCoincide}. Let us prove the last item.

    Let $\big(S, \V, \W, (C, p, \phi, \mathcal{F}, \psi)\big)$ corresponds to $(S, \V, \W, A, L)$ under the equivalence of Theorem \ref{thmKrichCorr}. By Lemma \ref{lemmaInvCoincide}, $r(\mathcal{F}) = r(L) \in \underline{\Z}_{> 0}(S)$. Then the (semi)stability condition on $L$ from Definition \ref{defStabofL} equivalently translates into the following condition on $\mathcal{F}$: for any morphism 
    \[
        (\id_S, \id_C, \alpha)\colon \big(S, \V, \W, (C, p, \phi, \mathcal{F}, \psi)\big) \longrightarrow \big(S, \V, \W', (C, p, \phi, \mathcal{F}', \psi')\big)
    \]
    such that
    \begin{enumerate}[label = \roman*), itemsep = 0.03em]
        \item $\alpha\colon \mathcal{F}'\to \mathcal{F}$ is an embedding of sheaves, and

        \item $0 < r(\mathcal{F}') < r(\mathcal{F})$,
    \end{enumerate}
    we have $\mu(\mathcal{F}') < \mu(\mathcal{F})$ \big($\mu(\mathcal{F}') \leq \mu(\mathcal{F})$\big). 

    \noindent  Hence, the geometric (semi)stability condition immediately forces the restrictions of $\mathcal{F}$ to fibers to be geometrically (semi)stable in the sense of Subsection \ref{sectGeomModuli}. To prove the converse, observe that for any sheaf $\mathcal{F}'$ as above, the set
    \[
        U = \{x\in C^{\operatorname{sm}}\mid \mathcal{F}_{\kappa(x)}'\hookrightarrow \mathcal{F}_{\kappa(x)}\}
    \]
    is open in $C^{\mathrm{sm}}$ by Lemma \ref{lemmaFlocallyfree} and \cite[Tag 00O0]{Sta} and, moreover, locally in $U$ the inclusion $\mathcal{F}'\hookrightarrow \mathcal{F}$ splits. Furthermore, one can see that $U$ contains all generic points of irreducible components of $C^{\mathrm{sm}}$. Thus $U$ is dense in $C^{\mathrm{sm}}$. Since $\pi|_{C^{\mathrm{sm}}}\colon C^{\mathrm{sm}}\to \Spec S$ is surjective and open as a flat morphism of finite type, we obtain that $\pi(U)$ is open and dense in $\Spec S$. Note that for any $s\in \pi(U)$, the morphism of sheaves
    \[
        \alpha|_{C_{s}}\colon \mathcal{F}'_s\longrightarrow \mathcal{F}_s
    \]
    is injective, since the kernel is torsion-free on $C_s$ and vanish at the generic point. The latter holds, since $\mathcal{F}'\hookrightarrow \mathcal{F}$ locally splits in $U$. From the (semi)stability of $\mathcal{F}_s$ for $s\in \pi(U)$, we obtain that
    	$\mu(\mathcal{F}'_s) < \mu(\mathcal{F}_s)$  \big($\mu(\mathcal{F}'_s) \leq \mu(\mathcal{F}_s)$\big), so 
    	\[
    		\mu(\mathcal{F}')|_{\pi(U)} < \mu(\mathcal{F})|_{\pi(U)}\hspace{0.5cm} \big(\mu(\mathcal{F}')|_{\pi(U)} \leq  \mu(\mathcal{F})|_{\pi(U)}\big).
    	\]
    	Since $\pi(U)$ is open and dense in $\Spec S$ and $\mu(-)$ is locally constant, such inequalities hold on the entire $\Spec S$. This means that $L$ is (semi)stable. Since we can apply the same argument to any base change due to geometric (semi)stability on fibers, we obtain that $L$ is geometrically (semi)stable.
\end{proof}

Fix twisted Laurent series $\V = (V, {\bf B})$ over $R$ and a $\V$-module $\W = (W, {\bf C})$. Then $\Tr^*_{\V}$ and $\Qu^*_{\V, \W}$ determine $\Krc^*_\V$ and $\Scc^*_{\V, \W}$. Morphisms there 
\[
    (\varphi, \sigma)\colon (S', \V_{S'}, A') \longrightarrow (S, \V_S, A) \quad \text{and} \quad (\varphi, \sigma, \theta)\colon  (S', \V_{S'}, \W_{S'}, A', L') \longrightarrow (S, \V_S, \W_S, A, L)
\]
are just $\sigma = \id_{\V_{S'}}$, $\theta = \id_{\W_{S'}}$, and inclusions
\[
    A_{S'}\subset A', \quad L_{S'}\subset L'.
\]

\begin{prop}\label{propNatIsoKrSc}
    There are natural isomorphisms of functors
    \[
        \Kr_V \cong \pi_0\big((\Krc_\V)^\simeq\big), \quad \Sc_{V, W}\cong \pi_0\big((\Scc_{\V, \W})^\simeq\big).
    \]
\end{prop}
\begin{proof}
    There are natural morphisms of functors
    \begin{align*}
        \pi_0\big((\Krc_\V)^\simeq\big)&\longrightarrow \Kr_V, \quad (S, \V_S, A)\longmapsto A,\\
        \pi_0\big((\Scc_{\V, \W})^\simeq\big)&\longrightarrow \Sc_{V, W}, \quad (S, \V_S, \W_S, A, L)\longmapsto (A, L).
    \end{align*}
    One can easily see that they are isomorphisms.
\end{proof}
There are well-defined subfunctors 
\[
    \Kr_V^* = \pi_0\big((\Krc^*_\V)^\simeq\big)\quad  \text{and} \quad\Sc_{V, W}^*= \pi_0\big((\Scc_{\V, \W}^*)^\simeq\big)
\]
for $* \in\{ \mathrm{sm}, \mathsf{p}_{\mathrm{a}}, \mathrm{lf}\}$ in $\Kr_V$ and $\Sc_{V, W}$, respectively, by Remark \ref{remNotDependFiltr}. However, subfunctors
\[
    \Sc_{\V, \W}^{\mathrm{st}} = \pi_0\big((\Scc_{\V, \W}^{\mathrm{st}})^\simeq\big)\quad \text{and}\quad \Sc_{\V, \W}^{\mathrm{ss}} = \pi_0\big((\Scc_{\V, \W}^{\mathrm{ss}})^\simeq\big)
\]
in $\Sc_{V, W}$ depend on filtrations on $V$ and $W$ in general, which explains the choice of subscripts.

\begin{cor}\label{corIsoFunctors}
    There are isomorphisms of functors induced by the Krichever correspondence
    \[
        \Kr_V^* \cong \mathcal{T}_\V^*, \quad \Sc_{V, W}^*\cong \mathcal{Q}_{\V, \W}^*
    \]
    for $* \in\{ \mathrm{sm}, \mathsf{p}_{\mathrm{a}}, \mathrm{lf},\varnothing\}$ and
    \[
        \Sc_{\V, \W}^{\mathrm{st}}\cong \mathcal{Q}_{\V, \W}^{\mathrm{st}}, \quad \Sc_{\V, \W}^{\mathrm{ss}}\cong \mathcal{Q}_{\V, \W}^{\mathrm{ss}}.
    \]
\end{cor}
\begin{proof}
    This follows from Proposition \ref{propNatIsoKrSc} and Theorem \ref{thmKrichCorr}.
\end{proof}

\subsection{Representability results}\label{sectRepresentResults}

    Fix twisted Laurent series $\V = (V, {\bf B})$ over $R$ and a $\V$-module $\W = (W, {\bf C})$.

\begin{prop}\label{propFunReprOpenEmb}
    The following relations between functors hold.
    \begin{enumerate}[label = \arabic*), itemsep = 0.04em]
        \item Inclusions $\mathcal{T}^{\mathrm{sm}}_{\V}\to \mathcal{T}_{\V}$, $\mathcal{Q}^{\mathrm{sm}}_{\V, \W}\to \mathcal{Q}_{\V, \W}$ are representable by open embeddings.

        \item Inclusions $\mathcal{T}^{\mathsf{p}_{\mathrm{a}}}_{\V}\to \mathcal{T}_{\V}$, $\mathcal{Q}^{\mathsf{p}_{\mathrm{a}}}_{\V, \W}\to \mathcal{Q}_{\V, \W}$ are representable by open and closed embeddings.

        \item Inclusion $\mathcal{Q}^{\mathrm{lf}}_{\V, \W}\to \mathcal{Q}_{\V, \W}$ is representable by an open embedding.

        \item Inclusion $\mathcal{Q}^{\mathrm{lf}, r}_{\V, \W}\to \mathcal{Q}_{\V, \W}^{\mathrm{lf}}$ is representable by open and closed embeddings.

        \item Inclusions $\mathcal{Q}^{\mathrm{ss}}_{\V, \W}\to \mathcal{Q}_{\V, \W}$, $\mathcal{Q}^{\mathrm{st}}_{\V, \W}\to \mathcal{Q}_{\V, \W}$ are representable by open embeddings.
    \end{enumerate}
\end{prop}
    \begin{proof}
        The proof of this proposition is entirely analogous to that of Proposition \ref{open}, so we only outline the main steps. We consider only the case of quintets. Let 
        \[
            \begin{tikzcd}
            F \arrow{r}\arrow{d} & \Spec S \arrow{d} \\
            \mathcal{Q}^*_{\V, \W} \arrow{r} & \mathcal{Q}_{\V, \W}
            \end{tikzcd}
        \]
        be a cartesian square for $*\in \{ \mathrm{sm}, \mathsf{p}_{\mathrm{a}}, \mathrm{lf}, \mathrm{st}, \mathrm{ss}\}$ corresponding to $\big(S, \V_S, \W_S,(C, p, \phi, \mathcal{F}, \psi)\big)\in \mathcal{Q}_{\V, \W}(S)$. We have to prove that the upper horizontal morphism is representable by an open embedding or by open and closed embeddings. Let 
        \[
            U = \big\{x\in \Spec S\mid \big(\kappa(x), \V_{\kappa(x)}, \W_{\kappa(x)},(C_{\kappa(x)}, p, \phi_{\kappa(x)}, \mathcal{F}_{\kappa(x)}, \psi_{\kappa(x)})\big)\in \mathcal{Q}^*_{\V, \W}(\kappa(x))\big\}.
        \]
        Then $U$ is open (or open and closed) for the following reasons. In case of smoothness, 
        \[
            U = \Spec S\setminus \pi(C\setminus C^{\mathrm{sm}}),
        \]
        and since $C^{\mathrm{sm}}$ is open in $C$ and $\pi$ is proper, we deduce the openness of $U$. The locally free case can be deduced from \cite[Tag 0CZR]{Sta} in a similar way. Since the arithmetic genus of fibers is a locally constant function, it follows that $U$ is open and closed in $\Spec S$ in the case of a constant arithmetic genus. The same holds for a specific rank in a locally free case.
        The openness of $U$ in the (semi)stable case follows from the Noetherian approximation \cite[Tags 01ZM, 01ZR, 081F, and 05LY]{Sta}, the openness of the locus of geometrically integral fibers on which the sheaf is torsion-free \cite[Th\'eor\`emes 12.1.1 et 12.2.4]{EGAIV3}, and \cite[Proposition 2.3.1]{HL10}.

        Since all the above properties are fiberwise and are preserved and descend under field extensions, it follows that $F$ is represented by $U$ (cf. the proof of Proposition \ref{open}). This proves the assertion.
    \end{proof}

\begin{thm}\label{thmTQReprFineModuliSpace}
\begin{enumerate}[label = \arabic*), itemsep = 0.03em, leftmargin=*, itemindent=0pt]
\item $\mathcal{T}_\V$ and $\mathcal{Q}_{\V, \W}$ are separated $R$-schemes. 

\item $\mathcal{T}^*_{\V}$ is an open subscheme of $\mathcal{T}_{\V}$ and $\Kr^*_V$ is an open subscheme of $\Kr_V$ for $*\in \{\mathrm{sm}, \mathsf{p}_\mathrm{a}\}$.

\item $\mathcal{Q}^*_{\V, \W}$ is an open subscheme of $\mathcal{Q}_{\V, \W}$ and $\Sc^*_{V, W}$ is an open subscheme of $\Sc_{V, W}$ for $*\in \{\mathrm{sm}, \mathsf{p}_\mathrm{a}, \mathrm{lf}\}$.

\item $\mathcal{Q}^*_{\V, \W}$ is an open subscheme of $\mathcal{Q}_{\V, \W}$ and $\Sc^*_{\V, \W}$ is an open subscheme of $\Sc_{V, W}$ for $*\in \{ \mathrm{ss}, \mathrm{st}\}$.
\end{enumerate}
\end{thm}
\begin{proof}
    Item $1$ follows from Corollary \ref{corIsoFunctors}, Proposition \ref{propKrScClosedGr}, and Theorem \ref{thmGrElementRepr}. Items $2$, $3$, and $4$ follow from item $1$ and Proposition \ref{propFunReprOpenEmb}. 
\end{proof}

\subsection{Actions of ind-schemes on triplets and quintets}\label{sectActionIndTriplQuint}

\begin{prop}\label{propAutAlgSlIndSch}
	Let $V$ be a Tate $R$-module. Then $\Aut(V)$ is representable by an ind-scheme over $R$. If $V$ is additionally a topological $R$-algebra and $W$ is a $V$-module which is a Tate $R$-module, then $\Aut^{\mathrm{alg}}(V)$ and $\Aut^{\mathrm{sl}}(V, W)$ are also representable by ind-schemes over $R$.
\end{prop}
\begin{proof}
By Proposition \ref{propHomTateIndScheme}, the functor $\Hom(V, V)$ is representable by an ind-scheme over $R$. Since the functor $\Aut(V)$ is isomorphic to a functor 
\[
    S \longmapsto \{(\varphi, \psi)\in \Hom(V, V)(S)\times \Hom(V, V)(S)\mid \varphi\circ\psi = \psi\circ \varphi = \id_{V_S}\},
\]
the assertion for $\Aut(V)$ follows.

The second part of the assertion can be proved using the same argument as in the proof of Proposition \ref{propKrScClosedGr}.
\end{proof}

\begin{rem}\label{remFunctIso}
    Functors $\Aut^{\mathrm{alg}}\big(R((t))\big)$ and $\Aut^{\mathrm{sl}}\big(R((t)), R((t))\big)$ are naturally isomorphic to the group functors $\Aut^{\mathrm{c, alg}}(\mathcal{L})$ and $\mathcal{G}$ from \cite{Os24}, respectively.
\end{rem}

Let $\V = (V, {\bf B})$ be twisted Laurent series over $R$ and let $\W = (W, {\bf C})$ be a $\V$-module.
There are natural left actions of functors $\Aut^{\mathrm{alg}}(V)$ and $\Aut^{\mathrm{sl}}(V, W)$ on functors $\Kr_V$ and $\Sc_{V, W}$ by the rules
\[
    A\overset{\sigma}{\longmapsto} \sigma(A), \quad (A, L) \overset{(\sigma, \theta)}{\longmapsto} \big(\sigma(A), \theta(L)\big).
\]
By Corollary \ref{corIsoFunctors}, we have $\mathcal{T}_\V\cong \Kr_V$ and $\mathcal{Q}_{\V, \W}\cong \Sc_{V, W}$, so there are left actions of ind-schemes $\Aut^{\mathrm{alg}}(V)$ and $\Aut^{\mathrm{sl}}(V, W)$ on functors $\mathcal{T}_\V$ and $\mathcal{Q}_{\V, \W}$, respectively. More precisely, let 
\[
    \big(S, \V_S, \W_S, (C, p, \phi, \mathcal{F}, \psi)\big)
\]
be a quintet over $S$. Then
\[
    C \cong \Proj A_*, \quad \mathcal{F} \cong \widetilde{L_*},
\]
where $A_*$ and $L_*$ are defined similarly as in Subsection \ref{sectKrichCorrInverseConst} for some $A\in \Kr_V(S)$, $(A, L)\in \Sc_{V, W}(S)$. Then the action of $(\sigma, \theta)\in \Aut^{\mathrm{sl}}(V, W)(S)$ on this quintet is equal to quintet
\[
    \big(S, \V_S, \W_S, (C', p', \phi', \mathcal{F}', \psi')\big),
\]
where
\[
    C'\cong \Proj \sigma(A)_*, \quad \mathcal{F}' \cong \widetilde{\theta(L)_*},
\]
and $p'$, $\phi'$, and $\psi'$ are defined via Proposition \ref{propNeighbofp}, Corollary \ref{corH0L}, and equations \eqref{eqFormalTriv}. 
Note that the above actions preserve subfunctors $\mathcal{T}^*_{\V}$ and $\mathcal{Q}^*_{\V, \W}$ for $*\in \{ \mathrm{sm}, \mathsf{p}_{\mathrm{a}}, \mathrm{lf}\}$ (cf. Remark \ref{remNotDependFiltr}).

\begin{rem}\label{remCompActions}
By Remarks \ref{remQlfQpr} and \ref{remFunctIso}, $\mathcal{Q}_{\V, \W}^{\mathrm{lf}, 1} = \mathcal{Q}_{\mathrm{pr}}$ and $\Aut^{\mathrm{sl}}(V, W)\cong \mathcal{G}$, where functors on the right hand side of isomorphisms are from \cite{Os24}. Then the above action of $\Aut^{\mathrm{sl}}(V, W)$ on $\mathcal{Q}_{\V, \W}^{\mathrm{lf}, 1}$ and the action of $\mathcal{G}$ on $\mathcal{Q}_{\mathrm{pr}}$ from \cite[Theorem 3]{Os24} coincide.
\end{rem}

\section*{Appendix}\label{sectAppendix}
\subsection*{Twisted Laurent series in fpqc topology}
In Definitions \ref{dfTwistedLaurent} and \ref{dfModTwistLaur}, we have introduced notions of twisted Laurent series and modules over them with respect to Zariski topology. Similarly, we can give the same definitions with respect to fpqc topology. Let us refer to these notions as ``Zariski local'' and ``fpqc local'' twisted Laurent series and modules over them, respectively. We aim to prove in this subsection that there is actually no difference between these notions. 

Observe that there is a subtlety here, since the rank $r$ of a module over fpqc local twisted Laurent series is only locally constant in fpqc topology. However, every such function is the pullback of a locally constant function on $\operatorname{Spec} R$. Hence, in fact, $r\in \underline{\Z}_{\geq 0}(R)$.

\begin{appprop}\label{propFpqcTwLaurSerZar}
    Fpqc local twisted Laurent series and modules over them are Zariski local.
\end{appprop}
\begin{proof}
Let $\V = (V, \bf{B})$ be a fpqc local twisted Laurent series and let $\W = (W, {\bf C})$ be a fpqc local $\V$-module of rank $r \in \underline{\Z}_{\geq 0}(R)$. Put 
\[
    P = B_{-1}/B_{-2}, \quad Q = C_0/C_{-1}. 
\]
These are finitely generated projective $R$-modules. Moreover, $P$ has rank $1$, i.e. $P$ is invertible, and $Q$ has rank $r$. One can see that
\begin{equation}\label{eqIsoPQ}
   B_{-n}/B_{-n-1} \cong P^{\otimes n}, \quad C_{-n}/C_{-n-1} \cong P^{\otimes n}\otimes_R Q \tag{A.1}
\end{equation}
for $n \in \Z$, since this holds fpqc locally by assumptions. Zariski locally on $\Spec R$, we may assume that $r$ is constant and that $P$ is generated by a single element $t$ and $Q$ is generated by $e_1,\ldots, e_r$, i.e. 
\[
   P = Rt, \quad Q = \bigoplus_{i = 1}^r Re_i.
\]
From the isomorphisms \eqref{eqIsoPQ}, Zariski locally on $\Spec R$ the trivializations of $P$ and $Q$ yield isomorphisms
\begin{equation}\label{eqVWtrivializtion}
    V\cong R((t)), \: B_n\cong t^{-n}R[[t]] \quad \text{and} \quad W\cong R((t))^{\oplus r}, \: C_n\cong (t^{-n}R[[t]])^{\oplus r}. \tag{A.2}
\end{equation}
From this, the assertion follows.
\end{proof}

To twisted Laurent series $\V = (V, \bf{B})$, we can associate an invertible sheaf $B_{-1}/B_{-2}$ on $\Spec R$. As the following proposition shows, this induces a bijection on the level of isomorphism classes.

\begin{appprop}\label{propTwLaurSerPicR}
    The set of isomorphism classes of twisted Laurent series over $R$ is in bijection with $\mathrm{Pic}(R)$. 
\end{appprop}
\begin{proof}
    As observed above, we can assign to $\V = (V, {\bf B})$ an invertible $R$-module $B_{-1}/B_{-2}$. Let us construct the inverse map. Let $P$ be an invertible $R$-module. Consider a topological $R$-algebra
    \[
        T(P) = \bigoplus_{n\leq -1} P^{\otimes n}\oplus \prod_{n\geq 0} P^{\otimes n},
    \]
    where the multiplication is induced by the maps $P^{\otimes n}\otimes_R P^{\otimes m}\to P^{\otimes (n + m)}$. Moreover, there is a filtration by topological submodules $\prod_{m\geq n} P^{\otimes m}$ for $n\in \Z$. Since $P$ is Zariski locally trivial, this gives a structure of twisted Laurent series on $T(P)$, which we denote by $\mathbb{T}(P)$. 

    It is clear from construction that the invertible $R$-module constructed by $\mathbb{T}(P)$ is isomorphic to $P$. Hence it remains to show that $\V \cong \mathbb{T}(P)$, where $\V = (V, {\bf B})$ is twisted Laurent series and $P = B_{-1}/B_{-2}$. Since $P$ is projective, there is a section $s\colon P\to B_{-1}$ of the canonical projection. Choose a Zariski covering $\Spec R = \bigcup_i \Spec R_i$ such that $P_{R_i} = R_i\cdot t_i$. By \eqref{eqIsoPQ} and \eqref{eqVWtrivializtion}, there is an isomorphism $V_{R_i}\cong R_i((t_i))$ of topological $R_i$-algebras. This induces the natural isomorphism
    \[
        T(P)_{R_i} \cong T(P_{R_i})\cong R_i((t_i)) \overset{\sim}{\longrightarrow} V_{R_i}, \quad t_i\longmapsto s(t_i).
    \]
    Hence these isomorphisms glue to an isomorphism of $T(P)$ and $V$ by Proposition \ref{propHomTateIndScheme}. Since this construction preserves the filtrations, we obtain the assertion.
\end{proof}

\begin{rem*}
Let us point out that Propositions \ref{propFpqcTwLaurSerZar} and \ref{propTwLaurSerPicR} can be also deduced from the bijectivity of pointed sets $H^1_{\mathrm{fpqc}}(\Spec R, \Aut^{\mathrm{alg}, +})\simeq \mathrm{Pic}(R)$. Here, $\Aut^{\mathrm{alg}, +}$ is an fpqc sheaf on $\Spec R$ whose $S$-points are continuous $S$-algebra automorphisms of $S((t))$ preserving $tS[[t]]$ and the left side of the bijection is the set of isomorphism classes of $\Aut^{\mathrm{alg}, +}$-torsors.
\end{rem*}

\subsection*{Morphisms between Laurent series are injective} 
There is a question on the existence of non-injective continuous $R$-algebra endomorphisms of the iterated Laurent series ring $R((t_1))\ldots((t_n))$, see \cite{GO16}. However, we found no injectivity result in the literature for the case $n=1$. We therefore include a proof of this for completeness.

\begin{appprop}\label{propInjLaurentMorph}
    Any continuous $R$-algebra morphism $\varphi\colon R((t))\to R((t))$ is injective.
\end{appprop}
\begin{proof}
First, observe that $\varphi$ is determined by $\varphi(t)$ and, moreover, $\nu\big(\varphi(t)\big)\in \underline{\Z}_{> 0}(R)$, see \cite[Theorem 4.7]{GO16}. Since the assertion is local on $\Spec R$, we can assume that $\nu\big(\varphi(t)\big) = k > 0$ is constant. In other words,
\[
    \varphi(t)= a_lt^l + \ldots + a_kt^k + \ldots,
\]
where $a_l, \ldots, a_{k - 1}\in \mathrm{Nil}(R)$ and $a_k\in R^*$, see \cite[Section 2]{GO16}. If $l = k$, then one can see that $\varphi$ is injective by looking at the least non-zero coefficient. Hence we can assume that $l < k$ and $\ker\varphi \neq 0$.

Let $I = (a_l, \ldots, a_{k -1})$ be a finitely generated nilpotent ideal of $R$. By the above considerations, the morphism
\[
    \overline{\varphi}\colon (R/I)((t))\longrightarrow (R/I)((t)) 
\]
is injective. Therefore $\ker\varphi\subset I((t))$. Note also that $I((t))= I\cdot R((t))$, since $I$ is finitely generated, hence $I((t))^n = I^n((t))$ for $n\geq 0$. In particular, $I((t))$ is a nilpotent ideal of $R((t))$. Let $n\geq0$ be such that
\[
    \ker\varphi\cap I^n((t)) \neq 0, \quad \ker\varphi\cap I^{n + 1}((t)) = 0.
\]
Let $f\in \ker\varphi\cap I^n((t)) $ be a non-zero element. Denoting
\[
    \varphi(t)= g + \varphi_0(t), \quad  g = a_lt^l + \ldots +a_{k - 1}t^{k - 1}\in I((t)),
\]
we can see that $0 = \varphi(f) = \varphi_0(f)$ by the choice of $n$, since $fI((t)) = 0$. Since it follows that $f = 0$ by the above considerations for $\varphi_0$, we obtain a contradiction.
\end{proof}

\end{document}